\documentclass[11pt,a4paper]{article}

\usepackage[T1]{fontenc}
\usepackage{lmodern}
\usepackage[a4paper,top=20mm,bottom=21mm,left=20mm,right=20mm,
  footskip=11mm,headheight=14pt,headsep=12pt]{geometry}
\usepackage{amssymb,mathtools,amsthm}
\usepackage{bm}
\usepackage{enumitem}
\usepackage{microtype}
\usepackage{needspace}
\usepackage{placeins}
\usepackage{xcolor}
\usepackage{graphicx}
\usepackage{cite}
\usepackage{fancyhdr}
\usepackage[hidelinks]{hyperref}
\usepackage{tikz}
\usetikzlibrary{arrows.meta,calc}

\numberwithin{equation}{section}
\numberwithin{figure}{section}
\numberwithin{table}{section}
\theoremstyle{plain}
\newtheorem{theorem}{Theorem}[section]
\newtheorem{lemma}[theorem]{Lemma}
\newtheorem{proposition}[theorem]{Proposition}
\newtheorem{corollary}[theorem]{Corollary}
\newtheorem{definition}[theorem]{Definition}
\theoremstyle{remark}
\newtheorem{remark}[theorem]{Remark}

\setlist[enumerate,1]{wide=\parindent,itemsep=0pt,topsep=3pt,parsep=0pt}

\newcommand{\email}[1]{\href{mailto:#1}{#1}}
\newenvironment{keywords}{\par\medskip\noindent\small\textbf{Key words.}\enspace}{\par}
\newenvironment{MSCcodes}{\par\smallskip\noindent\small\textbf{MSC codes.}\enspace}{\par}

\allowdisplaybreaks[0]
\newcommand{\R}{\mathbb{R}}
\newcommand{\Om}{\Omega}
\newcommand{\Gam}{\Gamma}
\newcommand{\eps}{\varepsilon}
\newcommand{\pa}{\partial}
\newcommand{\grad}{\nabla}
\newcommand{\T}{\mathsf T}

\newcommand{\dist}{\operatorname{dist}}
\newcommand{\sgn}{\operatorname{sign}}
\newcommand{\Lip}{\operatorname{Lip}}

\title{Gradient-Stabilized Velocity Extension Level Set Method} 

\author{Dieter Bothe\thanks{Department of Mathematics, Technische Universit\"at Darmstadt, Peter-Gr\"unberg-Stra\ss e 10, 64287 Darmstadt, Germany (\email{bothe@mma.tu-darmstadt.de}).}
\and Tomislav Mari\'c\thanks{Department of Mathematics, Technische Universit\"at Darmstadt, Peter-Gr\"unberg-Stra\ss e 10, 64287 Darmstadt, Germany (\email{maric@mma.tu-darmstadt.de}).}
\and Kohei Soga\thanks{Department of Mathematics, Faculty of Science and Technology, Keio University, 3-14-1 Hiyoshi, Kohoku-ku, Yokohama 223-8522, Japan (\email{soga@math.keio.ac.jp}).}}
\date{}
\hypersetup{pdftitle={Gradient-Stabilized Velocity Extension Level Set Method},
  pdfauthor={Dieter Bothe, Tomislav Mari\'c, and Kohei Soga}}

\begin{document}
\maketitle

\begin{abstract}
The velocity extension method tracks moving interfaces in computational fluid dynamics. Reliable evaluation of interface normals and curvatures requires gradient control. We add feedback to the velocity extension level set equation to drive the gradient magnitude of the level set function toward a prescribed positive target without altering the interface motion. Along characteristic curves, the gradient magnitude obeys a scalar ODE independent of the velocity field. For nonlinear first-order level set equations, a domain of dependence for a classical solution is generally not known in advance. We construct a time-global domain of dependence containing the interface and a unique $C^2$ solution with nonvanishing spatial gradient on it, and establish gradient stabilization. By regularizing the nonlinear terms, we establish global-in-time existence and uniqueness of a continuous viscosity solution on the whole spatial domain and prove its local agreement with the classical solution near the interface.

Our analysis reveals that feedback can control not only the gradient magnitude but also the extent of a domain of dependence. Even for signed distance initial data, a geometric tubular neighborhood where the signed distance function is jointly $C^2$ need not itself be a domain of dependence. By relating the characteristic ODE system to geometric normal coordinates near the interface, we quantify the width of a domain of dependence. A counterexample shows that, under weak or no feedback, a domain of dependence of uniform width need not exist even when a geometric tubular neighborhood of uniform width exists. In contrast, given a geometric tubular neighborhood of uniform width, sufficiently strong feedback with target one can yield a domain of dependence of uniform width as well. On the spatial slices of this domain, the level set function converges exponentially to the signed distance function in the spatial $C^2$ norm. 
\end{abstract}



\clearpage
{\small\tableofcontents}
\medskip

\Needspace{5\baselineskip}
\section{Introduction}

\subsection{Material interfaces and the level set equation}

The level set method represents a moving interface $\Gam(t)$
as the zero level set of a scalar field $\phi(t,\cdot)$, whose sign
distinguishes the regions on its two sides \cite{OsherSethian88,SSO}. At interface
points $(t,x)$ where $\nabla\phi(t,x)\ne0$, the oriented unit normal is given by $\nabla\phi/|\nabla\phi|$, and the full spatial divergence of this normalized gradient gives the signed sum of the principal curvatures. In two-phase flow models, these geometric
quantities enter the interfacial stress jump conditions, in particular
through the surface-tension contribution
\cite{Francois2006,PopinetSurface2018}. 
The curvature formula involves second spatial derivatives of $\phi$,
which motivates our focus on $C^2$ solutions with nonvanishing spatial
gradient near the interface.
In the present paper, the velocity field $v$ is prescribed. The initial interface $\Gam(0)$ and its two phase regions are transported by $v$, determining the material interface $\Gam(t)$ and the phases at each time. The initial level set function $\phi^0$, which represents $\Gam(0)$ as its zero level set with the prescribed phase signs, is the initial datum for the level set PDE. Different initial level set functions can represent the same initial interface.

The standard level set equation for this passive advection is
\begin{equation}\label{eq:linear}
 \partial_t\phi(t,x)+v(t,x)\cdot\grad\phi(t,x)=0 .
\end{equation}
With $\phi(0,\cdot)=\phi^0$, constancy of $\phi$ along the characteristic
curves of \eqref{eq:linear} implies that the zero level set of
$\phi(t,\cdot)$ coincides with the transported interface $\Gam(t)$.
The spatial gradient need not be constant. If $x(s)$ is such a
characteristic curve and $p(s){:=}\nabla\phi(s,x(s))$\footnote{We use $t$ for PDE time and $s$ for the characteristic parameter.}, then
\[
\frac{\mathrm{d}}{\mathrm{d} s} p(s)=-\bigl(\nabla v(s,x(s))\bigr)^{\T}p(s),
 \qquad \frac{\mathrm{d}}{\mathrm{d} s}|p(s)|=-\frac{p(s)\cdot\bigl[\nabla v(s,x(s))\,p(s)\bigr]}{|p(s)|}
 \qquad \mbox{ when $p(s)\ne0.$}
\]
Here and throughout, $N$ denotes the spatial dimension, and $\nabla v(t,x):=(\partial_{x_j}v_i(t,x))_{i,j=1}^N$ denotes the spatial Jacobian matrix of $v$.
For a vector variable $a$, $\partial_a$ denotes the derivative with respect to $a$, written as a Jacobian matrix for vector-valued functions. For a matrix $B$, $B^\T$ denotes its transpose, and $B^{-\T}:=(B^{-1})^\T$ whenever $B$ is invertible. For vectors, $|\cdot|$ denotes the Euclidean norm, and for matrices, $\|\cdot\|_{\mathrm{op}}$ denotes the induced operator norm. We use $\|\cdot\|_{L^\infty}$ for the usual essential supremum norm.
Thus $|p(s)|$ may vary even for incompressible $v$
\cite{Trujillo2017}. Although the exact zero level set continues to track the material interface, a steepening or flattening of the level set profile can make the reliable numerical evaluation of interface normals and curvatures difficult or even impossible. The signed distance function $d_t(\cdot)$ to $\Gamma(t)$ is the distance to the interface with opposite signs assigned to the two phases. It satisfies $|\nabla d_t|=1$ in a sufficiently small tubular neighborhood\footnote{For the
two-sided hypersurfaces considered here, a tubular neighborhood in the
usual geometric sense is described by normal coordinates on both sides
of the hypersurface, whereas a collar of a manifold with boundary is
usually one-sided. Our notion of a time-global tubular neighborhood is
somewhat broader; see the width convention preceding Definition~\ref{def:tubular-neighborhoods}.}, so that the oriented interface normal and the signed sum of the principal curvatures are given directly by $\nabla d_t$ and $\Delta d_t$, respectively. The initial interface and phase regions, together with $v$, therefore determine $d_t$ and the extent of its geometric regularity. In computational fluid dynamics, however, direct geometric reconstruction of the signed distance function on a computational grid involves locating the evolving interface and computing distances to it. These operations require additional computational effort and become more involved for complex three-dimensional interfaces or higher-order geometric representations; see \cite[Section~2.1]{Shakoor2025}. The implicit representation of the interface in the level set method makes it desirable instead to obtain and maintain the signed distance property by evolving the level set function in physical time, without a separate geometric reconstruction at each time step. The signed distance function generally does not satisfy \eqref{eq:linear} away from the interface, because the normal component of $v$ may vary along normal segments. This motivates modifications of \eqref{eq:linear} that control the gradient magnitude while preserving the motion of the material interface.

\subsection{Gradient control in level set equations}\label{sec:gradient-control}

Several modifications of the standard level set equation
\eqref{eq:linear} incorporate interface advection and control of the
level set gradient into a single evolution equation in physical time.
Their aims differ: some seek to retain the signed distance property,
whereas others control gradient magnitudes for general level set
functions. We first describe the velocity extension approach on which our modification is based. A more detailed comparison with related methods is given in Section~\ref{sec:related}.

The velocity extension level set method (hereafter abbreviated as VEM) extends the interfacial velocity constantly along sufficiently short normal segments \cite{AJS}. Let $\mathcal P_t$ denote the nearest-point projection onto $\Gamma(t)$.
In a sufficiently small tubular neighborhood, the geometric normal
coordinate representation is
\[
 x=\mathcal P_t x+d_t(x)\nabla d_t(x),
\]
where $d_t$ is the signed distance function. We define the extended velocity by
$\widetilde v(t,x):=v(t,\mathcal P_t x)$. For signed distance initial data $\phi^0=d_0$, the signed distance function is a local solution of the linear transport equation $\partial_t\phi(t,x)+\widetilde v(t,x)\cdot\nabla\phi(t,x)=0$.
A justification in the class of $C^2$ solutions must address
 the joint regularity in time and space of the nearest-point projection
 and the signed distance function; see \cite[Section~2.1]{BS}.
The evaluation of $\widetilde v$, however, requires the nearest-point projection onto the moving interface. To avoid computing this projection explicitly, one can replace it by a shifted point determined by the level set function and its gradient. For general level set functions with nonvanishing gradients, Bothe and Soga \cite{BS} rigorously analyzed the resulting nonlinear velocity extension level set equation
\begin{equation}\label{eq:VE}
 \partial_t\phi(t,x)
 +v\!\left(t,x-\frac{\phi(t,x)\grad\phi(t,x)}{|\grad\phi(t,x)|^2}\right)
 \cdot\grad\phi(t,x)=0 .
\end{equation}
They established well-posedness results analogous to
those for the source-term modification based on the velocity gradient studied in \cite{BFS}, discussed in Section~\ref{sec:related}, and proved that, for general admissible initial
data, the gradient magnitude is preserved along each
classical characteristic curve near the interface. 
The evolution of the local signed distance function for
signed distance initial data is a special case of this general classical
solvability theory; see \cite[Theorems~2.4 and~2.6 and Corollary~2.5]{BS}.
The shift in \eqref{eq:VE} can be written as
$(\phi/|\nabla\phi|)(\nabla\phi/|\nabla\phi|)$, where $\phi/|\nabla\phi|$ approximates the signed distance to the interface (with the sign chosen consistently with $\phi$), and $\nabla\phi/|\nabla\phi|$ is the unit normal to the level set through the evaluation point. For a spatially $C^2$ level set function with nonvanishing gradient near the interface, the shifted point differs from the nearest-point projection $\mathcal P_t x$ by $O(\dist(x,\Gamma(t))^2)$ near the interface at each fixed time. In particular, when $\phi(t,\cdot)=d_t$, the shifted point is exactly the
nearest point. This geometric interpretation of the shift will be used in the subsequent comparison with geometric normal coordinates.

\subsection{The gradient-stabilized level set method}

To control the range of the gradient magnitude and, in particular, to
 drive it toward a prescribed positive target rather than merely preserve
 its initial value, we incorporate a feedback law, depending only on the gradient magnitude, into
 the velocity extension level set equation in physical time:
\begin{equation}\label{eq:general-intro}
 \partial_t\phi(t,x)
 +v\!\left(t,x-\frac{\phi(t,x)\grad\phi(t,x)}{|\grad\phi(t,x)|^2}\right)
 \cdot\grad\phi(t,x)
 =\phi(t,x)\,f(|\grad\phi(t,x)|).
\end{equation}
Here $v$ is prescribed and $f\in C^2((0,\infty);\R)$ is a given
feedback law. We refer to \eqref{eq:general-intro} as the gradient-stabilized level set equation. The choice of $f$ determines the range and, when there is a prescribed target, the long-time behavior of the gradient magnitude; see Section~\ref{sec:scalar-feedback}. When $f\equiv0$, the gradient-stabilized level set equation reduces to the standard velocity extension level set equation \eqref{eq:VE}.

We view the gradient-stabilized level set equation \eqref{eq:general-intro} as a Hamilton--Jacobi equation. For a characteristic curve $(x(s),p(s),\Phi(s))$, we refer to its spatial component $x(s)$ as the characteristic position. The characteristic equation for $p(s)$ gives the following autonomous scalar ODE for the momentum magnitude $q(s):=|p(s)|$:
\begin{equation}\label{eq:headline}
 \frac{\mathrm{d}}{\mathrm{d} s}q(s)=q(s)f(q(s)).
\end{equation}
A key feature of \eqref{eq:headline} is that $q(s)$ is determined solely by the feedback law and its initial value, independently of the prescribed velocity field. When $q(s)>0$,
any autonomous scalar ODE with a $C^2$ right-hand side can be written in the form \eqref{eq:headline}.
In this notation, $f(q(s))$ is the relative rate of change of $q(s)$,
since $\frac{\mathrm{d}}{\mathrm{d} s}\log q(s)=f(q(s))$.
We classify feedback laws as follows.

\begin{definition}[Feedback laws]\label{def:feedback-stability}
Let $[\underline q,\overline q]\subset(0,\infty)$ be a compact interval. For the scalar ODE
\eqref{eq:headline} we use the following terminology.
\begin{enumerate}[label=\textup{(\roman*)}]
\item \textup{\textbf{Bound-preserving feedback.}} We call $f$ a bound-preserving feedback law on $[\underline q,\overline q]$ if
all solutions starting in $[\underline q,\overline q]$ exist for all $s\ge0$ and remain in $[\underline q,\overline q]$.
\item \textup{\textbf{Asymptotically stabilizing feedback.}} We call a bound-preserving feedback law
on $[\underline q,\overline q]$ asymptotically stabilizing with target $\beta\in [\underline q,\overline q]$ if
all these solutions satisfy $q(s)\to\beta$ as $s\to\infty$.
\item \textup{\textbf{Exponentially stabilizing feedback.}} We call an
asymptotically stabilizing feedback law on $[\underline q,\overline q]$ with target $\beta$
exponentially stabilizing if there are constants $C,\lambda>0$ such that
\[
 |q(s)-\beta|\le C|q(0)-\beta|e^{-\lambda s}
 \qquad\text{for all }s\ge0\text{ and }q(0)\in [\underline q,\overline q].
\]
\end{enumerate}
\end{definition}

Bound preservation corresponds to the positive invariance of the specified interval.
We use these properties on intervals containing the initial gradient
magnitudes, enlarged to contain the target when necessary.
In particular, the choice $f\equiv0$, corresponding to the
standard VEM \cite{BS}, is a bound-preserving feedback law on every such interval but does not
drive distinct initial values to a common target.
Section~\ref{sec:scalar-feedback} gives conditions for the three properties.

By the method of characteristics, we construct a $C^2$ solution
$\phi$ via the identities $\phi(s,x(s))=\Phi(s)$ and
$p(s)=\nabla\phi(s,x(s))$. Thus the gradient magnitude
$|\nabla\phi(s,x(s))|$ evolves along characteristic curves according
to the scalar ODE \eqref{eq:headline}. The properties of this ODE described above yield gradient bounds and stabilization; see Theorems~\ref{thm:main}
and \ref{thm:stabilization} and their proofs in Section~\ref{sec:classical-construction}.
Section~\ref{sec:model-design} shows that requiring the scalar ODE \eqref{eq:headline} for every admissible velocity field uniquely determines the shift and source of the gradient-stabilized level set equation within the class of velocity-independent shifts and sources satisfying the interface consistency conditions.

With a view toward developing the gradient-stabilized velocity extension method into a reliable computational tool for moving-interface problems, we extend the classical and viscosity solvability theories of \cite{BFS,BS} to the equation with feedback. Our main contribution beyond these solvability results is a quantitative analysis of the domains on which classical solutions are determined by the initial level set function.

A basic concept in the study of initial-value problems for PDEs is the domain of dependence: a region in which the prescribed initial data determine the solution without further boundary data. In the level set method, we seek a $C^2$ solution with nonvanishing spatial gradient near the moving interface, so that the normal and curvature can be evaluated from the level set function. For a nonlinear first-order level set equation, the domain on which such a classical solution can be obtained from the initial level set function is generally not known in advance. We therefore prescribe no lateral boundary data in the spatially local initial-value problem considered here. For first-order Hamilton--Jacobi equations with sufficiently smooth Hamiltonians, a domain of dependence for a classical solution can be constructed from characteristic curves issuing from the initial slice: at points whose characteristic curves can be traced backward to that slice without leaving the domain, uniqueness for the characteristic ODE system determines the solution from the initial function. For our equations, we work in the class of $C^2$ solutions with nonvanishing spatial gradient.

The prescribed velocity field, the initial interface and the initial phase regions determine the material interface and its signed distance function. They determine the geometric regularity of the signed distance function independently of the initial level set function and the feedback law. In contrast, the classical initial-value problem for the level set equation uses the initial level set function, which need not be signed distance, and the feedback law as additional data. In our spatially local initial-value problem, the domain is an integral part of the solution concept. We seek a solution $(\Theta,\phi)$, where $\Theta$ is a domain of dependence containing the material interface for all times and $\phi$ is a classical solution of the level set equation on $\Theta$. We distinguish this pair from a geometric pair $(\Theta_{\rm geom},d)$, where $d(t,x)=d_t(x)$ and $\Theta_{\rm geom}$ is a tubular neighborhood on which $d$ is jointly $C^2$. Even when $d$ solves the level set equation throughout such a neighborhood with the prescribed initial data, the characteristic curve through a point of this neighborhood may leave it before reaching the initial slice when traced backward.

An important finding of our analysis is that feedback can control not only the gradient magnitude but also the extent of a domain of dependence. Its width matters for numerical applications, since the evaluation of interface normals and curvatures uses the level set function at grid points near the interface, not just on the interface itself. For signed distance initial data ($\phi^0=d_0$ locally), we quantify this width relative to the geometric width and show how feedback can enlarge the region. For more general initial level set functions, a central question is whether the existence of a geometric tubular neighborhood of uniform width ensures the existence of a solution with a domain of dependence of uniform width, and how feedback affects this relationship. To accommodate general deformations of the material interface, we do not assume that the moving interface satisfies the interior and exterior ball conditions with a common positive radius for all times.

To formulate these questions quantitatively, we introduce two notions of tubular neighborhoods. Write $\Omega$ for the spatial domain, with the precise hypotheses given in Section~\ref{sec:hypotheses}. For $r>0$, let
\[
 \Gam_r(t):=\{x\in\Om:\dist(x,\Gam(t))<r\}.
\]
Throughout this paper, we call $r$, rather than $2r$, the width of $\Gam_r(t)$, i.e., widths are measured from the interface, not across the neighborhood. For a set $\Theta\subset[0,\infty)\times\Om$, write $\Theta_t:=\{x\in\Om:(t,x)\in\Theta\}$ for its spatial slice at time $t$. The signed distance $d_t(x)$ is defined throughout $\Omega$.

We use the term \emph{time-global tubular neighborhood} for a relatively open set $\Theta\subset[0,\infty)\times\Om$ containing $\{(t,x):t\ge0,\ x\in\Gam(t)\}$. By compactness of the spacetime interface over $[0,T]$ for every $T>0$, there is a positive, nonincreasing function $\eps:[0,\infty)\to(0,\infty)$ such that
\[
 \Gam_{\eps(t)}(t)\subset\Theta_t\qquad\text{for all }t\ge0;
\]
see Section~\ref{sec:classical-proofs}. We call any such function an admissible width of $\Theta$. Neither $\Theta$ nor its admissible width is required to be maximal. We say that $\Theta$ has uniform width if it admits a constant positive admissible width.

\begin{definition}[Tubular neighborhoods]\label{def:tubular-neighborhoods}\leavevmode
\begin{enumerate}[label=\textup{(\roman*)}]
\item \textup{\textbf{Geometric tubular neighborhood.}}
A geometric tubular neighborhood is any set of the form
\[
 \Theta_{\mathrm{geom}}=\{(t,x):t\ge0,\ x\in\Gam_{g(t)}(t)\},
\]
where $g:[0,\infty)\to(0,\infty)$ is continuous and satisfies $g(t)<\dist(\Gam(t),\pa\Om)$ for all $t\ge0$, and the signed distance function $(t,x)\mapsto d_t(x)$ belongs to $C^2(\Theta_{\mathrm{geom}};\R)$. We say that it is of constant width if $g$ is constant.
\item \textup{\textbf{Characteristic tubular neighborhood.}} Let $\Theta$ be a time-global tubular neighborhood of the material interface, and let $\phi\in C^2(\Theta;\R)$ be a classical solution of the level set equation under consideration with nonvanishing spatial gradient. We call $\Theta$ a characteristic tubular neighborhood for $\phi$ with respect to this equation if, for every $(t,x)\in\Theta$, the characteristic curve associated with $\phi$ through $(t,x)$ can be traced backward to the initial slice of $\Theta$ without leaving $\Theta$.
\end{enumerate}
\end{definition}

A characteristic tubular neighborhood is thus a domain of dependence of its initial slice for the corresponding equation in the above class of classical solutions. More precisely, for every $(t,x)\in\Theta$, there exists an initial position $\xi\in\Theta_0$ such that
\[
 x(t;\xi)=x,\qquad (s,x(s;\xi))\in\Theta\quad\text{for all }0\le s\le t.
\]
The domain as a whole is time-global. Individual characteristic curves need not remain in it for all forward times. We do not claim that such a domain is maximal or that uniqueness fails outside it. The two notions in Definition~\ref{def:tubular-neighborhoods} are defined independently. A tubular neighborhood may have both properties.

Lower semicontinuity of $g$ would suffice to ensure that $\Theta_{\mathrm{geom}}$ is open in $[0,\infty)\times\Om$, since $\dist(x,\Gam(t))=\min_{z\in\Gam(0)}|x-X(t,0,z)|$ is continuous in $(t,x)$ by compactness of $\Gam(0)$ and continuity of the flow map $X$ (see Section~\ref{sec:hypotheses}). We choose $g$ continuous for convenience in the subsequent analysis. This imposes no additional restriction on the evolution of the material interface: Theorem~\ref{thm:geometry-width}\,\textup{(i)} ensures that the maximal geometric radius defined in \eqref{eq:geometric-radius} has a positive lower bound on every bounded time interval, so that a positive continuous, nonincreasing width function below it can always be chosen.
We do not require $g$ to be maximal, so that the width can be chosen to accommodate the domain of definition of the initial level set function and to study characteristic tubular neighborhoods for nonincreasing or constant widths. The geometric restrictions on the choice of $g$ are investigated in Section~\ref{sec:geometry-width}.
\subsection{Main results and organization of the paper}\label{sec:main-results}

Section~\ref{sec:solvability} states the results on classical solvability and gradient stabilization. For bound-preserving feedback on an interval containing the initial gradient bounds, Theorem~\ref{thm:main} constructs a solution $(\Theta,\phi)$ for the gradient-stabilized level set equation \eqref{eq:general-intro}, with $\Theta$ a characteristic tubular neighborhood of the material interface (Definition~\ref{def:tubular-neighborhoods}\,\textup{(ii)}), possibly shrinking as time increases. The function $\phi$ is uniquely determined by the initial data on this domain.
The zero level set of the classical solution coincides with the interface transported
by the prescribed velocity, the phase signs are preserved,
and the gradient magnitude stays in a compact interval in $(0,\infty)$.
Theorem~\ref{thm:stabilization} describes the long-time behavior:
under asymptotically stabilizing feedback as in Definition~\ref{def:feedback-stability} and Section~\ref{sec:scalar-feedback},
the gradient magnitude $|\nabla\phi(t,\cdot)|$ converges uniformly to a prescribed target $\beta>0$ on $\Theta_t$. For exponentially stabilizing feedback with $f'(\beta)<0$, the decay rate $-\beta f'(\beta)$ is sharp on the interface if $|\nabla\phi^0|\not\equiv\beta$ on $\Gam(0)$. Theorem~\ref{thm:stabilization} also gives relative signed-distance estimates for $\phi(t,x)/d_t(x)$ and an exact scaled signed-distance profile for constant initial gradient magnitude. We use relative rather than absolute signed-distance estimates because an absolute error may tend to zero merely as the tubular neighborhood shrinks, even without convergence of the gradient magnitude to the target.
In particular, under asymptotically stabilizing feedback as above, the gradient magnitude converges to the prescribed target uniformly on the material interface as $t\to\infty$, without requiring the moving interface to satisfy interior and exterior ball conditions with a common positive radius for all times (see \cite[Section~2.4.2]{PrussSimonett2016} for the ball condition).

Our quantitative analysis of domains of dependence is based on the relationship between the characteristic ODE system and geometric normal coordinates near the interface.
The geometric normal coordinate representation introduced in Section~\ref{sec:gradient-control}
provides a natural perspective on our choice of new dependent variables in the characteristic ODE system.
A point $z$ in a geometric tubular neighborhood is represented as $z=\mathcal P_t z+d_t(z)\nabla d_t(z)$, the sum of its nearest interface point and its signed distance times the unit normal at that point.
Analogously, we write the characteristic position as $x(s)=\widehat y(s)+w(s)n(s)$, where $\widehat y(s)$ is the shifted position, $n(s)=p(s)/q(s)$ is the unit momentum direction, and $w(s)=\Phi(s)/q(s)$ is the signed scalar offset, with $q(s)=|p(s)|$ the momentum magnitude. These quantities give a change of dependent variables that decomposes the coupled characteristic ODE system into simpler equations that can be solved successively.
The shifted position $\widehat y(s)$ follows the flow of $v$, and $q(s)$ satisfies the independent scalar ODE \eqref{eq:headline}. Once $\widehat y(s)$ is known, $n(s)$ is determined from its evolution equation independently of the feedback. With $\widehat y(s)$, $q(s)$, and $n(s)$ determined, $w(s)$ satisfies a linear scalar ODE.
The resulting ODE system has a triangular structure
in the sense that each equation involves only its
own unknown and variables that can be determined
beforehand. We refer to this change of variables
and the resulting decomposition as a triangular
reduction of the characteristic ODE system;
see Proposition~\ref{prop:triangular}.

For general initial level set functions, even when $x(s)$ lies in a geometric tubular neighborhood, the shifted position $\widehat y(s)$, signed scalar offset $w(s)$, and unit momentum direction $n(s)$ need not coincide with the nearest interface point $\mathcal P_s x(s)$, signed distance $d_s(x(s))$, and unit normal $\nabla d_s(x(s))$, respectively. The transformed equations allow us to study the evolution of these differences, which is central to our quantitative analysis of the widths of characteristic tubular neighborhoods.

The quantitative results on tubular widths are stated in Section~\ref{sec:tubular-width-results} and proved in Section~\ref{sec:tube-width}.
Theorem~\ref{thm:geometry-width} establishes the joint $C^2$ regularity of the
signed distance and joint $C^1$ regularity of the nearest-point projection
directly from the geometry of the material interface. It characterizes the
extent of geometric tubular neighborhoods and the existence of a uniform width. In \cite[Section~2.1]{BS}, the joint regularity
of the signed distance and the nearest-point projection was obtained through
the construction of a classical solution of the nonlinear velocity extension
level set equation.

For signed distance initial data on the initial slice, $d_t$ is a classical solution of \eqref{eq:VE} and, when $f(1)=0$, of \eqref{eq:general-intro} throughout the geometric tubular neighborhood. This follows from the geometric identity
\[
 \partial_t d_t(x)+v(t,\mathcal P_t x)\cdot\nabla d_t(x)=0
\]
on a geometric tubular neighborhood, together with the identities
$|\nabla d_t|=1$ and $\mathcal P_t x=x-d_t(x)\nabla d_t(x)$.
This gives a direct geometric proof of the classical existence and signed
distance assertions of \cite[Theorem~2.4 and Corollary~2.5]{BS}. For general initial level set functions, the geometric argument does not construct the solution; see \cite[Theorem~2.6]{BS}.

Theorem~\ref{thm:characteristic-coverage} quantifies a domain of dependence for signed distance initial data. In this case we fix a geometric tubular neighborhood $\Theta_{\mathrm{geom}}$ and consider the points from which the characteristic curves of the signed distance solution can be traced backward to the initial slice within $\Theta_{\mathrm{geom}}$. Although the signed distance solution is unchanged by feedback with $f(1)=0$, this characteristic tubular neighborhood depends on the feedback law only through $-f'(1)$. We derive an exact formula for its normal width and show that, for a fixed velocity field and geometric tubular neighborhood, the width is nondecreasing in $-f'(1)\ge0$, with the value at zero giving the width for the standard VEM. Thus, even for the same signed distance solution, feedback can change the domain of dependence. Its normal width may be smaller than the geometric width even when the geometric tubular neighborhood has uniform width. For a nonincreasing geometric width, we obtain an explicit sufficient condition on the feedback strength ensuring that $\Theta_{\mathrm{geom}}$ itself is a characteristic tubular neighborhood for the signed distance solution.

The existence of a geometric tubular neighborhood of uniform width does not, in general, ensure the existence of a solution with a domain of dependence of uniform width. Theorem~\ref{thm:no-uniform-tube} establishes this by constructing a counterexample for the standard VEM and its modification with weak feedback. More precisely, even when the signed distance initial data give a solution with a domain of dependence of uniform width, arbitrarily small smooth perturbations of the initial level set function can rule out the existence of any such solution. The example has a stationary spherical interface and a smooth divergence-free velocity field with zero normal strain on the sphere, so that neither a deterioration of the interface geometry nor a normal compression of the characteristic curves of the signed distance solution accounts for the loss. The obstruction arises from degeneration of the characteristic position map and imposes an exponentially decaying upper bound on every admissible width of the domain of a solution for the perturbed data.

In contrast, Theorem~\ref{thm:uniform-width} shows that, given a geometric tubular neighborhood of uniform width and under the stated regularity assumptions, sufficiently strong feedback with target $1$ ensures the existence of a solution with a domain of uniform width, without requiring the initial level set function to be close to signed distance. Strong feedback allows the level set function at time $t$ to be constructed from characteristic curves whose initial positions are exponentially close to the initial interface as $t$ increases, compensating for the growth of the spatial derivatives of the flow. It also controls $x(s;\xi)$ for $0\le s\le t$, enabling the construction of a characteristic tubular neighborhood of uniform width. Corollary~\ref{cor:uniform-distance-convergence} establishes exponential convergence of the level set function $\phi(t,\cdot)$ and its first and second spatial derivatives $\nabla\phi(t,\cdot)$ and $\nabla^2\phi(t,\cdot)$ to the corresponding quantities for the signed distance function $d_t$, uniformly on the spatial slices of the constructed characteristic tubular neighborhood. In the counterexample of Theorem~\ref{thm:no-uniform-tube}, a uniform width can thus be recovered by increasing the feedback strength while keeping the velocity field and initial level set function fixed.

Numerical level set methods typically evolve the level set function on a fixed grid over the whole spatial domain rather than explicitly construct a possibly shrinking tubular neighborhood. To provide a mathematical basis for such evolution, we regularize the nonlinear terms of the gradient-stabilized level set equation and study the resulting problem in the class of viscosity solutions. The possible loss of a solution with a domain of uniform width (see Section~\ref{sec:tubular-width-results}) is distinct from the singularity of the spatial shift in \eqref{eq:VE} and \eqref{eq:general-intro} at $|\nabla\phi|=0$. We extend the velocity field to the whole space $\R^N$ for evaluation at shifted points outside $\Omega$, regularize the shift to remove this singularity, and, for \eqref{eq:general-intro}, cut off the feedback coefficient to make it bounded and globally Lipschitz. In contrast to the classical initial-value problem, the viscosity problem studied in Section~\ref{sec:global-reg} is formulated on a fixed spatial domain with prescribed boundary data.

Proposition~\ref{thm:global-visc} establishes global-in-time existence and uniqueness of a continuous viscosity solution to this initial-boundary value problem with homogeneous Dirichlet data. For each $t\ge0$, its zero level set within $\Omega$ coincides with the prescribed material interface $\Gamma(t)$, and the prescribed phase signs are preserved. Under \emph{(H1)}, when the hypotheses of Theorem~\ref{thm:main} hold for the restriction of the whole-domain initial data to a neighborhood of the initial interface and the regularization of the shift and the cutoff of the feedback coefficient leave the original equation unchanged along the classical solution, Theorem~\ref{thm:partial-reg} shows that the whole-domain viscosity solution coincides with the $C^2$ solution constructed by the method of characteristics in Theorem~\ref{thm:main} on a possibly smaller characteristic tubular neighborhood $\widetilde\Theta\subset\Theta$. Consequently, the viscosity solution is of class $C^2$ on $\widetilde\Theta$ and inherits the classical gradient bounds and, under asymptotically stabilizing feedback, the convergence estimates for the gradient magnitude toward its prescribed target. The proofs of these whole-domain solvability and partial regularity results
are given in Section~\ref{sec:viscosity-construction}.

\subsection{Complementary methods and related analysis}\label{sec:related}

We now compare the gradient control in \eqref{eq:general-intro} with related methods and mathematical analyses. We first discuss modifications that combine transport and control of the level set profile in physical time.

Coupez \cite{Coupez2007} and Ville, Silva, and Coupez
\cite{VilleSilvaCoupez2011} incorporated hyperbolic redistancing
directly into physical-time transport.
In Coupez's untruncated formulation, the source term
$\lambda S(\phi(t,x))(1-|\nabla\phi(t,x)|)$
is added to the right-hand side of \eqref{eq:linear}, where $S$ is a regularized sign function.
If $S$ is smooth and $S(0)=0$, this source vanishes on the interface,
but it does not cancel the contribution of the velocity gradient to the interfacial gradient evolution.
An Eikonal-residual perturbation has also been tested in a stabilized
finite-element formulation \cite{ToureSoulaimani16}.
An optimal-control formulation determines a source proportional to
$\phi$ by minimizing a regularized Eikonal residual subject to the
transport equation \cite{BastingKuzminShadid2017}.
A distinct monolithic formulation incorporates transport, mass
conservation, and elliptic redistancing into one evolution equation,
rather than a separate auxiliary-time step
\cite{QuezadaMonolithic2019}.

Sabelnikov, Ovsyannikov, and Gorokhovski \cite{Sabelnikov2014}
derived an exact source that vanishes on the interface and preserves
the Eikonal property for signed distance initial data. For passive
transport, it is the difference of the normal velocities at the
evaluation point and its nearest interface point, taken along the
normal determined by the signed distance function. Their local
approximations reintroduce redistancing. Discretizations of the resulting modified level set equation have been tested in prescribed-velocity and
coupled-flow settings \cite{Solomenko2017}.
Fricke et al.\ \cite{FrickeSDPLS} studied a source-term modification that compensates for the contribution of the velocity gradient to preserve
the interfacial gradient magnitude and tested discretizations
including moving contact lines. 
Hamamuki \cite[Section~3]{Hamamuki19} derived a related source-term correction for positively homogeneous Hamilton--Jacobi equations by a first-order approximation of signed distance evolution and rigorously established gradient estimates on the interface in the class of viscosity solutions. 
Bothe, Fricke, and Soga \cite{BFS} proved that the
source-term modification preserves the gradient magnitude along
characteristic curves on the interface. They also established classical
well-posedness in a time-global tubular neighborhood, existence and
uniqueness of a continuous viscosity solution for a whole-domain initial-boundary value problem with a modified source term, and local agreement of this viscosity solution with the $C^2$ solution constructed by the method of characteristics. 

Adalsteinsson and Sethian \cite{AJS} constructed extension velocities
by fast marching, and Chopp \cite{Chopp09} examined their
characteristic geometry. Shifted-point formulas for signed distance
evolution appear in Zhao et al.\ \cite{Zhao1996} and Gomes and
Faugeras \cite{GomesFaugeras2000}.
In contrast to the interfacial gradient preservation of the source-term modification in \cite{BFS}, the standard velocity extension level set equation \eqref{eq:VE} analyzed in \cite{BS} preserves the gradient magnitude along classical characteristic curves throughout a neighborhood of the interface. Our modification prescribes the autonomous evolution of the gradient magnitude throughout such a neighborhood. The corresponding analysis of tubular widths is given in Sections~\ref{sec:tubular-width-results} and \ref{sec:tube-width}.

Finite-volume experiments with
velocity-gradient-dependent and radial source terms \cite{MFBsdpls2026}, and tests of radial
sources and velocity extension separately and jointly in a
mesh-dependent neighborhood \cite{MBgradient}, provide further
numerical assessments.

The method studied above controls the level set gradient
during transport in physical time. A different approach
is to reconstruct the level set profile in a separate step.
Standard redistancing uses an auxiliary Hamilton--Jacobi
evolution to recover signed distance
\cite{SussmanFatemi99,SSO}, while geometric reinitialization
provides another approach \cite{Papillon2026}.
See also the review \cite{Shakoor2025}.
Li, Xu, and Spagnolie \cite{LiXuSpagnolie2017} instead
reconstruct a profile that retains a possibly nonunit
gradient magnitude on the interface.

Other numerical methods address interface advection and
phase-volume conservation. Surveys discuss these methods
and alternative interface representations
\cite{GarciaVillalba2025,Gibou2018,MaricKotheBothe2020}.
Approaches to interface transport include high-resolution
Eulerian schemes \cite{JiangPeng2000}, semi-Lagrangian
schemes \cite{Strain1999}, particle level set methods
\cite{Enright2002}, and gradient-augmented transport
\cite{Nave2010}. Phase-volume errors are addressed by
conservative indicator transport \cite{Olsson2005},
coupled level set/volume-of-fluid methods
\cite{SussmanPuckett2000}, and volume constraints
\cite{Khedkar2025}.

Related mathematical analyses include the work of
Hamamuki and Ntovoris \cite{HamamukiNtovoris16},
who connect transport and reinitialization and establish
a signed distance limit. Hamamuki and Hirose
\cite{HamamukiHirose23} establish lower gradient bounds
for viscosity solutions under convexity assumptions,
while Hirose \cite{Hirose25} studies convex
solution-dependent Hamiltonians. These convexity
assumptions do not generally apply to the shifted
Hamiltonian considered here.

\section{Structural characterization of modifications of the level set equation}\label{sec:model-design}

Within the classes of spatial shifts in the argument of $v$ and right-hand-side sources considered below, we derive the structure of the gradient-stabilized level set equation by requiring preservation of the interface motion and the prescribed scalar ODE \eqref{eq:headline} for the momentum magnitude $q=|p|$, for every admissible velocity field $v$.
The Hamilton--Jacobi form of a level set equation allows its
structure to be examined through the characteristic ODE system,
without first establishing existence of solutions to the PDE.
Consider the general contact-type Hamilton--Jacobi equation
\[
 \partial_t\phi(t,x)+H(t,x,\nabla\phi(t,x),\phi(t,x))=0.
\]
For a smooth Hamiltonian, the associated contact
characteristic ODE system \cite[Section~3.2]{Evans} is
\begin{equation}\label{eq:char-general}
\begin{aligned}\begin{cases}
 \frac{\mathrm{d}}{\mathrm{d} s} x(s)&=\partial_p H(s,x(s),p(s),\Phi(s)),\\
 \frac{\mathrm{d}}{\mathrm{d} s} p(s)&=-\partial_x H(s,x(s),p(s),\Phi(s))
           -\partial_\Phi H(s,x(s),p(s),\Phi(s))p(s),\\
 \frac{\mathrm{d}}{\mathrm{d} s}\Phi(s)&=\partial_p H(s,x(s),p(s),\Phi(s))\cdot p(s)
             -H(s,x(s),p(s),\Phi(s)).
\end{cases}
\end{aligned}
\end{equation}

We regard $H$ as the Hamiltonian of a general
first-order modification of \eqref{eq:linear}.
To ensure that the modified equation gives the same normal velocity as \eqref{eq:linear} at the zero level set for arbitrary nondegenerate defining functions, we impose the pointwise interface consistency condition
\[
H(t,x,p,0)=v(t,x)\cdot p\qquad \text{for all }t\ge0,\ x\in\Om,\ p\ne0.
\]
Differentiating this identity in $p$ yields
$\partial_p H(t,x,p,0)=v(t,x)$.
Thus, when $\Phi(s)=0$, the characteristic ODE system
\eqref{eq:char-general} gives
$\frac{\mathrm{d}}{\mathrm{d} s} x(s)=v(s,x(s))$ and $\frac{\mathrm{d}}{\mathrm{d} s}\Phi(s)=0$.
By uniqueness for the characteristic ODE system,
$\Phi(s)$ remains zero if $\Phi(0)=0$ and cannot reach zero
if $\Phi(0)\ne0$.
Hence the sign of $\Phi(s)$ is preserved throughout its
interval of existence.
These properties will be used in the construction of classical solutions
to establish preservation of the material interface and phase signs.

Along a characteristic curve associated with a classical solution $\phi$ of the PDE, we have $p(s)=\nabla\phi(s,x(s))$ and $\Phi(s)=\phi(s,x(s))$. Therefore, controlling the gradient
magnitude amounts to controlling $q(s):=|p(s)|$. For $p(s)\ne0$, set $n(s):=p(s)/|p(s)|$. The
characteristic equation for $p(s)$ then gives
\begin{align}\label{eq-q}
 \frac{\mathrm{d}}{\mathrm{d} s} q(s)=-n(s)\cdot \partial_x H(s,x(s),p(s),\Phi(s))
             -q(s)\partial_\Phi H(s,x(s),p(s),\Phi(s)).
\end{align}
Consider a velocity-independent shift
$S:\R\times(\R^N\setminus\{0\})\to\R^N$
and a velocity-independent source
$G:\R\times(\R^N\setminus\{0\})\to\R$,
whose arguments $\Phi$ and $p$ are the characteristic value and momentum,
respectively.
We impose the interface consistency conditions
\[
 S(0,p)=0,\qquad G(0,p)=0.
\]
Within this class, consider smooth Hamiltonians of the form
\[
 H_{S,G}(t,x,p,\Phi)
 :=v(t,x-S(\Phi,p))\cdot p-G(\Phi,p)\qquad \text{for }p\ne0,
\]
where $t\ge0$, $x\in\R^N$, $p\ne0$, $\Phi\in\R$, and $x-S(\Phi,p)\in\Om$. Then it holds that 
$H_{S,G}(t,x,p,0)=v(t,x)\cdot p$, as required above. 
The equation \eqref{eq-q} becomes
\begin{equation}\label{eq-q2}
 \frac{\mathrm{d}}{\mathrm{d} s} q(s)
 =\bigl[q(s)\,\partial_\Phi S(\Phi(s),p(s))-n(s)\bigr]
       \cdot\bigl[\nabla v(s,x(s)-S(\Phi(s),p(s)))^{\T}p(s)\bigr] +q(s)\,\partial_\Phi G(\Phi(s),p(s)).
\end{equation}
The prescribed velocity field determines the motion of the material
interface, but this motion does not determine the gradient magnitude
of its defining level set function. We therefore seek to prescribe the
evolution of the gradient magnitude independently of the velocity field,
without altering the motion of the material interface. We seek this
control not only on the interface but also in a neighborhood of it.
Indeed, fix $t\ge0$ and let $0<r\le\dist(\Gam(t),\pa\Om)$. A function
$u\in C^2(\Gam_r(t);\R)$ with zero level set $\Gam(t)$, positive in
$\Gam_r(t)\cap\Om^+(t)$ and negative in $\Gam_r(t)\cap\Om^-(t)$,
equals $d_t$ on $\Gam_r(t)$ if and only if $|\nabla u|\equiv1$ there;
see Theorem~\ref{thm:geometry-width}\,\textup{(ii)}.

We therefore require \eqref{eq:headline} as a structural identity for
every admissible velocity field $v$, including at states with $\Phi\ne0$,
and use \eqref{eq-q2} to derive the unique forms of $S$ and $G$ within the
above class. For $q>0$, the form $qf(q)$ in \eqref{eq:headline} does not
restrict the choice of an autonomous scalar ODE with a $C^2$ right-hand side.

First, the right-hand side of \eqref{eq-q2} must be independent of $v$
at each fixed state $(t,x,p,\Phi)$. Since $S$ and $G$ are independent of
$v$, comparison with $v\equiv0$ shows that the first term on the
right-hand side of \eqref{eq-q2} must vanish for every admissible
velocity field. At an interior shifted point $x-S(\Phi,p)$, the spatial
derivative of $v$ can be prescribed arbitrarily by choosing a smooth
velocity field compactly supported in $\Omega$. Since $p\ne0$, this gives
\[
 \partial_\Phi S(\Phi,p)=\frac{p}{|p|^2}.
\]
Integrating in $\Phi$ from zero and using $S(0,p)=0$, we obtain
\[
 S(\Phi,p)=\frac{\Phi p}{|p|^2}.
\]
Thus the velocity extension shift is uniquely determined within this
class by the cancellation of the velocity-dependent contribution to
\eqref{eq-q2}, without specifying the autonomous scalar ODE.

With this shift, \eqref{eq-q2} reduces to
\[
 \frac{\mathrm{d}}{\mathrm{d} s} q(s)=q(s)\partial_\Phi G(\Phi(s),p(s)).
\]
The right-hand side may still depend on $\Phi(s)$ and the direction of
$p(s)$. To prescribe a closed evolution law for $q(s)$, we require
\eqref{eq:headline}, which gives $\partial_\Phi G(\Phi,p)=f(|p|)$.
Integrating in $\Phi$ and using $G(0,p)=0$, we obtain
\[
 G(\Phi,p)=\Phi f(|p|).
\]
Conversely, these choices of $S$ and $G$ give the prescribed scalar ODE
\eqref{eq:headline} by \eqref{eq-q2}. The choice of feedback then determines
which of the properties in Definition~\ref{def:feedback-stability} hold; see Section~\ref{sec:scalar-feedback}.
The resulting Hamiltonian is
\begin{equation}\label{eq:Hamiltonian}
 H(t,x,p,\Phi)
 :=v\Big(t,x-\Phi\frac{p}{|p|^2}\Big)\cdot p
 -\Phi f(|p|).
\end{equation}
In particular, $f\equiv0$ (and hence $G\equiv0$) gives the
standard velocity extension level set equation \eqref{eq:VE}.
In the absence of a source, requiring $\frac{\mathrm{d}}{\mathrm{d} s} q=0$ throughout an interface
neighborhood for every admissible velocity field thus uniquely determines
the shift among velocity-independent shifts satisfying $S(0,p)=0$.
The shift motivated by the approximation of the nearest-point projection
is therefore also characterized by gradient-magnitude preservation
within this class.

If the structural identity \eqref{eq:headline} were required
only at $\Phi=0$, the above argument would determine only
$\partial_\Phi S(0,p)=p/|p|^2$ and $\partial_\Phi G(0,p)=f(|p|)$,
leaving the dependence on $\Phi$ away from zero undetermined.

\indent We next remove the spatial shift and seek gradient
control through a source alone. Here we use the same
symbol $G$ for a more general source, allowing dependence on $t$ and $x$
and on the prescribed velocity field. Consider
\[
H(t,x,p,\Phi):=v(t,x)\cdot p-G(t,x,\Phi,p),
\qquad G(t,x,0,p)=0.
\]
Since $\partial_x G(t,x,0,p)=0$,
the scalar ODE \eqref{eq-q} for $q(s)$ gives, on $\Phi(s)=0$,
\[
\frac{\mathrm{d}}{\mathrm{d} s} q(s)
=-q(s)\,n(s)\cdot[\nabla v(s,x(s))n(s)]
+q(s)\,\partial_\Phi G(s,x(s),0,p(s)).
\]
Thus the prescribed interfacial law
$\frac{\mathrm{d}}{\mathrm{d} s} q=qf(q)$ requires
\[
\partial_\Phi G(t,x,0,p)
=n\cdot[\nabla v(t,x)n]+f(q),
\qquad q:=|p|,\quad n:=p/|p|.
\]
Together with $G(t,x,0,p)=0$, this condition determines the value of $G$
and its first derivative with respect to $\Phi$ at $\Phi=0$, but does not
determine $G$ away from $\Phi=0$.
Choosing $G$ to be linear in $\Phi$ gives a source-term modification based on the velocity-gradient correction studied by
Fricke et al.~\cite{FrickeSDPLS} and
Bothe, Fricke, and Soga~\cite{BFS}; see also
Hamamuki~\cite[Section~3]{Hamamuki19}.
The resulting Hamiltonian is
\begin{equation}\label{eq:strain-local}
H(t,x,p,\Phi)
:=v(t,x)\cdot p
-\Phi\bigl(n\cdot[\nabla v(t,x)n]+f(q)\bigr), 
\end{equation}
The relation to the shifted Hamiltonian \eqref{eq:Hamiltonian} can be seen
from the fundamental theorem of calculus. Whenever the segment joining
$x$ and $x-\Phi p/|p|^2$ lies in $\Om$, the shifted Hamiltonian satisfies
\[
 H(t,x,p,\Phi)={}v(t,x)\cdot p-\Phi f(q)
 -\Phi\int_0^1 n\cdot\left[\nabla v\left(t,x-\theta\frac{\Phi p}{q^2}\right)n\right]\,\mathrm{d}\theta.
\]
Replacing the average of $n\cdot[\nabla v\,n]$ along the shift segment by its value at $x$ gives
\eqref{eq:strain-local}, the first-order expansion of
\eqref{eq:Hamiltonian} in $\Phi$.
Along a characteristic curve
$(x(s),p(s),\Phi(s))$ of \eqref{eq:strain-local},
$q(s)=|p(s)|$ satisfies 
\begin{equation*}
\frac{\mathrm{d}}{\mathrm{d} s} q(s)=q(s)f(q(s))
+\Phi(s)\sum_{i,j=1}^{N}
n_i(s)n_j(s)\,
n(s)\cdot\partial_{x_i x_j}^{2}v(s,x(s)).
\end{equation*}
The additional term vanishes on the interface but may persist away
from it. Thus, in general, the source-term modification \eqref{eq:strain-local} guarantees the prescribed scalar ODE $\frac{\mathrm{d}}{\mathrm{d} s} q=qf(q)$ only along characteristic curves on the interface.

\section{Classical solvability and gradient stabilization}\label{sec:solvability}

\subsection{Domain, interface, and velocity hypotheses}\label{sec:hypotheses}

Let $\Om\subset\R^N$, $N\ge2$, be a bounded, connected open set.
We assume that the prescribed velocity field $v$ satisfies the following
conditions:
\begin{description}[leftmargin=12mm,labelwidth=9mm]
\item[(H1)] $v\in C^0([0,\infty)\times\overline\Om;\R^N)\cap C^1([0,\infty)\times\Om;\R^N)$; $v$ is globally Lipschitz in $x$ on $\overline\Om$, uniformly for $t\ge0$; the spatial derivatives of $v$ up to order two exist and are continuous on $[0,\infty)\times\Om$.
\item[(H2)] $\pm v(t,x)$ belongs to the Bouligand contingent cone
$T_{\pa\Om}(x)$ for every $(t,x)\in[0,\infty)\times\pa\Om$, where 
for a closed set $K$ and $x\in K$, this cone is
\[
 T_K(x){:=}
 \left\{z\in\R^N:\liminf_{h\downarrow0}
 \frac{\dist(x+hz,K)}{h}=0\right\}.
\]
\end{description}
Let $X(s,t,\xi)$ denote the flow map of the ODE $x'(s)=v(s,x(s))$.
Thus, the solution with $x(t)=\xi$ is given by
$x(s)=X(s,t,\xi)$.
The solution of the standard level set equation
\eqref{eq:linear} with initial data $\phi^0$ is
\[
\phi(t,x)=\phi^0(X(0,t,x)),
\]
wherever the initial data are defined.
By the closed-set flow invariance theorem, (H2) implies
forward and backward invariance of $\partial\Omega$
under $X$. Spatial Lipschitz continuity and uniqueness
prevent interior trajectories from reaching
$\partial\Omega$ in finite time. Thus
$\Omega$, $\partial\Omega$, and $\overline\Omega$
are invariant \cite[Lemma~2.1 and Appendix~2]{BFS}.
By (H1), the flow equation and its spatial variational
 equations give joint $C^2$ regularity of $(s,\xi)\mapsto X(s,0,\xi)$.
 The flow property and the inverse function theorem then yield
 $X\in C^2([0,\infty)^2\times\Om;\R^N)$, with one-sided time derivatives
 at zero. For each $s,t\ge0$, the map
$X(s,t,\cdot):\Omega\to\Omega$
is a $C^2$ diffeomorphism.

Let $\Om^+(0)\Subset\Om$ be open and assume that
$\Gam(0):=\pa\Om^+(0)$ is a compact closed $C^2$ hypersurface.  Set $\Om^-(0):=\Om\setminus\bigl(\Om^+(0)\cup\Gam(0)\bigr)$
and $\Om^\pm(t):=X(t,0,\Om^\pm(0))$, and define $\Gam(t):=X(t,0,\Gam(0))$.
Let $\phi^0\in C^2(U^0;\R)$ on an open neighborhood $U^0\subset\Om$ of $\Gam(0)$ and suppose
\begin{equation}\label{eq:init}
 \{x\in U^0:\phi^0(x)=0\}=\Gam(0),\qquad
 \grad\phi^0(x)\ne0\quad\text{for all }x\in\Gam(0),
\end{equation}
with the orientation convention
\begin{equation}\label{eq:local-sign}
 \phi^0(x)>0\quad\text{for all }x\in U^0\cap\Om^+(0),\qquad \phi^0(x)<0\quad\text{for all }x\in U^0\cap\Om^-(0).
\end{equation}
After shrinking $U^0$ if necessary, we have
\[
 0<\inf_{\xi\in U^0}|\nabla\phi^0(\xi)|\le
 \sup_{\xi\in U^0}|\nabla\phi^0(\xi)|<\infty,
\]
and
\begin{equation*}
 \xi-\phi^0(\xi)
 \frac{\grad\phi^0(\xi)}{|\grad\phi^0(\xi)|^2}
 \in\Om\qquad\text{for all }\xi\in U^0.
\end{equation*}

We use time-global tubular neighborhoods and admissible widths with the convention preceding Definition~\ref{def:tubular-neighborhoods}.

\subsection{Scalar feedback dynamics}\label{sec:scalar-feedback}

The scalar ODE \eqref{eq:headline} determines both the
admissible range and the long-time behavior of the gradient magnitude.
We characterize the properties of feedback laws in
Definition~\ref{def:feedback-stability} in terms of conditions on $f$.
Let $f\in C^2((0,\infty);\R)$, and let $q(s;r)$ denote the maximal solution of \eqref{eq:headline} with $q(0;r)=r>0$. Choose the endpoints of a compact positive interval containing the initial gradient magnitudes such that
\begin{equation}\label{eq:trap-signs}
 0<\underline q\le\inf_{\xi\in U^0}|\nabla\phi^0(\xi)|\le\sup_{\xi\in U^0}|\nabla\phi^0(\xi)|\le\overline q<\infty,\qquad
 f(\underline q)\ge0,\qquad f(\overline q)\le0.
\end{equation}
The latter two inequalities in \eqref{eq:trap-signs} are necessary for positive invariance of $[\underline q,\overline q]$, as can be seen by considering solutions starting at its endpoints. They are also sufficient, since the vector field $qf(q)$ points inward or is zero there. Hence every solution starting in $[\underline q,\overline q]$ exists for all $s\ge0$ and stays there. In this case $f$ is a bound-preserving feedback law on $[\underline q,\overline q]$. No growth condition on $f$ is needed.

For asymptotic stability with target $\beta>0$, we use the following
sign condition, independent of the initial gradient interval:
\begin{equation}\label{eq:stabilizing}
 f(\beta)=0,\qquad
 (q-\beta)f(q)<0
 \quad\text{for all }q>0\text{ with }q\ne\beta.
\end{equation}
Every positive solution remains between its initial value $r$ and $\beta$ and hence exists globally. Moreover,
\[
 \frac{\mathrm{d}}{\mathrm{d} s}(q(s;r)-\beta)^2
 =2q(s;r)(q(s;r)-\beta)f(q(s;r))<0
 \qquad\text{whenever }q(s;r)\ne\beta.
\]
By monotonicity and the fact that $\beta$ is the only positive equilibrium, $q(s;r)$ converges to $\beta$.
By uniqueness, solutions of the scalar ODE preserve the order of their initial values. In particular,
\[
 q\left(s;\inf_{\zeta\in U^0}|\nabla\phi^0(\zeta)|\right)\le q(s;|\nabla\phi^0(\xi)|)\le q\left(s;\sup_{\zeta\in U^0}|\nabla\phi^0(\zeta)|\right)
\]
for all $s\ge0$ and $\xi\in U^0$. The endpoint solutions converge to $\beta$, so convergence is uniform over the initial gradient range. More generally, on any compact positive interval the supremum of $|q(s;r)-\beta|$ over initial values $r$ in that interval equals the maximum of the two endpoint errors.
For asymptotically stabilizing feedback we may choose
\[
 \underline q=\min\left\{\beta,\inf_{\xi\in U^0}|\nabla\phi^0(\xi)|\right\},\qquad
 \overline q=\max\left\{\beta,\sup_{\xi\in U^0}|\nabla\phi^0(\xi)|\right\}.
\]
Then \eqref{eq:trap-signs} holds. In these formulas, the infimum and supremum of the initial gradient magnitude can be replaced by any positive lower bound and finite upper bound, respectively.

Thus $f$ is an asymptotically stabilizing feedback law on this interval with target $\beta$. For a given compact positive interval containing $\beta$, only
the restriction of \eqref{eq:stabilizing} to that interval is needed
for asymptotic stability there. Conversely, convergence of all solutions
in the interval to $\beta$ requires $f(\beta)=0$ and the strict sign
condition at every other point of the interval. Indeed, if $r\ne\beta$ and $rf(r)$ is zero or has the same sign as $r-\beta$, the solution starting at $r$ cannot converge to $\beta$, by uniqueness of the scalar ODE. Thus \eqref{eq:stabilizing} is a
sufficient condition that does not require specifying an interval in advance.

Under \eqref{eq:stabilizing}, if $f'(\beta)<0$, the linearized decay rate at $\beta$ is
$\lambda:=-\beta f'(\beta)>0$. Define the decay coefficient
\[
 a(q):=\begin{cases}
 -qf(q)/(q-\beta),&q\ne\beta,\\
 \lambda,&q=\beta.
 \end{cases}
\]
By \eqref{eq:stabilizing} and $f\in C^2((0,\infty);\R)$, we have $a>0$ and $a\in C^1((0,\infty);\R)$. On the invariant interval $[\underline q,\overline q]$ containing $\beta$, its minimum is positive and at most $\lambda$. By the definition of $a$,
\[
 \frac{\mathrm{d}}{\mathrm{d} s}(q(s;r)-\beta)=-a(q(s;r))(q(s;r)-\beta).
\]
Integration gives
\[
 q(s;r)-\beta=(r-\beta)\exp\left(-\int_0^s a(q(\tau;r))\,\mathrm{d}\tau\right).
\]
In particular, $|q(s;r)-\beta|\le |r-\beta|\exp(-s\min_{q\in[\underline q,\overline q]}a(q))$. Multiplying the identity by $e^{\lambda s}$ gives
\begin{equation}\label{eq:scalar-rescaled-identity}
 e^{\lambda s}(q(s;r)-\beta)=(r-\beta)\exp\left(\int_0^s[\lambda-a(q(\tau;r))]\,\mathrm{d}\tau\right).
\end{equation}
Since $a(\beta)=\lambda$ and $a$ is Lipschitz on $[\underline q,\overline q]$, the integrand is bounded in absolute value by
$\Lip(a|_{[\underline q,\overline q]})|q(\tau;r)-\beta|$, which decays exponentially by the preceding estimate, uniformly for $r\in[\underline q,\overline q]$.

Thus the integral in \eqref{eq:scalar-rescaled-identity} converges with uniformly vanishing tails for $r\in [\underline q,\overline q]$. Consequently, $e^{\lambda s}(q(s;r)-\beta)$ has a uniform limit as $s\to\infty$, nonzero when $r\ne\beta$. In particular, for a constant $C>0$ independent of $r$,
\[
 |q(s;r)-\beta|\le C|r-\beta|e^{-\lambda s}
 \qquad\text{for all }s\ge0,\ r\in [\underline q,\overline q].
\]
Thus $f$ is an exponentially stabilizing feedback law on $[\underline q,\overline q]$ with target $\beta$, and
$\lambda$ is sharp for every nonstationary solution. Choosing the interval with endpoints as above shows that the constant for initial gradient magnitudes depends only on $f$, $\beta$, and their initial bounds.
 Conversely, exponential stability on any
nontrivial interval containing $\beta$ requires $f'(\beta)<0$:
letting $r\to\beta$ within the interval in the defining estimate gives
$\partial_r q(s;\beta)=e^{\beta f'(\beta)s}\le Ce^{-\lambda s}$
for all $s\ge0$, where $\lambda>0$ is the rate in that estimate. If the interval consists only of the target $\beta$, the estimate is trivial. The negative derivative is still assumed when
we specify a positive linearized decay rate.

An asymptotically stabilizing feedback law need not be exponentially stabilizing. The
sign condition \eqref{eq:stabilizing} also permits
$f'(\beta)=0$: for example, $f(q):=-(q-\beta)^3$ gives
$|q(s;r)-\beta|\sim(2\beta s)^{-1/2}$ as $s\to\infty$ for $r\ne\beta$,
since $\frac{\mathrm{d}}{\mathrm{d} s}(q(s;r)-\beta)^{-2}=2q(s;r)\to2\beta$.\footnote{Throughout this paper, $A(t)\sim B(t)$ as $t\to\infty$ means that $A(t)/B(t)\to1$ as $t\to\infty$.}

\subsection{Global-in-time spatially local classical solvability and gradient stabilization}

We first use bound-preserving feedback to establish classical solvability and gradient bounds, then use asymptotically and exponentially stabilizing feedback to study gradient stabilization as $t\to\infty$ (see Definition~\ref{def:feedback-stability}). Under the hypotheses of Section~\ref{sec:hypotheses} and condition \eqref{eq:trap-signs}, we seek a pair $(\Theta,\phi)$ with $\Theta_0\subset U^0$ and $\Theta$ a characteristic tubular neighborhood for a jointly $C^2$ solution $\phi\in C^2(\Theta;\R)$ of the following initial-value problem:
\begin{equation}\label{eq:GSVE}
 \left\{
 \begin{aligned}
 \partial_t\phi(t,x)
 &+v\!\left(t,x-\frac{\phi(t,x)\grad\phi(t,x)}{|\grad\phi(t,x)|^2}\right)\!\cdot\grad\phi(t,x)
 =\phi(t,x)\,f(|\grad\phi(t,x)|),\\
 \phi(0,x)&=\phi^0(x),
 \end{aligned}
 \right.
\end{equation}
where the equation is imposed on $\Theta$ and the initial condition on $\Theta_0$. We require $|\grad\phi|>0$ and $x-\phi\grad\phi/|\grad\phi|^2\in\Om$ throughout $\Theta$, so that the original equation is well defined. No lateral boundary data are prescribed. We call such a pair $(\Theta,\phi)$ a solution of \eqref{eq:GSVE}. The function $\phi$ is unique on the constructed domain $\Theta$ in the class of jointly $C^2$ solutions of the same equation with nonvanishing spatial gradient, shifted position in $\Om$, and the prescribed initial data: the characteristic curves of $\phi$ can be traced back to the initial slice, and uniqueness and continuation for the characteristic ODE system give agreement along them, as in the proof of Theorem~\ref{thm:main}. This does not assert uniqueness of the domain $\Theta$. 
The Hamiltonian of this problem is given in \eqref{eq:Hamiltonian}.
For each $\xi\in U^0$, we denote by
$(x(\cdot;\xi),p(\cdot;\xi),\Phi(\cdot;\xi))$ the characteristic curve
for the Hamiltonian \eqref{eq:Hamiltonian} with initial conditions
\[
 x(0;\xi)=\xi,\qquad p(0;\xi)=\grad\phi^0(\xi),\qquad
 \Phi(0;\xi)=\phi^0(\xi).
\]
Here $\xi$ is the initial position of the characteristic curve.
These characteristic curves are constructed in Section~\ref{sec:classical-construction}.
The following theorem establishes classical solvability and
uniqueness, preservation of the material interface and phase
signs, and gradient bounds.

\Needspace{8\baselineskip}
\begin{theorem}[Classical solvability, uniqueness, and gradient bounds]\label{thm:main}
Assume the hypotheses of Section~\ref{sec:hypotheses}. Suppose that $f\in C^2((0,\infty);\R)$ and an interval
$[\underline q,\overline q]$ satisfy \eqref{eq:trap-signs}
(bound-preserving feedback on $[\underline q,\overline q]$ in the sense of Definition~\ref{def:feedback-stability}\,\textup{(i)}).
Then there exists a solution $(\Theta,\phi)$ of \eqref{eq:GSVE} in the above sense,
with derivatives at $t=0$ understood from the right, such that:
\begin{enumerate}[label=\textup{(\roman*)}]
\item the zero level set coincides with the material interface,
$\{x:(t,x)\in\Theta,\ \phi(t,x)=0\}=\Gam(t)$;
\item $\phi(t,\cdot)>0$ in $\Theta_t\cap\Om^+(t)$ and $\phi(t,\cdot)<0$ in $\Theta_t\cap\Om^-(t)$ for all $t\ge0$;
\item the spatial gradient of $\phi$ obeys
\begin{equation}\label{eq:q-main-general}
 \underline q\le|\grad\phi(t,x)|\le\overline q
 \qquad\text{for all }(t,x)\in\Theta.
\end{equation}
More precisely, for each $(t,x)\in\Theta$,
$|\grad\phi(t,x)|=q(t;|\grad\phi^0(\xi)|)$ holds, where $\xi\in\Theta_0$ is the initial position of the characteristic curve of $\phi$ through $(t,x)$. 
By order preservation for the scalar ODE,
\[
 q\left(t;\inf_{\xi\in U^0}|\nabla\phi^0(\xi)|\right)\le |\grad\phi(t,x)|\le q\left(t;\sup_{\xi\in U^0}|\nabla\phi^0(\xi)|\right)
 \qquad\text{for all }(t,x)\in\Theta.
\]
\item $\phi$ is unique in the class of jointly $C^2$ solutions of \eqref{eq:GSVE} on $\Theta$ with nonvanishing spatial gradient, shifted position in $\Om$, and the prescribed initial level set function $\phi^0|_{\Theta_0}$.
\end{enumerate}
\end{theorem}

By Theorem~\ref{thm:main}\,\textup{(iii)}, the gradient magnitude satisfies $|\nabla\phi(t,x)|=q(t;|\nabla\phi^0(\xi)|)$, where $\xi$ is the corresponding initial position. Thus the positive invariance of the interval in
\eqref{eq:trap-signs} gives uniform bounds for the gradient magnitude,
while asymptotically and exponentially stabilizing feedback laws yield uniform
convergence and decay estimates for the gradient magnitude on the constructed
tubular neighborhood.
We also show that gradient stabilization brings the level set profile
close to a scaled signed distance near the interface.

\Needspace{6\baselineskip}
\begin{theorem}[Gradient stabilization and signed-distance profiles]\label{thm:stabilization}
Under the hypotheses of Theorem~\ref{thm:main}, let $\phi$ be the classical solution constructed in that theorem on $\Theta$, and let $d_t$ be the signed distance
to $\Gamma(t)$, positive in $\Omega^+(t)$.
\begin{enumerate}[label=\textup{(\roman*)}]
\item \emph{Gradient stabilization.}
If \eqref{eq:stabilizing} holds for some $\beta>0$ (the asymptotically stabilizing feedback case), then the following estimate holds for all $t\ge0$:
\begin{equation}\label{eq:q-to-beta}
 \sup_{x\in\Theta_t}\bigl||\nabla\phi(t,x)|-\beta\bigr|\le\max\left\{\left|q\left(t;\inf_{\xi\in U^0}|\nabla\phi^0(\xi)|\right)-\beta\right|,\ \left|q\left(t;\sup_{\xi\in U^0}|\nabla\phi^0(\xi)|\right)-\beta\right|\right\}.
\end{equation}

The right-hand side tends to zero as $t\to\infty$. It depends only on the feedback law and the initial gradient bounds.
If also $f'(\beta)<0$ (the exponentially stabilizing feedback case), set $\lambda:=-\beta f'(\beta)>0$ and
$D_0:=\sup_{\xi\in U^0}\bigl||\nabla\phi^0(\xi)|-\beta\bigr|$.
For a constant $C>0$ depending only on $f$, $\beta$, and the initial
gradient bounds,
\begin{equation}\label{eq:exp-sharp}
 \sup_{x\in\Theta_t}\bigl||\nabla\phi(t,x)|-\beta\bigr|
 \le CD_0e^{-\lambda t}\qquad\text{for all }t\ge0.
\end{equation}

For $\xi\in\Gamma(0)$, set
\[
 A_0(\xi):=\lim_{t\to\infty}e^{\lambda t}
 \bigl(q(t;|\nabla\phi^0(\xi)|)-\beta\bigr).
\]
This limit exists, and $A_0(\xi)\ne0$ if
$|\nabla\phi^0(\xi)|\ne\beta$. More precisely,
\begin{equation}\label{eq:interface-asymptotic}
 |\nabla\phi(t,X(t,0,\xi))|-\beta
 =A_0(\xi)e^{-\lambda t}+o(e^{-\lambda t})
 \quad\text{uniformly for }\xi\in\Gamma(0).
\end{equation}
Consequently, if $|\nabla\phi^0|\not\equiv\beta$ on $\Gamma(0)$, the rate $\lambda$ is sharp on the interface. If $|\nabla\phi^0|\equiv\beta$ on $\Gamma(0)$, then $|\nabla\phi(t,\cdot)|\equiv\beta$ on $\Gamma(t)$ for all $t\ge0$.

\item \emph{Signed-distance behavior.}
Choose a positive, continuous, nonincreasing function $r(t)$
such that
\[
 \overline{\Gamma_{r(t)}(t)}\subset\Theta_t,\qquad
 r(t)<\dist(\Gamma(t),\partial\Omega)
\]
for all $t\ge0$. Such a function exists by the admissible width convention and compactness of the moving interface on bounded time intervals; see Section~\ref{sec:classical-proofs}.
For bound-preserving feedback as in \eqref{eq:trap-signs},
without assuming \eqref{eq:stabilizing}, one has
\begin{equation}\label{eq:distance-defect}
 \inf_{y\in\Theta_t}|\nabla\phi(t,y)|
 \le \frac{\phi(t,x)}{d_t(x)}
 \le \sup_{y\in\Theta_t}|\nabla\phi(t,y)|
\end{equation}
for all $t\ge0$ and
$x\in\Gamma_{r(t)/(1+\overline q/\underline q)}(t)\setminus\Gamma(t)$.

If \eqref{eq:stabilizing} holds for some $\beta>0$, then
\[
 \left|\frac{\phi(t,x)}{d_t(x)}-\beta\right|
 \le \sup_{y\in\Theta_t}\bigl||\nabla\phi(t,y)|-\beta\bigr|.
\]
Hence, by \textup{(i)}, the ratio converges uniformly to $\beta$
on this neighborhood outside $\Gamma(t)$ as $t\to\infty$,
with error $O(e^{-\lambda t})$ if $f'(\beta)<0$.

If $|\nabla\phi^0|\equiv b_0>0$ on $U^0$, then
\begin{equation}\label{eq:scaled-distance}
 \phi(t,x)=q(t;b_0)d_t(x)
\end{equation}
for all $t\ge0$ and $x\in\Gamma_{r(t)/(1+\overline q/\underline q)}(t)$.
If $f(b_0)=0$, then $q(t;b_0)=b_0$ for all $t\ge0$.
In particular, signed-distance initial data are preserved locally
when $f(1)=0$.
\end{enumerate}
\end{theorem}

The stabilization estimates in Theorem~\ref{thm:stabilization}\,\textup{(i)} are not obtained by extending interfacial estimates by continuity. Such an extension would require choosing a neighborhood a posteriori using the spatial modulus of continuity of the gradient of an already existing solution. Instead, the tubular neighborhood $\Theta$ in Theorem~\ref{thm:main} is constructed directly from the initial data, the prescribed velocity field, and the feedback law through the characteristic ODE system. The estimates hold throughout $\Theta$ without further shrinking to enforce stabilization. In particular, these estimates hold on the entire material interface for all forward times.

In fact, Theorem~\ref{thm:main}\,\textup{(iii)} and order preservation for the scalar ODE give, for all $t\ge0$,
\[
 \min_{x\in\Gamma(t)}|\nabla\phi(t,x)|=q\left(t;\min_{\xi\in\Gamma(0)}|\nabla\phi^0(\xi)|\right),\qquad
 \max_{x\in\Gamma(t)}|\nabla\phi(t,x)|=q\left(t;\max_{\xi\in\Gamma(0)}|\nabla\phi^0(\xi)|\right).
\]

These identities are independent of the deformation of the interface.

\Needspace{8\baselineskip}
\section{Quantitative analysis of tubular widths: geometry and domains of dependence}\label{sec:tubular-width-results}

Theorem~\ref{thm:main} constructs a solution $(\Theta,\phi)$, and Theorem~\ref{thm:stabilization} describes the gradient stabilization of $\phi$ on the possibly shrinking characteristic tubular neighborhood $\Theta$. We now turn to a quantitative analysis of the width of the domain $\Theta$, using the geometric pair $(\Theta_{\mathrm{geom}},d)$ as a reference. In particular, we investigate whether a geometric tubular neighborhood of uniform width guarantees a domain of dependence of uniform width for the classical initial-value problem and how feedback changes the answer. Throughout this section, we compare \eqref{eq:VE} with \eqref{eq:general-intro} for asymptotically stabilizing feedback satisfying \eqref{eq:stabilizing} with target $\beta=1$.

\begin{itemize}[leftmargin=*,itemsep=0pt,topsep=3pt,parsep=0pt]
\item \textbf{Geometry (Theorem~\ref{thm:geometry-width}).} We characterize geometric tubular widths and show that the signed distance function solves the equations throughout geometric tubular neighborhoods.
\item \textbf{Domain of dependence (Theorem~\ref{thm:characteristic-coverage}).} For signed distance initial data, we derive an exact formula for the normal width of the characteristic tubular neighborhood within a prescribed geometric tubular neighborhood and show how feedback can enlarge it.
\item \textbf{Loss of uniform width (Theorem~\ref{thm:no-uniform-tube}).} A geometric tubular neighborhood of uniform width does not guarantee a solution with a domain of uniform width for the standard VEM or its modification with weak feedback. In our counterexample, arbitrarily small smooth perturbations of signed distance initial data preclude such a solution even though one exists for the unperturbed data.
\item \textbf{Recovery of uniform width (Theorem~\ref{thm:uniform-width}).} In contrast, given a geometric tubular neighborhood of uniform width and under additional regularity hypotheses, sufficiently strong feedback ensures existence of a solution with a domain of uniform width for general admissible initial level set functions.
\end{itemize}

\subsection{Geometric tubular neighborhoods}
\label{sec:geometry-width}

Let $\operatorname{reach}(\Gam(t))$ denote the supremum of all $r>0$
such that every $x\in\R^N$ with $\dist(x,\Gam(t))<r$ has a unique
nearest point on the material interface $\Gam(t)$. Define
\begin{equation}\label{eq:geometric-radius}
 r_{\mathrm{geom}}(t):=\min\{\operatorname{reach}(\Gam(t)),
                  \dist(\Gam(t),\pa\Om)\}.
\end{equation}
In this subsection, we require $0<r\le\dist(\Gam(t),\pa\Om)$
when considering $\Gam_r(t)$, so that the entire set
$\{x\in\R^N:\dist(x,\Gam(t))<r\}$ is contained in $\Om$.
Since $\Gam(t)$ is a compact $C^2$ hypersurface contained in $\Om$,
we have $r_{\mathrm{geom}}(t)>0$ for every $t\ge0$. As shown in
Theorem~\ref{thm:geometry-width}\,\textup{(i)}, $r_{\mathrm{geom}}$ has a positive
lower bound on every bounded time interval. We may therefore choose a positive
continuous function $g$ on $[0,\infty)$ satisfying $g(t)<r_{\mathrm{geom}}(t)$
for all $t\ge0$. For any such $g$, set
\begin{equation}\label{eq:geometric-tube}
 \Theta_{\mathrm{geom}}:=\{(t,x):t\ge0,\ x\in\Gam_{g(t)}(t)\}.
\end{equation}
The following theorem shows that \eqref{eq:geometric-tube} defines a
geometric tubular neighborhood in the sense of
Definition~\ref{def:tubular-neighborhoods}\,\textup{(i)}.

\Needspace{8\baselineskip}
\begin{theorem}[Regularity and characterization of the signed distance function]\label{thm:geometry-width}
Assume \emph{(H1)--(H2)} on a bounded, connected open set
$\Om\subset\R^N$, $N\ge2$. Let $\Om^+(0)\Subset\Om$ be an open set with
$C^2$ boundary $\Gam(0):=\pa\Om^+(0)$, a compact closed hypersurface.
Let $\Gam(t)$ and $\Om^\pm(t)$ be the material interface and transported
phases defined in Section~\ref{sec:hypotheses}. The following assertions hold.
\begin{enumerate}[label=\textup{(\roman*)}]
\item The function $r_{\mathrm{geom}}$ has a positive lower bound
on every bounded time interval, i.e.,
\[
 \inf_{0\le t\le T}r_{\mathrm{geom}}(t)>0
 \qquad\text{for every }T>0.
\]
For any positive continuous function $g$ on $[0,\infty)$ satisfying
$g(t)<r_{\mathrm{geom}}(t)$ for all $t\ge0$, the signed distance function
$(t,x)\mapsto d_t(x)$ belongs to $C^2(\Theta_{\mathrm{geom}};\R)$, where
$\Theta_{\mathrm{geom}}$ is given by \eqref{eq:geometric-tube}.
If $\phi^0=d_0$ on an open neighborhood $U^0$ of $\Gam(0)$ containing
$\Gam_{g(0)}(0)$, then $\phi(t,x)=d_t(x)$ is a classical solution of
\eqref{eq:VE} on $\Theta_{\mathrm{geom}}$, and also of
\eqref{eq:general-intro} if $f(1)=0$.
\item Fix $t\ge0$. For $0<r\le\dist(\Gam(t),\pa\Om)$, there exists a
function $u\in C^2(\Gam_r(t);\R)$ satisfying
\[
 \left\{
 \begin{aligned}
 \{x\in\Gam_r(t):u(x)=0\}&=\Gam(t),\\
 u(x)&>0 &&\text{in }\Gam_r(t)\cap\Om^+(t),\\
 u(x)&<0 &&\text{in }\Gam_r(t)\cap\Om^-(t),\\
 |\nabla u(x)|&=1 &&\text{in }\Gam_r(t).
 \end{aligned}
 \right.
\]
if and only if
\[
 0<r\le r_{\mathrm{geom}}(t).
\]
In this case, every such function equals $d_t$ on $\Gam_r(t)$.
\end{enumerate}
\end{theorem}

The proof is given in Section~\ref{sec:geometry-width-proof}.
In particular, a geometric tubular neighborhood of uniform width exists
if and only if
\begin{equation}\label{eq:uniform-geometry}
 \inf_{t\ge0}r_{\mathrm{geom}}(t)>0.
\end{equation}
In this case, choosing $g$ to be a sufficiently small positive constant,
we obtain the signed distance solution of \eqref{eq:VE}
and, when $f(1)=0$, of \eqref{eq:general-intro} on a geometric tubular neighborhood
of constant width for $\phi^0=d_0$ on $U^0$, by
Theorem~\ref{thm:geometry-width}\,\textup{(i)}.
This gives classical solvability but does not by itself show that the geometric tubular neighborhood is a characteristic tubular neighborhood for the signed distance solution. We investigate this question in Section~\ref{sec:characteristic-width}.
The above classical solvability result uses signed distance
initial data. For general initial data, however, the fact that
$(t,x)\mapsto d_t(x)$ belongs to $C^2(\Theta_{\mathrm{geom}};\R)$ does not
guarantee classical solvability of \eqref{eq:VE} or \eqref{eq:general-intro}
on $\Theta_{\mathrm{geom}}$, as shown in Theorem~\ref{thm:no-uniform-tube}.
Nor does $r_{\mathrm{geom}}(t)$ give an upper bound on the width of classical
solvability: for $v\equiv0$, any nondegenerate smooth initial function is a
stationary solution of \eqref{eq:VE} on its domain (provided the shifted
point lies in $\Om$), irrespective of the regularity of $d_0$ there.

\subsection{Characteristic tubular neighborhoods for signed distance initial data}\label{sec:characteristic-width}

For signed distance initial data, Theorem~\ref{thm:geometry-width}\,\textup{(i)} gives the signed distance function $d_t$ as a classical solution on the entire geometric tubular neighborhood $\Theta_{\mathrm{geom}}$ for \eqref{eq:VE} and, when $f(1)=0$, for \eqref{eq:general-intro}. Even though the signed distance solution is the same for all feedback laws with $f(1)=0$, its characteristic tubular neighborhood within $\Theta_{\mathrm{geom}}$ may depend on the feedback law. We now quantify this domain of dependence of the initial slice for the respective equation.

For the standard velocity extension level set equation \eqref{eq:VE}, set $\kappa=0$. For the gradient-stabilized level set equation \eqref{eq:general-intro} with $f(1)=0$, set $\kappa=-f'(1)$. Under \eqref{eq:stabilizing} with target $\beta=1$, we have $\kappa\ge0$. When $\kappa>0$, it coincides with the linearized decay rate $\lambda$ in Section~\ref{sec:scalar-feedback}. For a fixed geometric tubular neighborhood $\Theta_{\mathrm{geom}}$ in \eqref{eq:geometric-tube}, denote by $\Theta_{\rm char}^{\kappa}$ the set of its points from which the characteristic curve of the signed distance solution for the respective equation can be traced backward to the initial slice without leaving $\Theta_{\mathrm{geom}}$. Theorem~\ref{thm:characteristic-coverage} shows that this is a characteristic tubular neighborhood for $d$ in the sense of Definition~\ref{def:tubular-neighborhoods}\,\textup{(ii)}.

As Theorem~\ref{thm:characteristic-coverage} shows, for a fixed velocity field, material interface, and geometric tubular neighborhood, $\Theta_{\rm char}^{\kappa}$ depends on the feedback law only through $\kappa=-f'(1)$.
For $y\in\Gam(0)$, set
\begin{equation}\label{eq:normal-stretch}
 M_\kappa(t,y):=\frac{e^{\kappa t}}
 {|[\partial_y X(t,0,y)]^{-\T}\nabla d_0(y)|}.
\end{equation}

\Needspace{6\baselineskip}
\begin{theorem}[Characteristic tubular neighborhoods for signed distance initial data]\label{thm:characteristic-coverage}
Under the geometric hypotheses of Theorem~\ref{thm:geometry-width},
fix a positive continuous function $g$ on $[0,\infty)$ satisfying
$g(t)<r_{\mathrm{geom}}(t)$ for all $t\ge0$, and let $\Theta_{\mathrm{geom}}$
be given by \eqref{eq:geometric-tube}. Assume the initial-data hypotheses of
Section~\ref{sec:hypotheses} with $\phi^0=d_0$ on $U^0$ and $\Gam_{g(0)}(0)\subset U^0$.
Consider \eqref{eq:VE} or \eqref{eq:general-intro} with feedback satisfying \eqref{eq:stabilizing} with target $\beta=1$, and let $\kappa$ be as above. The following assertions hold.
\begin{enumerate}[label=\textup{(\roman*)}]
\item Let $y\in\Gam(0)$, $|r|<g(0)$, and $\xi=y+r\nabla d_0(y)$.
Consider the characteristic curve $(x(\cdot;\xi),p(\cdot;\xi),\Phi(\cdot;\xi))$
constructed for all forward times in Proposition~\ref{prop:globalchar} from the initial conditions
\[
 x(0;\xi)=\xi,\qquad p(0;\xi)=\nabla d_0(\xi),\qquad \Phi(0;\xi)=d_0(\xi).
\]
Its characteristic position is given by
\[
 x(t;\xi)=X(t,0,y)+rM_\kappa(t,y)\nabla d_t(X(t,0,y))
 \qquad\text{for all }t\ge0.
\]
\item At each interface point $X(t,0,y)$, the normal width\footnote{ By normal width at an interface point we mean the distance from that point to either endpoint of the longest open line segment centered at that point, normal to $\Gam(t)$, and contained in the spatial slice at time $t$, i.e., the smaller of the two one-sided widths in the normal direction.}
of the spatial slice $(\Theta_{\rm char}^{\kappa})_t$, denoted by $c_\kappa(t,y)$,
is given by
\begin{equation}\label{eq:coverage-width}
 c_\kappa(t,y)=\min_{0\le s\le t}
 \left\{g(s)\frac{M_\kappa(t,y)}{M_\kappa(s,y)}\right\}.
\end{equation}
The spatial slice is given by
\[
 (\Theta_{\rm char}^{\kappa})_t=\bigl\{X(t,0,y)+\rho\nabla d_t(X(t,0,y))\,:\,
 y\in\Gam(0),\ |\rho|<c_\kappa(t,y)\bigr\}.
\]
For fixed $v$ and $g$, $c_\kappa(t,y)$ is nondecreasing in $\kappa\ge0$. In particular,
\[
 c_0(t,y)\le c_\kappa(t,y)\le g(t)
 \qquad\text{for all }t\ge0,\ y\in\Gam(0),
\]
and hence
\[
 \Theta_{\rm char}^{0}\subseteq\Theta_{\rm char}^{\kappa}
 \subseteq\Theta_{\mathrm{geom}}.
\]
Moreover, $\Theta_{\rm char}^{\kappa}$ is a characteristic tubular neighborhood for $d$.
On this neighborhood, the method of characteristics yields the signed distance solution from the initial level set function. This solution is unique in the class of jointly $C^2$ solutions of the respective equation on $\Theta_{\rm char}^{\kappa}$ with nonvanishing spatial gradient and initial level set function $d_0$ on $\Gam_{g(0)}(0)$. Any such solution defined on $\Theta_{\mathrm{geom}}$ also coincides with the signed distance function on $\Theta_{\rm char}^{\kappa}$.
\item If $g$ is nonincreasing and
\begin{equation}\label{eq:normal-strain-bound}
 \kappa\ge\sup_{t\ge0,\ z\in\Gam(t)}
 \max\{0,-\nabla d_t(z)\cdot[\nabla v(t,z)\nabla d_t(z)]\},
\end{equation}
then $c_\kappa(t,y)=g(t)$ for all $t\ge0$ and $y\in\Gam(0)$, and hence
\[
 \Theta_{\rm char}^{\kappa}=\Theta_{\mathrm{geom}}.
\]
Consequently, the initial level set function uniquely determines the signed distance solution on the entire geometric tubular neighborhood $\Theta_{\mathrm{geom}}$, in the class of jointly $C^2$ solutions of the respective equation with nonvanishing spatial gradient.
\end{enumerate}
\end{theorem}

To see why condition \eqref{eq:normal-strain-bound} appears, let $z=X(t,0,y)$. As follows from the evolution equation for the signed scalar offset in Section~\ref{sec:classical-construction} and the representation in Section~\ref{sec:characteristic-width-proof},
\[
 \partial_t\log M_\kappa(t,y)=\kappa+\nabla d_t(z)\cdot[\nabla v(t,z)\nabla d_t(z)].
\]
Condition \eqref{eq:normal-strain-bound} ensures that $M_\kappa(t,y)$ is nondecreasing in $t$. Hence the magnitude of the signed scalar offset $|r|M_\kappa(t,y)$ in \textup{(i)} does not increase when a characteristic curve is traced backward. If $g$ is nonincreasing in forward time, the geometric width at earlier times is at least $g(t)$, so the backward characteristic curve from any point of $\Theta_{\mathrm{geom}}$ stays in this neighborhood until it reaches the initial slice.

Figure~\ref{fig:bms-coverage-mechanism} in
Section~\ref{sec:characteristic-width-proof} illustrates the effect of feedback
on the characteristic tubular neighborhood.

\subsection{Loss of a uniform width under perturbations}\label{sec:perturbation-width}

The existence of a geometric tubular neighborhood of uniform width does not in general imply the existence of a solution with a domain of uniform width when the feedback is absent or weak. We establish this by a counterexample that also reveals the sensitivity to perturbations of signed distance initial data. In applications of the standard VEM, the initial level set function is typically chosen to be the signed distance function near the interface. Numerical initialization may involve approximation errors. Theorem~\ref{thm:characteristic-coverage} shows that the normal width of the characteristic tubular neighborhood for exact signed distance data may be smaller than the geometric width. To isolate the effect of perturbing the initial data, we now construct an example in which exact signed distance data yield a solution with a domain of uniform width, even for the standard VEM.

We show that arbitrarily small smooth perturbations of these data rule out a solution with a domain of uniform width under zero or weak feedback, despite the interface remaining a stationary sphere. The obstruction arises from degeneration of the characteristic position map along curves issuing from the initial slice.
For this purpose, we construct a family of velocity fields of the form
$v=av_*$, where $v_*$ is a fixed smooth divergence-free field and $a>0$
controls the strength of the velocity field. A parameter $\alpha\ge0$
controls the size of the perturbation of the signed distance initial data,
with $\alpha=0$ corresponding to the signed distance itself.
The field $v_*$ is independent of both $\alpha$ and the feedback law $f$. For feedback with target $\beta=1$, its weakness in the following result is relative to the strength of the velocity field: the linearized feedback rate $\kappa=-f'(1)$ is compared with $2a$.

\Needspace{6\baselineskip}
\begin{theorem}[Loss of a uniform tubular width under small perturbations]\label{thm:no-uniform-tube}
Let $\Om=B_3(0)\subset\R^3$ and $\Gam(0)=\partial B_1(0)$.
On $U^0:=\Gam_{1/4}(0)$, consider the initial data
\begin{equation}\label{eq:tube-initial}
 \phi_\alpha^0(x):=d_0(x)\left[1-\alpha\left(1-\frac{x_3}{|x|}\right)\right],\quad
 d_0(x):=1-|x|\quad\text{for }0\le\alpha\le\frac14.
\end{equation}
The functions $\phi_\alpha^0$ satisfy the assumptions on the initial level set function in Theorem~\ref{thm:main}, with $1-2\alpha\le|\nabla\phi_\alpha^0|\le1$ on $U^0$.
Moreover, $\phi_\alpha^0\to d_0$ in $C^j(\overline{U^0};\R)$
as $\alpha\downarrow0$ for every integer $j\ge0$.

There exists a time-independent divergence-free vector field
$v_*\in C_c^\infty(\Om;\R^3)$ such that, for every $a>0$, the velocity field
$v:=av_*$ gives $\Gam(t)=\Gam(0)$ for all $t\ge0$.
Fix $a>0$, $0\le\alpha\le1/4$, and $f\in C^2((0,\infty);\R)$. Assume either that $f\equiv0$ or that $f$ satisfies \eqref{eq:stabilizing} with $\beta=1$. Set $\kappa:=-f'(1)\ge0$. The following assertions hold.
\begin{enumerate}[label=\textup{(\roman*)}]
\item If $\alpha=0$, then $([0,\infty)\times U^0,d_0)$ is a solution of \eqref{eq:GSVE}. Its domain is a geometric tubular neighborhood of constant width $1/4$ and a characteristic tubular neighborhood for the signed distance solution. No upper bound on $\kappa$ is required.
\item If $\alpha>0$ and $0\le\kappa<2a$, define
\[
 J:=\{t>0:\alpha^{-1/2}e^{-(a-\kappa/2)t}<1/4\}
 =\left(\frac{1}{a-\kappa/2}\log\frac{4}{\sqrt{\alpha}},\infty\right).
\]
There exists a function $h_*:J\to(0,\infty)$ satisfying
\begin{equation}\label{eq:perturbed-degeneration-scale}
 h_*(t)<\alpha^{-1/2}e^{-(a-\kappa/2)t}\qquad\text{for all }t\in J,
\end{equation}
and
\[
 h_*(t)\sim\alpha^{-1/2}e^{-(a-\kappa/2)t}\qquad\text{as }t\to\infty.
\]
For each $t\in J$, the characteristic position map $\xi\mapsto x(t;\xi)$ associated with $\phi_\alpha^0$ degenerates at an initial position $\xi\in U^0$ with $\dist(x(t;\xi),\Gam(t))=h_*(t)$. Every admissible width $\eps$ of the domain $\Theta$ of any solution $(\Theta,\phi)$ with the prescribed initial level set function $\phi_\alpha^0$ satisfies
\begin{equation}\label{eq:perturbed-width-bound}
 \eps(t)\le h_*(t)<\alpha^{-1/2}e^{-(a-\kappa/2)t}
 \qquad\text{for all }t\in J.
\end{equation}
In particular, $\eps(t)\to0$ as $t\to\infty$, and no solution with a domain of uniform width exists.
\end{enumerate}
\end{theorem}

The velocity field, interface, initial neighborhood and feedback law are the same in the comparison between the exact and perturbed initial data. Theorem~\ref{thm:main} still gives a solution $(\Theta,\phi)$ for the perturbed data. Under the assumptions of part~\textup{(ii)}, for any fixed $0<\delta<1/4$, its domain cannot contain $[0,t]\times\Gam_\delta(0)$ whenever
\[
 t\ge\frac{1}{a-\kappa/2}\log\frac{1}{\sqrt{\alpha}\,\delta},
\]
as follows from the proof in Section~\ref{sec:perturbation-width-proof}: at such a time $t\in J$ and $h_*(t)<\delta$. This gives an upper bound on the duration for which a fixed-width neighborhood can be contained in a solution domain, not a guaranteed lifetime. The asymptotic relation for $h_*$ concerns the selected degeneracy points, rather than a maximal admissible width.

\subsection{A uniform tubular width under sufficiently strong feedback}
\label{sec:uniform-width}

Assume that a geometric tubular neighborhood of uniform width
exists, i.e., \eqref{eq:uniform-geometry} holds.
In contrast to the obstruction in Section~\ref{sec:perturbation-width},
we show that sufficiently strong feedback ensures the existence
of a domain of dependence of uniform width.
We consider the polynomial feedback law 
\begin{equation}\label{eq:strong-feedback-laws}
 f(q)=\frac{\kappa}{2}(1-q^2)\qquad \text{for }\kappa>0.
\end{equation}
The parameter $\kappa$ controls the strength of the feedback without changing
its target $\beta=1$.
\Needspace{8\baselineskip}
\begin{theorem}[Classical solvability and uniqueness with uniform tubular width]\label{thm:uniform-width}
Assume the hypotheses of Section~\ref{sec:hypotheses} and \eqref{eq:uniform-geometry}, with $\Gam(0)$ of class $C^3$ and $\phi^0\in C^3(U^0;\R)$.
Suppose that $v$ admits an extension to $[0,\infty)\times\R^N$, again denoted by $v$, belonging to $C^1([0,\infty)\times\R^N;\R^N)$ and having continuous spatial derivatives through order three. Assume that, for some $L\ge1$,
\begin{equation}\label{eq:uniform-flow-derivatives}
\begin{gathered}
 |\nabla v(t,x)a|\le L,\qquad
 \left|\sum_{j,k=1}^N a_j b_k\partial_{x_j}\partial_{x_k}v(t,x)\right|\le L,\qquad
 \left|\sum_{i,j,k=1}^N a_i b_j c_k\partial_{x_i}\partial_{x_j}\partial_{x_k}v(t,x)\right|\le L
\end{gathered}
\end{equation}
for all $(t,x)\in[0,\infty)\times\R^N$ and all unit vectors $a,b,c\in\R^N$. Set
\[
 \underline q:=\min\{1,\inf_{\xi\in U^0}|\nabla\phi^0(\xi)|\},\qquad
 \overline q:=\max\{1,\sup_{\xi\in U^0}|\nabla\phi^0(\xi)|\}.
\]
Consider the feedback law \eqref{eq:strong-feedback-laws} with $\kappa\ge8L$.
Then there exists a solution $(\Theta,\phi)$ satisfying all the conclusions of Theorem~\ref{thm:main}, with $\Theta$ of uniform width. More precisely, there are positive constants $\delta\le\rho/2$ with $\Gam_{\rho/2}(0)\subset U^0$ and $2\rho<\tfrac12\inf_{t\ge0}r_{\mathrm{geom}}(t)$ such that
\begin{equation}\label{eq:width-sandwich}
 \Gam_\delta(t)\subset\Theta_t\subset\Gam_{\rho/2}(t)\qquad\text{for all }t\ge0.
\end{equation}
Moreover, for some $C>0$,
\[
 \sup_{x\in\Theta_t}\bigl||\nabla\phi(t,x)|-1\bigr|
 \le Ce^{-\kappa t}\qquad\text{for all }t\ge0.
\]
\end{theorem}

\Needspace{7\baselineskip}
\begin{corollary}[Exponential convergence to the signed distance function]
\label{cor:uniform-distance-convergence}
Under the hypotheses of Theorem~\ref{thm:uniform-width}, the solution $(\Theta,\phi)$ constructed in its proof satisfies, for some $C>0$,
\begin{align}
 |\phi(t,x)-d_t(x)|
 &\le C|d_t(x)|e^{-\kappa t}
 &&\text{for all }(t,x)\in\Theta,
 \label{eq:uniform-relative-convergence}\\
 |\nabla\phi(t,x)-\nabla d_t(x)|
 &\le Ce^{-\kappa t}+C|d_t(x)|e^{-(\kappa-L)t}
 &&\text{for all }(t,x)\in\Theta.
 \label{eq:uniform-gradient-vector-convergence}
\end{align}
In particular, after adjusting $C$, we have
\begin{align*}
 \sup_{x\in\Theta_t}|\phi(t,x)-d_t(x)|
 &\le C\delta e^{-\kappa t}
 &&\text{for all }t\ge0,\\
 \sup_{x\in\Theta_t}|\nabla\phi(t,x)-\nabla d_t(x)|
 &\le Ce^{-(\kappa-L)t}
 &&\text{for all }t\ge0,\\
 \sup_{x\in\Theta_t}\|\nabla^2\phi(t,x)-\nabla^2d_t(x)\|_{\mathrm{op}}
 &\le Ce^{-(\kappa-6L)t}
 &&\text{for all }t\ge0.
\end{align*}
Here $\delta$ is as in \eqref{eq:width-sandwich}. Thus $\phi(t,\cdot)$ converges exponentially to $d_t$ in the spatial $C^2$ norm on $\Theta_t$.
\end{corollary}

\Needspace{7\baselineskip}
\begin{remark}[A solution on a geometric tubular neighborhood of constant width]\label{rem:constant-width}
Under the hypotheses of Theorem~\ref{thm:uniform-width}, suppose in addition that $\kappa\underline q^{\,2}\ge2L$.
Then there exists a solution $(\Theta,\phi)$ as in Theorem~\ref{thm:uniform-width} with $\delta=\rho/2$ in \eqref{eq:width-sandwich}, i.e.,
\[
 \Theta_t=\Gam_\delta(t)\qquad\text{for all }t\ge0.
\]
Thus the initial level set function on $\Gam_\delta(0)$ uniquely determines $\phi$ on $\Gam_\delta(t)$ for all $t\ge0$, without lateral boundary data.
The conclusions of Corollary~\ref{cor:uniform-distance-convergence} hold for this solution, and the bounds \eqref{eq:distance-defect} hold for all $t\ge0$ and $x\in\Theta_t\setminus\Gam(t)$.
Furthermore, for every $0<\delta'<\delta$, restriction of the domain and the function to the set
\[
 \{(t,x):t\ge0,\ x\in\Gam_{\delta'}(t)\}
\]
gives another solution, for which \eqref{eq:distance-defect} also holds on the corresponding spatial slices outside the interface.
The proof is given in Section~\ref{sec:uniform-width-proof}.
\end{remark}

The example in Theorem~\ref{thm:no-uniform-tube}
satisfies the assumptions of Theorem~\ref{thm:uniform-width}
on the interface, the initial level set function,
and the velocity field.
Indeed, $r_{\mathrm{geom}}(t)=1$ for all $t\ge0$,
and the zero extension of $v$ satisfies
\eqref{eq:uniform-flow-derivatives} for some $L\ge1$
independent of $\alpha$.
Hence, for the same velocity field $v=av_*$ and the same initial data $\phi_\alpha^0$ with $0<\alpha\le1/4$, a solution with a domain of uniform width does not exist for $f\equiv0$ or for \eqref{eq:strong-feedback-laws} with $0<\kappa<2a$, whereas a solution with a domain of uniform width exists for \eqref{eq:strong-feedback-laws} with $\kappa\ge8L$. Furthermore, for each $\kappa\ge8L$, the width can be chosen independently of $\alpha\in[0,1/4]$, as shown at the end of Section~\ref{sec:uniform-width-proof}.

For this family, $\underline q\ge1/2$ for $0\le\alpha\le1/4$, so $\kappa\ge8L$ implies $\kappa\underline q^{\,2}\ge2L$. Thus the additional conclusion of Remark~\ref{rem:constant-width} also holds.

We now replace the polynomial feedback law \eqref{eq:strong-feedback-laws} by a more general law of the form
\[
 f(q)=\kappa f_*(q),
\]
where $f_*\in C^3((0,\infty);\R)$ is fixed and satisfies \eqref{eq:stabilizing} with $\beta=1$ and $f_*'(1)=-1$. Under the geometric and regularity hypotheses of Theorem~\ref{thm:uniform-width}, the conclusions of that theorem and Corollary~\ref{cor:uniform-distance-convergence} remain valid for $\kappa\ge8L$. The conclusions of Remark~\ref{rem:constant-width} hold if, in addition,
\begin{equation}\label{eq:additional-feedback}
 \kappa\min_{q\in[\underline q,\overline q]}[-qf_*'(q)]\ge2L,
\end{equation}
with the same definitions of $\underline q,\overline q$. For the polynomial feedback law \eqref{eq:strong-feedback-laws}, this condition reduces to $\kappa\underline q^{\,2}\ge2L$. The proof of this generalization is given at the end of Section~\ref{sec:uniform-width-proof}.

\Needspace{8\baselineskip}
\section{Whole-domain viscosity solutions and partial regularity}\label{sec:global-reg}

Sections~\ref{sec:solvability} and \ref{sec:tubular-width-results} concern the classical initial-value problem in which both the domain $\Theta$ and the function $\phi$ of a solution $(\Theta,\phi)$ are to be constructed. Numerical level set methods typically evolve the level set function on a fixed grid covering $\Om$, rather than explicitly construct the time-dependent tubular neighborhood $\Theta$. To provide a mathematical basis for this whole-domain evolution, we regularize the nonlinear terms and construct a viscosity solution. Here we consider an initial-boundary value problem on a prescribed spatial domain and have to account for the possible loss of classical regularity away from the interface.

There is a separate difficulty: the spatial shift in \eqref{eq:VE} and \eqref{eq:general-intro} is undefined at $|\nabla\phi|=0$. To formulate a first-order initial-boundary value problem on $\Om$, we extend the velocity field to the whole space $\R^N$ to allow evaluation at shifted points outside $\Om$, regularize the shift to remove its singularity at vanishing gradients, and, for \eqref{eq:general-intro}, cut off the feedback coefficient to make it bounded and globally Lipschitz. The regularization of the shift and the cutoff of the feedback coefficient can be chosen to leave \eqref{eq:general-intro} unchanged along the classical solution of Theorem~\ref{thm:main}, whose gradient magnitude lies in $[\underline q,\overline q]$ by \eqref{eq:q-main-general}.

We establish global-in-time existence and uniqueness of a continuous viscosity solution to the resulting initial-boundary value problem with homogeneous Dirichlet data. The solution preserves the prescribed phase signs in $\Om$, and its zero level set within $\Om$ coincides with the material interface. This well-posed problem provides a mathematical basis for the whole-domain evolution on a fixed grid. Under \emph{(H1)}, when the hypotheses of Theorem~\ref{thm:main} hold for the restriction of the whole-domain initial data to a neighborhood of the initial interface and the regularization of the shift and the cutoff of the feedback coefficient leave the original equation unchanged along the classical solution, we prove that the whole-domain viscosity solution coincides with the $C^2$ solution constructed by the method of characteristics on a possibly smaller characteristic tubular neighborhood $\widetilde\Theta\subset\Theta$. Consequently, the viscosity solution is of class $C^2$ on $\widetilde\Theta$ and satisfies the classical gradient bounds and, under asymptotically stabilizing feedback satisfying \eqref{eq:stabilizing}, the convergence estimates for the gradient magnitude toward its prescribed target. This result does not by itself establish convergence of a numerical discretization.

For the whole-domain problem, we use the domain and interface
notation of Section~\ref{sec:hypotheses}. For the existence and uniqueness of a whole-domain viscosity solution, it suffices to retain \emph{(H2)} and weaken \emph{(H1)} to
\begin{description}[leftmargin=17mm,labelwidth=14mm]
\item[(H1)$'$] $v\in C^0([0,\infty)\times\overline\Omega;\R^N)$ and $v$ is globally Lipschitz in $x$, uniformly in $t$.
\end{description}
For our purpose of relating the whole-domain viscosity solution to the classical solution near the interface, however, we work under \emph{(H1)}.
To evaluate the velocity also outside $\Om$, fix an extension $\widehat v\in C^0([0,\infty)\times\R^N;\R^N)$
of $v$ with a uniform spatial Lipschitz constant $L_v$.
For example, if $L$ is a uniform spatial Lipschitz constant for $v$,
the componentwise extension
\[
 \widehat v_i(t,x){:=}\inf_{y\in\overline\Omega}\bigl\{v_i(t,y)+L|x-y|\bigr\}
\]
has spatial Lipschitz constant at most $\sqrt{N}\,L$ as a vector field.
Its joint continuity in $(t,x)$ follows from
\cite[Lemma~2.7 and its proof in the Appendix]{BS}.
By \emph{(H2)}, the flow generated by $\widehat v$ preserves $\Omega$ and $\partial\Omega$. Its restriction to $\overline\Omega$ is independent of the choice of extension and coincides with the flow $X$ of $v$.
In the remainder of this section and in the proofs of the
viscosity results in Section~\ref{sec:viscosity-construction}, we denote
the fixed extension $\widehat v$ again by $v$. The stronger regularity assumption \emph{(H1)} used for local agreement concerns the original velocity field on $\overline\Omega$, not its extension to the whole space.

To remove the singularity of the shift at $p=0$, choose $r_*>0$ and $\eta\in C^1([0,\infty);[0,1])$ satisfying
\begin{equation*}
 \eta(0)=1,
 \qquad
 \eta(r)>0\ \text{for all }0\le r<r_*,
 \qquad
 \eta(r)=0\ \text{for all }r\ge r_*,
\end{equation*}
and define
\begin{equation*}
 \mathcal R(p):=\frac{p}{|p|^2+\eta(|p|^2)}.
\end{equation*}

To obtain a bounded and Lipschitz feedback coefficient, choose $0<a<\underline q\le\overline q<b<\infty$ and
$\zeta\in C_c^1((0,\infty);[0,1])$ such that $\zeta(q)=1$
for all $q\in[\underline q,\overline q]$ and
$\operatorname{supp}\zeta\subset[a,b]$.
Define
\begin{equation}\label{eq:ghat}
 \mathcal F(p):=\zeta(|p|)f(|p|)\quad\text{for }p\ne0,
 \qquad \mathcal F(0):=0.
\end{equation}
Since $\zeta f\in C_c^1((0,\infty);\R)$, the map
$\mathcal F:\R^N\to\R$ is bounded and globally Lipschitz,
and $\mathcal F(p)=f(|p|)$ whenever $|p|\in [\underline q,\overline q]$. The map
$\mathcal R\in C^1(\R^N;\R^N)$ is bounded and globally
Lipschitz. Moreover,
\begin{equation}\label{eq:Rreg-key}
 |\mathcal R(p)|\,|p|\le1,
\end{equation}
and $\mathcal R(p)=p/|p|^2$ whenever $|p|^2\ge r_*$.

Under (H1)--(H2), the standard level set equation \eqref{eq:linear} with
smooth initial data on $\Omega$ requires no independent boundary
condition: every backward trajectory from $\Omega$ reaches the initial
slice in $\Omega$. Under (H1)$'$ and (H2), the transport formula for
continuous initial data on $\overline\Omega$ likewise determines the
boundary values $\phi^0(X(0,t,x))$ for $x\in\partial\Omega$.
Although the velocity field is extended to the whole space $\R^N$, the PDE is posed on $\Omega$. To apply the comparison principle, we impose a boundary condition on $\partial\Omega$.
In \cite[(3.4)]{BFS}, the nonlinear source term is cut off near $\partial\Omega$, so that the equation reduces to the standard level set equation there. The transported initial values $\phi^0(X(0,t,x))$ for $x\in\partial\Omega$ are used as boundary data in the comparison argument.
Here we impose homogeneous Dirichlet data so that the lower and upper barriers constructed in Section~\ref{sec:viscosity} have the same boundary values without a spatial cutoff near $\partial\Omega$. This choice does
not require a smooth domain boundary. We do not treat Neumann conditions,
which would require a different boundary analysis in the class of viscosity
solutions.

Let $\phi^0\in C^0(\overline\Omega;\R)$ satisfy
\[
 \begin{aligned}
  &\phi^0(x)>0\quad\text{for all }x\in\Omega^+(0),\qquad
   \phi^0(x)<0\quad\text{for all }x\in\Omega^-(0),\\
  &\{x\in\Omega:\phi^0(x)=0\}=\Gamma(0),\qquad
   \phi^0(x)=0\quad\text{for all }x\in\partial\Omega.
 \end{aligned}
\]
Note that $\Omega^+(0)$ and $\Omega^-(0)$ are open subsets of $\Omega$, so the strict sign conditions in the two phases are consistent with the homogeneous boundary condition.
The last condition ensures compatibility with homogeneous Dirichlet data.
With
\[
 H_{\rm reg}(t,x,p,\Phi)
 :=v\bigl(t,x-\Phi\mathcal R(p)\bigr)\cdot p
 -\Phi\mathcal F(p),
\]
we consider the initial-boundary value problem
\begin{equation}\label{eq:visc-reg}
 \left\{\begin{aligned}
  \partial_t\phi(t,x)+H_{\rm reg}(t,x,\nabla\phi(t,x),\phi(t,x))&=0
  &&\text{for }t>0,\ x\in\Omega,\\
  \phi(0,x)&=\phi^0(x)
  &&\text{for }x\in\overline\Omega,\\
  \phi(t,x)&=0
  &&\text{for }t\ge0,\ x\in\partial\Omega.
 \end{aligned}\right.
\end{equation}
\Needspace{7\baselineskip}
The following proposition establishes whole-domain solvability and preservation of the material interface and phase signs.
\begin{proposition}[Whole-domain viscosity solution]\label{thm:global-visc}
Assume \emph{(H1)}$'$, \emph{(H2)}, and the conditions on $\phi^0$
stated above. Then the initial-boundary value problem \eqref{eq:visc-reg}
has a unique continuous viscosity solution
$\phi^{\rm v}\in C^0([0,\infty)\times\overline\Omega;\R)$.
The initial and boundary data are attained pointwise. For each $t\ge0$,
\[
 \phi^{\rm v}(t,\cdot)>0\text{ in }\Omega^+(t),
 \qquad
 \phi^{\rm v}(t,\cdot)<0\text{ in }\Omega^-(t),
 \qquad
 \{x\in\Omega:\phi^{\rm v}(t,x)=0\}=\Gamma(t).
\]
\end{proposition}

Theorem~\ref{thm:main} and Proposition~\ref{thm:global-visc} give the same material interface as the zero level set of the local classical solution and of the whole-domain viscosity solution within $\Om$, respectively. This does not imply agreement of their level set profiles. To obtain partial regularity of the whole-domain viscosity solution and transfer the classical gradient estimates to it, we establish its local agreement with the $C^2$ solution constructed by the method of characteristics.
We now return to the regularity assumption \emph{(H1)} and consider the whole-domain problem with initial data whose restriction to a neighborhood $U^0$ of $\Gamma(0)$ satisfies the initial-data hypotheses of Theorem~\ref{thm:main}. Under the remaining hypotheses of that theorem, let $(\Theta,\phi^{\rm c})$ be the solution of \eqref{eq:GSVE} constructed from $\phi^0|_{U^0}$. To leave \eqref{eq:general-intro} unchanged along $\phi^{\rm c}$, choose $\mathcal R$ with $0<r_*<\underline q^2$ and $\mathcal F(p)=f(|p|)$ for $\underline q\le |p|\le\overline q$. The construction \eqref{eq:ghat} gives such a feedback coefficient. On the tubular neighborhood $\Theta$ we then have
\begin{equation}\label{eq:cutoffs-inactive}
 \mathcal R(\nabla\phi^{\rm c}(t,x))
 =\frac{\nabla\phi^{\rm c}(t,x)}{|\nabla\phi^{\rm c}(t,x)|^2},
 \qquad
 \mathcal F(\nabla\phi^{\rm c}(t,x))
 =f(|\nabla\phi^{\rm c}(t,x)|).
\end{equation}
The classical evaluation point
$x-\phi^{\rm c}(t,x)\nabla\phi^{\rm c}(t,x)/|\nabla\phi^{\rm c}(t,x)|^2$
lies in $\Omega$, so the extended velocity field agrees with the original velocity field at this point.
Consequently, $\phi^{\rm c}$ satisfies the PDE in \eqref{eq:visc-reg} on $\Theta$.

\begin{theorem}[Partial regularity and local agreement]\label{thm:partial-reg}
Assume \emph{(H1)--(H2)} and consider the initial-boundary value problem \eqref{eq:visc-reg} with the whole-domain initial data specified above. Suppose that, for some open neighborhood $U^0\subset\Omega$ of $\Gamma(0)$, the hypotheses of Theorem~\ref{thm:main} hold with $\phi^0|_{U^0}$ as the initial level set function. Choose $\mathcal R$ and $\mathcal F$ as above. Let $\phi^{\rm v}$ be the viscosity solution given by Proposition~\ref{thm:global-visc}, and let $(\Theta,\phi^{\rm c})$ be the solution constructed in Theorem~\ref{thm:main} from $\phi^0|_{U^0}$. Then there exists a characteristic tubular neighborhood $\widetilde\Theta\subset\Theta$ for $\phi^{\rm c}|_{\widetilde\Theta}$ such that
\begin{equation}\label{eq:visc-classical-equal}
 \phi^{\rm v}(t,x)=\phi^{\rm c}(t,x)
 \qquad\text{for all }t\ge0\text{ and }x\in\widetilde\Theta_t.
\end{equation}
Consequently $\phi^{\rm v}\in C^2(\widetilde\Theta;\R)$
and satisfies the gradient bounds of Theorem~\ref{thm:main} there.
Under the respective assumptions, the stabilization results of
Theorem~\ref{thm:stabilization} \textup{(i)} hold for $\phi^{\rm v}$ on
$\widetilde\Theta$. The signed-distance results of
Theorem~\ref{thm:stabilization} \textup{(ii)} hold on a possibly smaller
time-global tubular neighborhood.
\end{theorem}

\section{Construction of classical solutions by the method of characteristics}\label{sec:classical-construction}

Throughout the proofs, unless otherwise specified, $C$ and $c$ denote
positive constants whose values may vary from one occurrence to the next.
They may depend on the fixed data of the problem but are independent of
the variables ranging over the stated sets. The notation $C_T$ indicates
that the constant may also depend on $T$.

\subsection{The characteristic ODE system and triangular reduction}

We seek a classical solution on a time-global tubular neighborhood
$\Theta\subset[0,\infty)\times\Om$ to be constructed below. For the
characteristic ODE system, however, we apply \eqref{eq:char-general} to
\eqref{eq:Hamiltonian} for $x\in\R^N$, provided $p\ne0$ and
$x-\Phi p/|p|^2\in\Om$.
Let $x(\cdot)$, $p(\cdot)$, and $\Phi(\cdot)$ denote the characteristic position,
momentum, and value. In analogy with the geometric normal coordinate representation in Section~\ref{sec:gradient-control}, we seek to express the characteristic position as a shifted point plus a signed scalar multiple of a unit vector. To obtain this representation and decompose the coupled characteristic ODE system, we introduce
the momentum magnitude $q(\cdot)$, the unit momentum direction $n(\cdot)$,
the signed scalar offset $w(\cdot)$, and the shifted position $\widehat y(\cdot)$ by
\[
 q(s):=|p(s)|,\qquad n(s):=\frac{p(s)}{q(s)}\in\mathbb S^{N-1},\qquad w(s):=\frac{\Phi(s)}{q(s)},\qquad \widehat y(s):=x(s)-w(s)n(s).
\]
We use $(\widehat y(\cdot),q(\cdot),n(\cdot),\Phi(\cdot))$ as the transformed characteristic variables, retaining $\Phi$ for the reconstruction of the level set function by means of the method of characteristics. Since $q(s)>0$, one can equivalently use $w$ in place of $\Phi$. The representation $x=\widehat y+wn$ will be used in Section~\ref{sec:tube-width} to compare characteristic positions with geometric normal coordinates. For brevity, we write $A(s):=\nabla v(s,\widehat y(s))$, which depends on the unknown characteristic variable $\widehat y(s)$. These quantities are defined when $p(s)\ne0$ and $\widehat y(s)\in\Om$.
Direct differentiation of \eqref{eq:Hamiltonian}, using
$\left.\partial_p(p/|p|^2)\right|_{p=p(s)}
=(I-2n(s)\otimes n(s))/q(s)^2$, gives the characteristic equations for $x(s)$, $p(s)$, and $\Phi(s)$:
\begin{align}
 \frac{\mathrm{d}}{\mathrm{d} s} x(s)&=v(s,\widehat y(s))
  -\frac{\Phi(s)}{q(s)^2}\bigl(I-2n(s)\otimes n(s)\bigr)A(s)^{\T}p(s)
  -\Phi(s) f'(q(s))n(s),\label{eq:xdot}\\
 \frac{\mathrm{d}}{\mathrm{d} s} p(s)&=-A(s)^{\T}p(s)
  +\bigl(n(s)\cdot\bigl[A(s)^{\T}n(s)\bigr]\bigr)p(s)
  +f(q(s))p(s),\label{eq:pdot}\\[2pt]
 \frac{\mathrm{d}}{\mathrm{d} s}\Phi(s)&=\Phi(s)\bigl[n(s)\cdot\bigl[A(s)^{\T}n(s)\bigr]
             +f(q(s))-q(s) f'(q(s))\bigr].\label{eq:Phidot}
\end{align} 
\begin{proposition}[Triangular reduction of the characteristic ODE system]\label{prop:triangular}
Let $J\subset[0,\infty)$ be an interval. Suppose that
$(x(\cdot),p(\cdot),\Phi(\cdot))$ solves \eqref{eq:xdot}--\eqref{eq:Phidot}
on $J$, with $p(s)\ne0$ and $\widehat y(s)\in\Om$ for every $s\in J$.
Then the transformed variables $(\widehat y(\cdot),q(\cdot),n(\cdot),\Phi(\cdot))$ satisfy
\begin{align}
 \frac{\mathrm{d}}{\mathrm{d} s}\widehat y(s)&=v(s,\widehat y(s)),\label{eq:ydot}\\
 \frac{\mathrm{d}}{\mathrm{d} s} q(s)&=q(s)f(q(s)),\label{eq:qdot}\\
 \frac{\mathrm{d}}{\mathrm{d} s} n(s)&=-\bigl(I-n(s)\otimes n(s)\bigr)A(s)^{\T}n(s),\label{eq:ndot}\\
 \frac{\mathrm{d}}{\mathrm{d} s}\Phi(s)&=\Phi(s)\bigl[n(s)\cdot\bigl[A(s)^{\T}n(s)\bigr]
                  +f(q(s))-q(s) f'(q(s))\bigr].\label{eq:Phidot-red}
\end{align}
The unit sphere is invariant under \eqref{eq:ndot}.
Conversely, a solution of \eqref{eq:ydot}--\eqref{eq:Phidot-red}
on $J$ with $\widehat y(s)\in\Om$ and $q(s)>0$ for all $s\in J$,
and $|n(s_0)|=1$ for some $s_0\in J$, yields a
solution of \eqref{eq:xdot}--\eqref{eq:Phidot} through
\[
 p(s)=q(s)n(s),\qquad w(s)=\Phi(s)/q(s),\qquad x(s)=\widehat y(s)+w(s)n(s)\in\R^N.
\]
Here \eqref{eq:xdot}--\eqref{eq:Phidot} remain well defined even when
$x(s)\notin\Om$, since $v$ and its spatial derivatives are evaluated
at $\widehat y(s)\in\Om$. Thus $\widehat y(s)$ follows the flow $X$ of $v$,
while $q(s)$ evolves independently of $v$.
Once $\widehat y$ has been determined, $A$ is known and
\eqref{eq:ndot} can be solved for $n$ independently of $q$ and $\Phi$.
With $\widehat y$, $q$, and $n$ determined, \eqref{eq:Phidot-red} is a linear
scalar ODE for $\Phi$.
\end{proposition}

\begin{proof}
Taking the inner product of \eqref{eq:pdot} with $n(s)$ gives \eqref{eq:qdot}. Differentiating $n(s)=p(s)/q(s)$ gives \eqref{eq:ndot}.
Combining \eqref{eq:Phidot} with \eqref{eq:qdot} gives the evolution of the signed scalar offset:
\begin{equation}\label{eq:wdot}
 \frac{\mathrm{d}}{\mathrm{d} s} w(s)=w(s)[n(s)\cdot[A(s)^\T n(s)]-q(s)f'(q(s))].
\end{equation}
Hence
\[
 \frac{\mathrm{d}}{\mathrm{d} s}[w(s)n(s)]=-w(s)[I-2n(s)\otimes n(s)]A(s)^\T n(s)-\Phi(s)f'(q(s))n(s).
\]
The right-hand side is $\frac{\mathrm{d}}{\mathrm{d} s} x(s)-v(s,\widehat y(s))$ by \eqref{eq:xdot}.
Subtracting this derivative from $\frac{\mathrm{d}}{\mathrm{d} s} x(s)$ gives \eqref{eq:ydot}.
Equation \eqref{eq:Phidot-red} is \eqref{eq:Phidot}.
The unit sphere is invariant under \eqref{eq:ndot} since
$|n(s)|^2-1$ satisfies a homogeneous linear scalar ODE.
Conversely, differentiating the inverse transformation formulas gives
\eqref{eq:xdot}--\eqref{eq:Phidot} wherever $\widehat y(s)\in\Om$.
\end{proof}
The inverse transformation $x(s)=\widehat y(s)+w(s)n(s)$ has the
same algebraic form as the geometric normal coordinate representation in Section~\ref{sec:gradient-control},
although the shifted position, signed scalar offset, and unit momentum direction need not equal the corresponding geometric quantities for general initial data. The triangular reduction provides evolution equations for these components, rather than merely an algebraic decomposition of the position. We will exploit this structure to analyze tubular widths
in Section~\ref{sec:tube-width}.
We use the initial position $\xi$ of $x(\cdot;\xi)$ to index the transformed
characteristic variables $\widehat y(\cdot;\xi)$, $n(\cdot;\xi)$, and $w(\cdot;\xi)$, and evaluate
the scalar solution of Section~\ref{sec:scalar-feedback} at the initial
magnitude $|\nabla\phi^0(\xi)|$.
Bothe, Fricke, and Soga \cite{BFS} and Bothe and Soga \cite{BS}
construct classical solutions by successive short-time applications
of the method of characteristics. Here the decomposed characteristic ODE system instead allows us to construct the family of characteristic curves directly from the initial data
for all $s\ge0$: $x(s;\xi)-w(s;\xi)n(s;\xi)\in\Om$ and $|p(s;\xi)|\in [\underline q,\overline q]$, while
the remaining variables are determined successively, even if
$x(s;\xi)$ leaves $\Om$. On any bounded time interval, both
$x(s;\xi)-w(s;\xi)n(s;\xi)$ and $x(s;\xi)$ approach $\Gam(s)$ uniformly as
$\xi$ approaches $\Gam(0)$, as proved in
Section~\ref{sec:injectivity-reconstruction}. Together with the
injectivity and nonsingularity on the interface established below,
this permits construction of a classical solution of
\eqref{eq:GSVE} near the moving interface in $\Om$ on each
bounded time interval. Joining these solutions gives a solution
on a possibly shrinking tubular neighborhood.

\subsection{Global characteristic curves}\label{sec:globalchar}

For an initial position $\xi\in U^0$, define the initial momentum magnitude and direction, signed scalar offset, and shifted position by
\begin{equation}\label{eq:reduced-initial-data}
 q_0(\xi):=|\nabla\phi^0(\xi)|,\qquad n_0(\xi):=\frac{\nabla\phi^0(\xi)}{q_0(\xi)},\qquad w_0(\xi):=\frac{\phi^0(\xi)}{q_0(\xi)},\qquad \widehat y_0(\xi):=\xi-w_0(\xi)n_0(\xi).
\end{equation}
By \eqref{eq:qdot}, the momentum magnitude is the scalar solution of Section~\ref{sec:scalar-feedback}:
\begin{equation}\label{eq:q-initial-system}
 |p(s;\xi)|=q(s;q_0(\xi)),\qquad q(0;q_0(\xi))=q_0(\xi).
\end{equation}
Equation \eqref{eq:ydot} determines the shifted position explicitly:
\begin{equation}\label{eq:yflow}
 \widehat y(s;\xi)=X(s,0,\widehat y_0(\xi))\in\Om\qquad\text{for all }s\ge0.
\end{equation}
From this point on we use the known flow on the right-hand side to represent the shifted position. The function $q(s;q_0(\xi))$ stays in $[\underline q,\overline q]$. For fixed $\xi$, the coefficient $A(s;\xi)=\nabla v(s,X(s,0,\widehat y_0(\xi)))$ in \eqref{eq:ndot} is now known. We solve that equation for $n(s;\xi)$ with $n(0;\xi)=n_0(\xi)$. Then $|n(s;\xi)|=1$. Integrating \eqref{eq:wdot} gives
\begin{equation}\label{eq:characteristic-offset}
 w(s;\xi)=w_0(\xi)\exp\left(\int_0^s[n(\tau;\xi)\cdot[A(\tau;\xi)^\T n(\tau;\xi)]-q(\tau;q_0(\xi))f'(q(\tau;q_0(\xi)))]\,\mathrm{d}\tau\right).
\end{equation}
In particular the offset vector is $w(s;\xi)n(s;\xi)$. Equivalently, integration of \eqref{eq:Phidot-red} gives
\begin{equation}\label{eq:Phi-explicit}
\begin{aligned}
 \Phi(s;\xi)=\phi^0(\xi)\exp\Biggl(\int_0^s\Bigl[n(\tau;\xi)\cdot[A(\tau;\xi)^\T n(\tau;\xi)]&+f(q(\tau;q_0(\xi)))
 -q(\tau;q_0(\xi))f'(q(\tau;q_0(\xi)))\Bigr]\,\mathrm{d}\tau\Biggr).
\end{aligned}
\end{equation}
The original characteristic variables are reconstructed by
\begin{equation}\label{eq:x-explicit}
\begin{gathered}
 p(s;\xi)=q(s;q_0(\xi))n(s;\xi),\quad \Phi(s;\xi)=q(s;q_0(\xi))w(s;\xi),\quad
 x(s;\xi)=X(s,0,\widehat y_0(\xi))+w(s;\xi)n(s;\xi).
\end{gathered}
\end{equation}

\begin{proposition}[Global characteristic curves]\label{prop:globalchar}
For all $s\ge0$ and $\xi\in U^0$, the formulas
\eqref{eq:q-initial-system}--\eqref{eq:x-explicit} define a
family satisfying \eqref{eq:xdot}--\eqref{eq:Phidot}, with
$x(s;\xi)\in\R^N$, $X(s,0,\widehat y_0(\xi))\in\Om$, and
$\underline q\le|p(s;\xi)|\le\overline q$. The family is jointly
$C^1$ in $(s,\xi)$, and
\begin{equation}\label{eq:signPhi}
 \sgn\Phi(s;\xi)=\sgn\phi^0(\xi)
 \qquad\text{whenever }\phi^0(\xi)\ne0.
\end{equation}
\end{proposition}

\begin{proof}
Assumption (H2) gives $X(s,0,\widehat y_0(\xi))\in\Om$ for all $s\ge0$, and
Section~\ref{sec:scalar-feedback} gives $q(s;q_0(\xi))\in [\underline q,\overline q]$.
Along each finite trajectory $A(s;\xi)$ is bounded.
Since the unit sphere is invariant under \eqref{eq:ndot},
$n(s;\xi)$ is defined for all $s\ge0$.
The integrand in \eqref{eq:Phi-explicit} is bounded on every finite
time interval, so $\Phi(s;\xi)$ is defined for all $s\ge0$ and preserves
the sign of $\phi^0(\xi)$. Proposition~\ref{prop:triangular}
then gives \eqref{eq:xdot}--\eqref{eq:Phidot}.
By the spatial $C^2$ regularity of $v$ and
$f\in C^2((0,\infty);\R)$, the right-hand sides of
\eqref{eq:xdot}--\eqref{eq:Phidot} are continuous in $s$
and have jointly continuous first derivatives in
$(x,p,\Phi)$ wherever $p\ne0$ and $x-\Phi p/|p|^2\in\Om$.
Since $\phi^0\in C^2(U^0;\R)$, the map
\[
 \xi\mapsto(x(0;\xi),p(0;\xi),\Phi(0;\xi))
 =(\xi,\nabla\phi^0(\xi),\phi^0(\xi))
\]
is continuously differentiable on $U^0$.
Standard differentiable dependence of ODE solutions
on initial data gives the stated joint $C^1$ regularity
and the variational equations for the $\xi$-derivatives.
\end{proof}

For $\xi\in\Gam(0)$, we have $\phi^0(\xi)=0$, and hence
\begin{equation}\label{eq:Phi-interface}
 \Phi(s;\xi)=0,
 \qquad
 x(s;\xi)=X(s,0,\xi).
\end{equation}
Together with \eqref{eq:signPhi}, these identities identify the
zero level set once $\xi\mapsto x(s;\xi)$ is shown to be injective.

In the following matrix calculations, vectors are regarded as column vectors,
and the Jacobian matrix of a scalar-valued function is regarded as a row vector.
Thus $\partial_\xi\Phi(s;\xi)=[\nabla_\xi\Phi(s;\xi)]^\T$.

To reconstruct the spatial gradient of the classical solution,
we use the following identity, valid for all $s\ge0$ and $\xi\in U^0$:
\begin{equation}\label{eq:characteristic-identity}
 \partial_\xi\Phi(s;\xi)=p(s;\xi)^{\T}\partial_\xi x(s;\xi).
\end{equation}
Indeed, \eqref{eq:char-general} gives
\[
\frac{\mathrm{d}}{\mathrm{d} s}\bigl(\partial_\xi\Phi(s;\xi)
       -p(s;\xi)^{\T}\partial_\xi x(s;\xi)\bigr) =-\partial_\Phi H(s,x(s;\xi),p(s;\xi),\Phi(s;\xi))
 \bigl(\partial_\xi\Phi(s;\xi)
       -p(s;\xi)^{\T}\partial_\xi x(s;\xi)\bigr).
\]
At $s=0$, the expression in parentheses vanishes because
$\Phi(0;\xi)=\phi^0(\xi)$,
$p(0;\xi)=\nabla\phi^0(\xi)$, and $x(0;\xi)=\xi$.
Uniqueness for this linear equation gives \eqref{eq:characteristic-identity}.
This identity follows from the characteristic ODE system alone and does not
require the prior existence of a classical solution.

To compute the derivative of the characteristic position on the interface, we relate $n(s;\xi)$ to the spatial derivative of the flow. 
Here $\partial_z X(s,0,\widehat y_0(\xi))
=\left.\partial_z X(s,0,z)\right|_{z=\widehat y_0(\xi)}$. 
 By the variational equation and \eqref{eq:yflow},
\[
 \frac{\mathrm{d}}{\mathrm{d}s}\partial_z X(s,0,\widehat y_0(\xi))=A(s;\xi)\partial_z X(s,0,\widehat y_0(\xi)).
\]
Combining this equation with \eqref{eq:ndot} gives
\[
 \frac{\mathrm{d}}{\mathrm{d}s}[[\partial_z X(s,0,\widehat y_0(\xi))]^\T n(s;\xi)]
 =[n(s;\xi)\cdot[A(s;\xi)^\T n(s;\xi)]][\partial_z X(s,0,\widehat y_0(\xi))]^\T n(s;\xi).
\]
Integration with the initial value $n_0(\xi)$ yields
\begin{equation}\label{eq:flow-normal-transport}
 [\partial_z X(s,0,\widehat y_0(\xi))]^\T n(s;\xi)=\exp\left(\int_0^s n(\tau;\xi)\cdot[A(\tau;\xi)^\T n(\tau;\xi)]\,\mathrm{d}\tau\right)n_0(\xi).
\end{equation}
This identity also identifies the geometric normal in Section~\ref{sec:characteristic-width-proof}.

\begin{proposition}[Nondegeneracy on the interface]\label{prop:nonsingular}
For every $s\ge0$ and every $\xi\in\Gam(0)$,
\[
 \det \partial_\xi x(s;\xi)=\det \partial_\xi X(s,0,\xi)\,
 \exp\left(-\int_0^s q(\tau;q_0(\xi)) f'(q(\tau;q_0(\xi)))\,\mathrm{d}\tau\right)>0.
\]
\end{proposition}
\begin{proof}
Fix $\xi\in\Gam(0)$. Since $\phi^0(\xi)=0$, we have
$\widehat y_0(\xi)=\xi$, $w_0(\xi)=0$, and $w(s;\xi)=0$
for all $s\ge0$. Differentiating the initial quantities
on $U^0$ before evaluating them on the interface gives
\[
 \partial_\xi\widehat y_0(\xi)
 =I-n_0(\xi)\otimes n_0(\xi),\qquad
 \partial_\xi w_0(\xi)=n_0(\xi)^\T.
\]
Differentiating \eqref{eq:characteristic-offset} yields
\[
 \partial_\xi w(s;\xi)
 =\exp\left(\int_0^s
 [n(\tau;\xi)\cdot[A(\tau;\xi)^\T n(\tau;\xi)]
 -q(\tau;q_0(\xi))f'(q(\tau;q_0(\xi)))]
 \,\mathrm{d}\tau\right)n_0(\xi)^\T.
\]
In particular,
$\partial_\xi w(s;\xi)
=[\partial_\xi w(s;\xi)n_0(\xi)]n_0(\xi)^\T$.
Hence, differentiating \eqref{eq:x-explicit}, we obtain
\[
\begin{aligned}
 \partial_\xi x(s;\xi)
 &=\partial_\xi X(s,0,\xi)
 [I-n_0(\xi)\otimes n_0(\xi)]
 +n(s;\xi)\partial_\xi w(s;\xi)\\
 &=\partial_\xi X(s,0,\xi)
 +\bigl[n(s;\xi)[\partial_\xi w(s;\xi)n_0(\xi)]
 -\partial_\xi X(s,0,\xi)n_0(\xi)\bigr]
 \otimes n_0(\xi)\\
 &=\partial_\xi X(s,0,\xi)
 \Bigl[I+\bigl[[\partial_\xi X(s,0,\xi)]^{-1}
 n(s;\xi)[\partial_\xi w(s;\xi)n_0(\xi)]
 -n_0(\xi)\bigr]\otimes n_0(\xi)\Bigr].
\end{aligned}
\]
Using the identity
\[
 \det(I+a\otimes b)=1+a\cdot b
 \qquad\text{for }a,b\in\R^N,
\]
together with $|n_0(\xi)|=1$, we find
\[
 \frac{\det\partial_\xi x(s;\xi)}
 {\det\partial_\xi X(s,0,\xi)}
 = [\partial_\xi w(s;\xi)n_0(\xi)]
 n_0(\xi)\cdot
 [[\partial_\xi X(s,0,\xi)]^{-1}n(s;\xi)]
 =\partial_\xi w(s;\xi)
 [\partial_\xi X(s,0,\xi)]^{-1}n(s;\xi).
\]
By \eqref{eq:flow-normal-transport}, the above expression
for $\partial_\xi w(s;\xi)$ can also be written as
\[
 \partial_\xi w(s;\xi)
 =\exp\left(-\int_0^s
 q(\tau;q_0(\xi))f'(q(\tau;q_0(\xi)))
 \,\mathrm{d}\tau\right)
 n(s;\xi)^\T\partial_\xi X(s,0,\xi).
\]
Substituting this identity into the determinant ratio
and using $|n(s;\xi)|=1$, we obtain
\[
 \frac{\det\partial_\xi x(s;\xi)}
 {\det\partial_\xi X(s,0,\xi)}
 =\exp\left(-\int_0^s
 q(\tau;q_0(\xi))f'(q(\tau;q_0(\xi)))
 \,\mathrm{d}\tau\right).
\]
The flow derivative is invertible and equals $I$ at $s=0$,
so its determinant is positive. This proves the assertion.
\end{proof}

\subsection{Construction of classical solutions on bounded time intervals}\label{sec:injectivity-reconstruction}

To construct a classical solution from the family of characteristic curves,
we seek a jointly $C^1$ inverse of the map $(s,\xi)\mapsto(s,x(s;\xi))$
near the moving interface on each bounded time interval. Fix $T>0$. Choose a small closed distance neighborhood of $\Gam(0)$
contained in $U^0$. For each $\xi$ in this neighborhood, let $y$ be a
nearest point on $\Gam(0)$. By \eqref{eq:Phi-interface},
$x(s;y)=X(s,0,y)\in\Gam(s)$. The segment from $y$ to $\xi$ lies
in the chosen initial neighborhood. Proposition~\ref{prop:globalchar}
gives uniform bounds on the spatial derivatives of the family of characteristic curves there for $0\le s\le T$. Hence
\[
 \dist(x(s;\xi),\Gam(s))\le |x(s;\xi)-x(s;y)|\le C_T\dist(\xi,\Gam(0)).
\]
The same argument applies to the shifted positions $X(s,0,\widehat y_0(\xi))$, since $\widehat y_0(y)=y$. In particular both distances tend to zero
 uniformly on $[0,T]$ as $\xi$ approaches $\Gam(0)$.
The set $\{X(s,0,y):0\le s\le T,\ y\in\Gam(0)\}$ is compact and
contained in $\Om$ by flow invariance, so it has positive distance from
$\partial\Om$. Taking the initial positions
sufficiently close to $\Gam(0)$ therefore keeps the characteristic
positions in $\Om$. The constant $C_T$ may grow with $T$. No estimate
uniform in time is needed here.
The next lemma establishes the desired inverse from injectivity and
nonsingularity on $\Gam(0)$, using a short extension to negative times
to apply the inverse function theorem at $s=0$.

\begin{lemma}[Space--time invertibility near the interface]\label{lem:injectivity}
For each $T>0$, there exist $\delta_T>0$ and an open neighborhood
$V_T\Subset U^0$ of $\Gam(0)$ such that the family of characteristic curves
extends to $s\in(-\delta_T,T+1)$ for $\xi\in V_T$, and the map
\[
 \Psi(s,\xi):=(s,x(s;\xi))
\]
restricted to $(-\delta_T,T+1)\times V_T$ is a jointly $C^1$
diffeomorphism onto its image. Moreover,
$x(s;V_T)\subset\Om$ for $0\le s<T+1$.
\end{lemma}

\begin{proof}
Extend $v$ to negative times by setting $v(s,y)=v(0,y)$ for
$s<0$. This extension is continuous in time and $C^2$ in space.
The characteristic ODE system therefore has a jointly $C^1$
solution family on an open neighborhood of $[-\delta,T+1]\times U_1$
for some $\delta>0$ and an open neighborhood $U_1\Subset U^0$ of $\Gam(0)$.
Here compactness of $\Gam(0)$ and the positive lower bound for
$q_0(\xi)$ ensure that the backward extension is uniform in $\xi$.

On $\Gam(0)$, the map $\xi\mapsto x(s;\xi)$ is injective for
$0\le s\le T+1$ by \eqref{eq:Phi-interface}, and its Jacobian matrix
is nonsingular by Proposition~\ref{prop:nonsingular}.
Both properties persist for sufficiently small negative $s$:
there $x(s;\xi)$ follows the flow of the extended velocity field
on $\Gam(0)$, and $\partial_\xi x(0;\xi)=I$.
Thus these properties hold on $[-\delta,T+1]\times\Gam(0)$,
after decreasing $\delta$ if necessary.

The Jacobian matrix of $\Psi$ is
\[
 \partial_{(s,\xi)}\Psi(s,\xi)
 =\begin{pmatrix}1&0\\[2pt]
 \partial_s x(s;\xi)&\partial_\xi x(s;\xi)\end{pmatrix}.
\]
Its determinant is nonzero on $[-\delta,T+1]\times\Gam(0)$ and,
by joint continuity and compactness, in a neighborhood of this set.
The inverse function theorem gives local injectivity of $\Psi$ there.
There is also a common open neighborhood $V_T\Subset U_1$ of $\Gam(0)$
on which $\xi\mapsto x(s;\xi)$ is injective for all $s\in[-\delta,T+1]$.
Indeed, otherwise two distinct initial positions approaching $\Gam(0)$
would have the same image at times converging to some
$s_*\in[-\delta,T+1]$. Injectivity on $\Gam(0)$ forces their limits
to coincide, contradicting local injectivity of $\Psi$ at the common
limiting point. We may also choose $V_T$ so that the Jacobian matrix of $\Psi$
is nonsingular throughout $[-\delta,T+1]\times V_T$.
Since the first component of $\Psi$ is $s$, fixed-time injectivity gives
injectivity on $(-\delta,T+1)\times V_T$. The inverse function theorem
then gives a jointly $C^1$ inverse on its image.
Finally, shrinking $V_T$ if necessary, the finite-time proximity
estimates above and the positive minimum distance from
$\Gam(s)$ to $\partial\Om$ on $[0,T+1]$ give
$x(s;V_T)\subset\Om$ for $0\le s<T+1$.
\end{proof}

Fix $T>0$ and let
$\mathcal O_T:=\Psi([0,T+1)\times V_T)\subset
[0,\infty)\times\Om$.
The inverse of this restriction of $\Psi$ has the form
$(t,x)\mapsto(t,\varphi(t,x))$. On $\mathcal O_T$ define
$\phi(t,x):=\Phi(t;\varphi(t,x))$.
The identity \eqref{eq:characteristic-identity} gives
\begin{equation}\label{eq:gradient-reconstruction}
 \nabla\phi(t,x)=p(t;\varphi(t,x)).
\end{equation}
Differentiating along the characteristic curves then gives
\[
 \partial_t\phi(t,x)
 =\left.\frac{\mathrm{d}}{\mathrm{d} s}\Phi(s;\xi)\right|_{s=t,\,\xi=\varphi(t,x)}
 -p(t;\varphi(t,x))\cdot\left.\frac{\mathrm{d}}{\mathrm{d} s}x(s;\xi)\right|_{s=t,\,\xi=\varphi(t,x)}
 =-H(t,x,\nabla\phi(t,x),\phi(t,x)).
\]
Thus $\phi$ solves \eqref{eq:GSVE} with the prescribed
initial data on $\mathcal O_T$. Its gradient is jointly $C^1$ by \eqref{eq:gradient-reconstruction}. The gradient-stabilized level set equation and (H1)
then give joint $C^2$ regularity (with right derivatives at $t=0$).

\Needspace{4\baselineskip}
\subsection{Proofs of Theorems \ref{thm:main} and \ref{thm:stabilization}}\label{sec:classical-proofs}

\begin{proof}[Proof of Theorem~\ref{thm:main}]
To join the finite-time solutions, choose $T_k{:=}k$
and nested neighborhoods $V_{k+1}\subset V_k$.
Let $\mathcal O_k$ be the set constructed above with $T=k$, which is open in $[0,\infty)\times\Om$.
On overlaps, the initial positions $\xi=\varphi(t,x)$ agree by injectivity
on the larger neighborhood of initial positions. Hence the local definitions
of $\phi$ coincide, giving a single classical solution on
$\Theta:=\bigcup_{k\ge1}\mathcal O_k$.
For each $k$, compactness of the spacetime interface over $[0,k]$
gives $\rho_k>0$ such that $\{t\}\times\Gam_{\rho_k}(t)\subset\Theta$
for $0\le t\le k$. Replace $\rho_k$ by $\min_{1\le j\le k}\rho_j$. Then
$\eps(t){:=}\tfrac12\rho_{\lceil t\rceil+1}$ gives a positive nonincreasing admissible width of $\Theta$. Since any $(t,x)\in\Theta$ belongs to some $\mathcal O_k$, its initial position $\xi\in V_k$ yields $(s,x(s;\xi))\in\mathcal O_k\subset\Theta$ for every $0\le s\le t$. The identities $\phi(s,x(s;\xi))=\Phi(s;\xi)$ and $\nabla\phi(s,x(s;\xi))=p(s;\xi)$ show that this is a characteristic curve of $\phi$. Thus $\Theta$ is a characteristic tubular neighborhood and $(\Theta,\phi)$ is a solution of \eqref{eq:GSVE}. Also, $\Theta_0\subset U^0$ by construction.

By \eqref{eq:Phi-interface}, \eqref{eq:signPhi}, and injectivity
of $\xi\mapsto x(t;\xi)$, the zero level set of the solution is exactly
$\Gam(t)$. For $\xi\in V_k\setminus\Gam(0)$ and $0\le s\le k+1$,
injectivity implies $x(s;\xi)\notin\Gam(s)$. Hence $X(0,s,x(s;\xi))$ remains in the initial phase of $\xi$.
By \eqref{eq:signPhi} and \eqref{eq:local-sign}, we obtain
the prescribed phase signs.  For each $(t,x)\in\Theta$, choose an initial position
$\xi=\varphi(t,x)$ for a suitable $k$. By
\eqref{eq:gradient-reconstruction} and \eqref{eq:q-initial-system},
$|\nabla\phi(t,x)|=q(t;q_0(\xi))$.
The invariance of $[\underline q,\overline q]$ established in Section~\ref{sec:scalar-feedback}
then gives \eqref{eq:q-main-general}. Order preservation for the scalar ODE gives the time-dependent bounds in \textup{(iii)}, and \eqref{eq:Phi-interface} identifies the initial position on the interface.

To prove \textup{(iv)}, let $\psi\in C^2(\Theta;\R)$ be another solution of \eqref{eq:GSVE} in the stated class. For each $(t,x)\in\Theta$, there exist $k\ge1$ and
$\xi\in V_k$ such that $t<k+1$ and $x=x(t;\xi)$.
By construction, $(s,x(s;\xi))\in\mathcal O_k\subset\Theta$ for all $0\le s\le t$.
Differentiating the gradient-stabilized level set equation for $\psi$ shows
that its characteristic curves satisfy \eqref{eq:xdot}--\eqref{eq:Phidot},
with the initial data $(\xi,\nabla\phi^0(\xi),\phi^0(\xi))$.
By uniqueness for the characteristic ODE system and continuation along
this curve in $\Theta$, we have
\[
 \psi(s,x(s;\xi))=\Phi(s;\xi)=\phi(s,x(s;\xi))
 \qquad\text{for all }0\le s\le t.
\]
In particular, $\psi(t,x)=\phi(t,x)$, proving uniqueness on $\Theta$.
\end{proof}

\begin{proof}[Proof of Theorem~\ref{thm:stabilization}]
Under \eqref{eq:stabilizing}, Theorem~\ref{thm:main}\,\textup{(iii)}, order preservation, and the scalar estimates of Section~\ref{sec:scalar-feedback} give \eqref{eq:q-to-beta} and, when $f'(\beta)<0$, \eqref{eq:exp-sharp}. On $\Gamma(t)$,
\eqref{eq:Phi-interface} and \eqref{eq:gradient-reconstruction} give
\[
 |\nabla\phi(t,X(t,0,\xi))|=q(t;q_0(\xi)).
\]
Under \eqref{eq:stabilizing} and $f'(\beta)<0$, the uniform scalar limit obtained from \eqref{eq:scalar-rescaled-identity} gives \eqref{eq:interface-asymptotic}.
Taking the maximum over $\Gamma(0)$ gives
\[
 \lim_{t\to\infty}e^{\lambda t}
 \sup_{x\in\Gamma(t)}\bigl||\nabla\phi(t,x)|-\beta\bigr|
 =\max_{\xi\in\Gamma(0)}|A_0(\xi)|.
\]
The limit is positive unless the initial interfacial gradient
magnitude equals $\beta$ everywhere.

We prove \eqref{eq:distance-defect}. Let $\eps$ be an admissible width of $\Theta$ and put $b(t):=\dist(\Gamma(t),\partial\Omega)$. By compactness of the moving interface on bounded time intervals, $b$ has a positive lower bound on each such interval. For each integer $n\ge0$, set
\[
 r_n:=\tfrac12\min\left\{\eps(n+1),\inf_{0\le s\le n+1}b(s)\right\}.
\]
The sequence $(r_n)$ is positive and nonincreasing. Its piecewise linear interpolation $r(t)$ on the intervals $[n,n+1]$ is positive, continuous, and nonincreasing and satisfies $r(t)<\eps(t)$ and $r(t)<b(t)$ for all $t\ge0$. Hence $\overline{\Gamma_{r(t)}(t)}\subset\Theta_t$, as required in \textup{(ii)}.
Fix $t\ge0$ and a point $x$ with $0<|d_t(x)|<r(t)/(1+\overline q/\underline q)$.
Integration from a nearest interface point to $x$ along the line segment, which lies in $\Gamma_{r(t)}(t)$, gives
\[
 |\phi(t,x)|\le |d_t(x)|\sup_{y\in\Theta_t}|\nabla\phi(t,y)|\le\overline q|d_t(x)|.
\]
For the reverse bound, follow the unit-speed gradient curve
\[
 \gamma'(\ell)=-\sgn(\phi(t,x))\frac{\nabla\phi(t,\gamma(\ell))}{|\nabla\phi(t,\gamma(\ell))|},\qquad\gamma(0)=x.
\]
Since
\[
 |d_t(x)|+\frac{|\phi(t,x)|}{\underline q}\le (1+\overline q/\underline q)|d_t(x)|<r(t),
\]
we may choose $R$ between the left-hand side and $r(t)$. Up to length $|\phi(t,x)|/\underline q$ the curve remains in the closed $R$-neighborhood of $\Gamma(t)$, a compact subset of $\Theta_t$. By local Lipschitz continuity of the normalized gradient field, it can be continued up to this length unless it reaches the interface earlier. Before reaching $\Gamma(t)$, $|\phi(t,\gamma(\ell))|$ decreases at a rate at least $\underline q$. Thus the curve reaches the interface at some length $\ell_*\le|\phi(t,x)|/\underline q$. Since $\ell_*\ge |d_t(x)|$, we have
\[
 |\phi(t,x)|=\int_0^{\ell_*}|\nabla\phi(t,\gamma(\ell))|\,\mathrm{d}\ell\ge |d_t(x)|\inf_{y\in\Theta_t}|\nabla\phi(t,y)|.
\]
The phase signs from Theorem~\ref{thm:main} give \eqref{eq:distance-defect}.

If \eqref{eq:stabilizing} holds for $\beta$, \eqref{eq:distance-defect}
bounds $|\phi(t,x)/d_t(x)-\beta|$ by
$\sup_{y\in\Theta_t}\bigl||\nabla\phi(t,y)|-\beta\bigr|$.
The asserted convergence and rate then follow from
\eqref{eq:q-to-beta} and \eqref{eq:exp-sharp}, respectively.
Finally, if $|\nabla\phi^0|\equiv b_0>0$ on $U^0$, then
Theorem~\ref{thm:main} gives $|\nabla\phi(t,y)|=q(t;b_0)$ for all $y\in\Theta_t$, so
\eqref{eq:distance-defect} yields \eqref{eq:scaled-distance}
outside $\Gamma(t)$. The identity also holds on $\Gamma(t)$ since
both sides vanish there. This recovers the signed-distance characterization
in \cite[Appendix~A, proof of Proposition~2.2]{BS} when $b_0=1$ and $f\equiv0$.
If $f(b_0)=0$, scalar uniqueness yields $q(t;b_0)=b_0$.
\end{proof}

\section{Evaluation of tubular widths}\label{sec:tube-width}
\subsection{Geometric tubular neighborhoods}\label{sec:geometry-width-proof}

\begin{proof}[Proof of Theorem~\ref{thm:geometry-width}]
We first analyze the normal coordinate map \eqref{eq:normal-coordinate-map} below, independently of the nonlinear level set equation. We establish a positive lower bound for $\operatorname{reach}(\Gam(t))$ on each bounded time interval. By inverting the normal coordinate map, we obtain joint $C^1$ regularity of $\mathcal P_t x$ and $d_t(x)$ on $\Theta_{\mathrm{geom}}$. We then derive formulas for $\nabla d_t(x)$ and $\partial_t d_t(x)$, whose joint $C^1$ regularity gives the required joint $C^2$ regularity of $d_t(x)$. These formulas also show that $d_t$ solves \eqref{eq:VE} and, when $f(1)=0$, \eqref{eq:general-intro}, with the prescribed signed distance initial data. Finally, we prove the characterization stated in Theorem~\ref{thm:geometry-width}\,\textup{(ii)}.

\Needspace{4\baselineskip}
\emph{Step 1. A positive lower bound for $\operatorname{reach}(\Gam(t))$.}
To prove the lower bound stated in \textup{(i)}, we construct a common normal neighborhood of the interfaces on each bounded time interval. Take a local
$C^2$ parametrization $y(0,\cdot)$ of $\Gam(0)$ on an open subset of
$\R^{N-1}$ and define the material parametrization
\[
 y(t,\sigma)=X(t,0,y(0,\sigma)).
\]
By the flow properties in Section~\ref{sec:hypotheses}, $y$ is jointly $C^2$ in $(t,\sigma)$,
and the columns of $\partial_\sigma y(t,\sigma)$ are linearly independent.
The inward unit normal $\nu(t,\sigma)$, obtained by normalizing the vector
of signed maximal minors of $\partial_\sigma y(t,\sigma)$ with the
appropriate sign, is therefore jointly $C^1$. Write $\nu_t(y)$ for the
inward unit normal at $y\in\Gam(t)$, so that
$\nu_t(y(t,\sigma))=\nu(t,\sigma)$.

Consider the normal coordinate map
\begin{equation}\label{eq:normal-coordinate-map}
 (t,z,r)\mapsto(t,X(t,0,z)+r\nu_t(X(t,0,z)))
 \qquad\text{for }t\ge0,\ z\in\Gam(0),\ r\in\R.
\end{equation}
In local coordinates it takes the form
$(t,\sigma,r)\mapsto(t,y(t,\sigma)+r\nu(t,\sigma))$.
The Jacobian matrix with respect to $(t,\sigma,r)$ is block triangular,
with diagonal blocks $1$ and the $N\times N$ matrix
\[
 \begin{pmatrix}
 \partial_\sigma y(t,\sigma)+r\partial_\sigma\nu(t,\sigma)
 &\nu(t,\sigma)
 \end{pmatrix}.
\]
At $r=0$ the latter matrix is nonsingular, since its columns form a
basis of $\R^N$. Thus the map is locally invertible at every point of
$[0,\infty)\times\Gam(0)\times\{0\}$ by the inverse function theorem
(using a local $C^1$ extension across $t=0$).
For every $T>0$, the map is injective on
$[0,T]\times\Gam(0)\times(-r_T,r_T)$ for some $r_T>0$. Indeed, otherwise
there would be two distinct triples with the same image and with both $r$-components tending to zero. By compactness of $[0,T]\times\Gam(0)$
and injectivity of $X(t,0,\cdot)$, they would converge along subsequences
to the same point of $[0,T]\times\Gam(0)\times\{0\}$, contradicting
local invertibility.

For the fixed-time arguments, we regard $d_t$ as the signed distance
function on $\R^N$, positive in $\Om^+(t)$ and negative outside
$\overline{\Om^+(t)}$. If $y\in\Gam(t)$ is any nearest point to
$x\in\R^N$, the vector $x-y$ is normal to $\Gam(t)$ at $y$ by the
first-order necessary condition for a minimum. When $x\ne y$, the open
segment joining $x$ and $y$ does not meet $\Gam(t)$. Hence, by the sign
convention,
\[
 x=y+d_t(x)\nu_t(y).
\]
Every $x\in\R^N$ with $\dist(x,\Gam(t))<r_T$ has a nearest point by
compactness, and the injectivity just established implies its uniqueness
for $0\le t\le T$. Consequently,
\[
 \inf_{0\le t\le T}\operatorname{reach}(\Gam(t))\ge r_T>0.
\]
Flow invariance and compactness also give a positive lower bound on
$\dist(\Gam(t),\pa\Om)$ on $[0,T]$. This proves the asserted lower bound
on $r_{\mathrm{geom}}$ and allows us to choose a positive continuous
function $g<r_{\mathrm{geom}}$, for instance by piecewise linear
interpolation of decreasing positive lower bounds on successive bounded
time intervals.
As noted after Definition~\ref{def:tubular-neighborhoods},
$\Theta_{\mathrm{geom}}$ in \eqref{eq:geometric-tube} is open in
$[0,\infty)\times\Om$.

\Needspace{4\baselineskip}
\emph{Step 2. Bijectivity of the normal coordinate map for $|r|<\operatorname{reach}(\Gam(t))$.}
At each fixed time $t\ge0$, the normal representation above gives surjectivity onto $\{x\in\R^N:\dist(x,\Gam(t))<\operatorname{reach}(\Gam(t))\}$. To establish injectivity of $(y,r)\mapsto y+r\nu_t(y)$ for $y\in\Gam(t)$ and $|r|<\operatorname{reach}(\Gam(t))$, we first derive the unit gradient property $|\nabla d_t(x)|=1$ for $0<|d_t(x)|<\operatorname{reach}(\Gam(t))$.

The projection $\mathcal P_t$ is well defined and continuous on
$\{x\in\R^N:\dist(x,\Gam(t))<\operatorname{reach}(\Gam(t))\}$ by
uniqueness of the nearest point and compactness of $\Gam(t)$. For any
$x$ in this set and sufficiently small $h\in\R^N$, the definition of the
distance gives
\[
 d_t(x+h)^2-d_t(x)^2\le2(x-\mathcal P_t x)\cdot h+|h|^2,\qquad
 d_t(x+h)^2-d_t(x)^2\ge2(x-\mathcal P_t(x+h))\cdot h+|h|^2.
\]
By continuity of $\mathcal P_t$, it follows that
$\nabla(d_t^2)(x)=2(x-\mathcal P_t x)$. Since the sign of $d_t$ is locally
constant away from $\Gam(t)$, the chain rule and the normal representation give
\[
 \nabla d_t(x)=\frac{x-\mathcal P_t x}{d_t(x)}=\nu_t(\mathcal P_t x)
 \qquad\text{for }0<|d_t(x)|<\operatorname{reach}(\Gam(t)).
\]
In particular, $|\nabla d_t(x)|=1$ there.

Using this property, we prove that
\begin{equation}\label{eq:normal-coordinate-identities}
 \mathcal P_t(y+r\nu_t(y))=y,\qquad d_t(y+r\nu_t(y))=r
 \quad\text{for all }y\in\Gam(t),\ |r|<\operatorname{reach}(\Gam(t)).
\end{equation}
These identities hold for sufficiently small $|r|$ by the injectivity in
Step~1: any nearest point to $y+r\nu_t(y)$ gives a normal representation
with signed distance of magnitude at most $|r|$.
Fix $y\in\Gam(t)$ and $0<r<\operatorname{reach}(\Gam(t))$.
If $\max_{z\in\partial B_r(y)}d_t(z)<r$, choose $0<\lambda<1$ such that
this maximum is less than $\lambda r$. Then the continuous function
$z\mapsto d_t(z)-\lambda|z-y|$ on $\overline B_r(y)$ is negative on
$\partial B_r(y)$ and positive at $y+\eps\nu_t(y)$ for sufficiently small
$0<\eps<r$. It therefore attains a positive maximum at an interior point
$z$ with $0<d_t(z)\le|z-y|<r$. At this point the first-order necessary
condition gives $|\nabla d_t(z)|=\lambda$, a contradiction.
Since $d_t\le r$ on $\partial B_r(y)$, there exists
$z\in\partial B_r(y)$ with $d_t(z)=r$. Thus
$|z-y|=d_t(z)=r$, and $y$ is a nearest point to $z$.
As $r<\operatorname{reach}(\Gam(t))$, we have $\mathcal P_t z=y$.
The normal representation gives $z=y+r\nu_t(y)$, proving the two identities
for positive $r$. Applying the same argument to $-d_t$ and $-\nu_t$
proves them for negative $r$.

Together with the normal representation, these identities show that
$(y,r)\mapsto y+r\nu_t(y)$ is a bijection from
$\Gam(t)\times(-\operatorname{reach}(\Gam(t)),\operatorname{reach}(\Gam(t)))$
onto $\{x\in\R^N:\dist(x,\Gam(t))<\operatorname{reach}(\Gam(t))\}$,
with inverse $x\mapsto(\mathcal P_t x,d_t(x))$.

\Needspace{4\baselineskip}
\emph{Step 3. Nonsingularity of the Jacobian matrix for $|r|<\operatorname{reach}(\Gam(t))$.}
To obtain a differentiable inverse of the normal coordinate map, we show
that the $N\times N$ Jacobian matrix of $(\sigma,r)\mapsto y(t,\sigma)+r\nu(t,\sigma)$,
namely,
\[
 \begin{pmatrix}
 \partial_\sigma y(t,\sigma)+r\partial_\sigma\nu(t,\sigma)
 &\nu(t,\sigma)
 \end{pmatrix},
\]
is nonsingular for every $|r|<\operatorname{reach}(\Gam(t))$, using the
second-order necessary condition for a nearest point.
By Step~2, for every $|r'|<\operatorname{reach}(\Gam(t))$, the function
\[
 \sigma\mapsto\tfrac12|y(t,\sigma)-y(t,\sigma_0)-r'\nu(t,\sigma_0)|^2
\]
has a minimum at $\sigma_0$. For any $\zeta\in\R^{N-1}$, set
$\sigma=\sigma_0+\ell\zeta$ and differentiate the resulting function of
$\ell$ twice at $\ell=0$. By the second-order necessary condition for a
minimum,
\[
 |\partial_\sigma y(t,\sigma_0)\zeta|^2
 -r'\nu(t,\sigma_0)\cdot\left.\frac{\mathrm{d}^2}{\mathrm{d} \ell^2}y(t,\sigma_0+\ell\zeta)\right|_{\ell=0}\ge0.
\]
Differentiating the orthogonality relation
$\nu(t,\sigma_0+\ell\zeta)\cdot\frac{\mathrm{d}}{\mathrm{d} \ell}y(t,\sigma_0+\ell\zeta)=0$
with respect to $\ell$ at $\ell=0$ gives
\[
 \nu(t,\sigma_0)\cdot\left.\frac{\mathrm{d}^2}{\mathrm{d} \ell^2}y(t,\sigma_0+\ell\zeta)\right|_{\ell=0}
 =-[\partial_\sigma y(t,\sigma_0)\zeta]\cdot
       [\partial_\sigma\nu(t,\sigma_0)\zeta].
\]
Consequently,
\[
 |\partial_\sigma y(t,\sigma_0)\zeta|^2
 +r'[\partial_\sigma y(t,\sigma_0)\zeta]\cdot
       [\partial_\sigma\nu(t,\sigma_0)\zeta]\ge0.
\]
Since this inequality holds for every $|r'|<\operatorname{reach}(\Gam(t))$,
letting $r'\to\pm\operatorname{reach}(\Gam(t))$ gives
\[
 |[\partial_\sigma y(t,\sigma_0)\zeta]\cdot[\partial_\sigma\nu(t,\sigma_0)\zeta]|
 \le\frac{|\partial_\sigma y(t,\sigma_0)\zeta|^2}{\operatorname{reach}(\Gam(t))}.
\]
For every $|r|<\operatorname{reach}(\Gam(t))$ and $\zeta\in\R^{N-1}$,
we therefore have
\[
 \begin{aligned}
 &|\partial_\sigma y(t,\sigma_0)\zeta|\,
   |[\partial_\sigma y(t,\sigma_0)+r\partial_\sigma\nu(t,\sigma_0)]\zeta|\ge [\partial_\sigma y(t,\sigma_0)\zeta]\cdot
   [(\partial_\sigma y(t,\sigma_0)+r\partial_\sigma\nu(t,\sigma_0))\zeta]\\
 &\quad=|\partial_\sigma y(t,\sigma_0)\zeta|^2
   +r[\partial_\sigma y(t,\sigma_0)\zeta]\cdot[\partial_\sigma\nu(t,\sigma_0)\zeta]
   \ge\left(1-\frac{|r|}{\operatorname{reach}(\Gam(t))}\right)
   |\partial_\sigma y(t,\sigma_0)\zeta|^2.
 \end{aligned}
\]
Since $\partial_\sigma y(t,\sigma_0)$ has linearly independent columns,
$|\partial_\sigma y(t,\sigma_0)\zeta|>0$ for every $\zeta\ne0$.
Dividing by this norm for $\zeta\ne0$, we obtain the following estimate,
which also holds for $\zeta=0$:
\[
 |[\partial_\sigma y(t,\sigma_0)+r\partial_\sigma\nu(t,\sigma_0)]\zeta|
 \ge\left(1-\frac{|r|}{\operatorname{reach}(\Gam(t))}\right)
 |\partial_\sigma y(t,\sigma_0)\zeta|.
\]
As $1-|r|/\operatorname{reach}(\Gam(t))>0$, this estimate gives
$|[\partial_\sigma y(t,\sigma_0)+r\partial_\sigma\nu(t,\sigma_0)]\zeta|>0$
for every $\zeta\ne0$. Hence the columns of
$\partial_\sigma y(t,\sigma_0)+r\partial_\sigma\nu(t,\sigma_0)$
are linearly independent. Moreover,
$\nu(t,\sigma_0)^\T\partial_\sigma y(t,\sigma_0)=0$ by orthogonality and
$\nu(t,\sigma_0)^\T\partial_\sigma\nu(t,\sigma_0)=0$ by differentiation
of $|\nu(t,\sigma)|^2=1$. Thus these $N-1$ columns are orthogonal to the
unit vector $\nu(t,\sigma_0)$, proving nonsingularity of the Jacobian
matrix with respect to $(\sigma,r)$ and hence, by the block triangular
structure in Step~1, of the Jacobian matrix with respect to $(t,\sigma,r)$. The last estimate
will also be used to bound the spatial derivative of the nearest-point
projection in the next step.

\Needspace{4\baselineskip}
\emph{Step 4. Regularity of the inverse normal coordinate map.}
We now apply the inverse function theorem to obtain the joint $C^1$
regularity of the nearest-point projection and the signed distance on
$\Theta_{\mathrm{geom}}$ in \eqref{eq:geometric-tube}.
Fix any $(t_0,x_0)\in\Theta_{\mathrm{geom}}$ and write
$x_0=y(t_0,\sigma_0)+r_0\nu(t_0,\sigma_0)$, where $r_0=d_{t_0}(x_0)$
and $|r_0|<g(t_0)$. By Step~3, the Jacobian matrix of the map
$(t,\sigma,r)\mapsto(t,y(t,\sigma)+r\nu(t,\sigma))$ is nonsingular at
$(t_0,\sigma_0,r_0)$. At $t_0=0$ we use the local $C^1$ extension as
in Step~1. The inverse function theorem therefore gives a jointly $C^1$
local inverse $(t,x)\mapsto(t,\sigma(t,x),r(t,x))$ on a neighborhood of
$(t_0,x_0)$ (relative to $[0,\infty)\times\Om$).
Since $|r(t_0,x_0)|=|r_0|<g(t_0)$, continuity of $r$ and $g$ ensures
that $|r(t,x)|<g(t)$ on a sufficiently small neighborhood of $(t_0,x_0)$.
By the identities in Step~2,
\[
 r(t,x)=d_t(x),\qquad \mathcal P_t x=y(t,\sigma(t,x)).
\]
Since $(t_0,x_0)$ was arbitrary, $\mathcal P_t x$ and $d_t(x)$ are jointly
$C^1$ on $\Theta_{\mathrm{geom}}$.

For later use in the proof of Theorem~\ref{thm:uniform-width}, we estimate
$\partial_x\mathcal P_t(x)$ on $\Theta_{\mathrm{geom}}$.
Differentiating the normal representation in a direction $h\in\R^N$, we obtain
\[
 h=[\partial_\sigma y(t,\sigma(t,x))+d_t(x)\partial_\sigma\nu(t,\sigma(t,x))]
          \partial_x\sigma(t,x)h
   +\nu(t,\sigma(t,x))(\nabla d_t(x)\cdot h).
\]
The two terms on the right-hand side are orthogonal. Thus the estimate
in Step~3 with $r=d_t(x)$ and $\zeta=\partial_x\sigma(t,x)h$ gives
\[
 |h|\ge\left(1-\frac{|d_t(x)|}{\operatorname{reach}(\Gam(t))}\right)
 |\partial_x\mathcal P_t(x)h|,
\]
where we have used
$\partial_x\mathcal P_t(x)=\partial_\sigma y(t,\sigma(t,x))\partial_x\sigma(t,x)$.
Hence
\begin{equation}\label{eq:projection-derivative-bound}
 \|\partial_x\mathcal P_t(x)\|_{\mathrm{op}}\le
 \left(1-\frac{|d_t(x)|}{\operatorname{reach}(\Gam(t))}\right)^{-1}
 \qquad\text{for }(t,x)\in\Theta_{\mathrm{geom}}.
\end{equation}

\Needspace{4\baselineskip}
\emph{Step 5. Joint $C^2$ regularity and classical solvability.}
The inverse function theorem gives only joint $C^1$ regularity. In
particular, the extended velocity $\widetilde v(t,x)=v(t,\mathcal P_t x)$
is jointly $C^1$, which alone does not give a jointly $C^2$ solution via
the characteristic solution formula for the linear transport equation;
see \cite[Section~2.1]{BS}. We instead use formulas for the first
derivatives of $d_t(x)$, starting from the normal representation
\[
 x=y(t,\sigma(t,x))+d_t(x)\nu(t,\sigma(t,x)).
\]
Differentiating with respect to $x$ at fixed $t$, we obtain
\[
 I=[\partial_\sigma y(t,\sigma(t,x))+d_t(x)\partial_\sigma\nu(t,\sigma(t,x))]
       \partial_x\sigma(t,x)+\nu(t,\sigma(t,x))\nabla d_t(x)^\T,
\]
where $I$ is the $N\times N$ identity matrix. Multiplying from the left
by $\nu(t,\sigma(t,x))^\T$ and using the orthogonality relations in Step~3
and $|\nu(t,\sigma(t,x))|=1$, we obtain
\begin{equation}\label{eq:signed-distance-gradient}
 \nabla d_t(x)=\nu(t,\sigma(t,x))=\nu_t(\mathcal P_t x).
\end{equation}
Differentiating the same normal representation with respect to $t$ at
fixed $x$ gives
\[
 \begin{aligned}
 0={}&\partial_t y(t,\sigma(t,x))
       +[\partial_\sigma y(t,\sigma(t,x))+d_t(x)\partial_\sigma\nu(t,\sigma(t,x))]
          \partial_t\sigma(t,x)\\
 &+\partial_t d_t(x)\nu(t,\sigma(t,x))+d_t(x)\partial_t\nu(t,\sigma(t,x)).
 \end{aligned}
\]
Taking the inner product with $\nu(t,\sigma(t,x))$ and using the same
orthogonality relations together with
$\nu(t,\sigma)\cdot\partial_t\nu(t,\sigma)=0$ gives
\[
 0=\nu(t,\sigma(t,x))\cdot\partial_t y(t,\sigma(t,x))+\partial_t d_t(x).
\]
Since $\partial_t y(t,\sigma)=v(t,y(t,\sigma))$, we obtain
\[
 \partial_t d_t(x)=-v(t,\mathcal P_t x)\cdot\nabla d_t(x).
\]
The right-hand sides of the formulas for $\nabla d_t(x)$ and
$\partial_t d_t(x)$ are jointly $C^1$ on $\Theta_{\mathrm{geom}}$.
Thus $(t,x)\mapsto d_t(x)$ belongs to $C^2(\Theta_{\mathrm{geom}};\R)$,
with right derivatives at $t=0$.
This proves the required regularity for the geometric tubular neighborhood.

The spatial gradient formula gives $|\nabla d_t|=1$, and the normal
representation gives $\mathcal P_t x=x-d_t(x)\nabla d_t(x)$. The time
derivative formula therefore shows that $d_t$ solves \eqref{eq:VE}
and also \eqref{eq:general-intro} when $f(1)=0$. If $\phi^0=d_0$ on $U^0$,
the initial condition holds on $\Gam_{g(0)}(0)\subset U^0$.
This proves \textup{(i)}. 

\emph{Proof of \textup{(ii)}.}
Fix $t\ge0$ and $0<r\le\dist(\Gam(t),\pa\Om)$. We first show that
any function $u$ satisfying the stated conditions must equal $d_t$ and
that $r\le r_{\mathrm{geom}}(t)$.
Since $|\nabla u|=1$, the gradient curves
\[
 \frac{\mathrm{d}}{\mathrm{d} \ell}\gamma(\ell)=\nabla u(\gamma(\ell)),\qquad \gamma(0)=y\in\Gam(t),
\]
satisfy
\[
 \frac{\mathrm{d}}{\mathrm{d} \ell}\nabla u(\gamma(\ell))
 =D^2u(\gamma(\ell))\nabla u(\gamma(\ell))
 =\tfrac12\nabla(|\nabla u|^2)(\gamma(\ell))=0.
\]
Thus $\gamma(\ell)=y+\ell\nabla u(y)$ and
$\nabla u(\gamma(\ell))=\nabla u(y)$ as long as
the segment stays in $\Gam_r(t)$.
Moreover,
\[
 \frac{\mathrm{d}}{\mathrm{d} \ell}u(\gamma(\ell))
 =\nabla u(\gamma(\ell))\cdot\frac{\mathrm{d}}{\mathrm{d} \ell}\gamma(\ell)
 =|\nabla u(\gamma(\ell))|^2=1.
\]
Since $u(\gamma(0))=u(y)=0$, we obtain
$u(\gamma(\ell))=\ell$. 
The zero level set and sign conditions give $\nabla u(y)=\nu_t(y)$
on $\Gam(t)$. For any $x\in\Gam_r(t)\setminus\Gam(t)$, choose a nearest
point $y\in\Gam(t)$. The normal representation in Step~1 gives
$x=y+d_t(x)\nabla u(y)$. The segment from $y$ to $x$ is contained in
$\Gam_r(t)$, since each point on it is at distance at most $|x-y|<r$
from $\Gam(t)$. Hence the gradient curve can be continued along the
segment to $\ell=d_t(x)$, giving
$u(x)=d_t(x)$ and $\nabla u(x)=\nabla u(y)$. These identities also hold on
$\Gam(t)$, with $y=x$. In particular, every nearest point is given by
\[
 y=x-u(x)\nabla u(x).
\]
Thus the nearest point is unique. This is the gradient-curve argument
of \cite[Appendix~A, proof of Proposition~2.2]{BS}.
Since $r\le\dist(\Gam(t),\pa\Om)$, the entire set
$\{x\in\R^N:\dist(x,\Gam(t))<r\}$ is contained in $\Om$. Consequently,
$r\le\operatorname{reach}(\Gam(t))$, and hence $r\le r_{\mathrm{geom}}(t)$.

Conversely, suppose that $0<r\le r_{\mathrm{geom}}(t)$. Then every $x\in\Gam_r(t)$ satisfies $\dist(x,\Gam(t))<\operatorname{reach}(\Gam(t))$. With $t$ fixed,
the argument of Step~4 with $g(t)$ replaced by
$\operatorname{reach}(\Gam(t))$ gives spatial $C^1$ regularity of
$\mathcal P_t x$ and $d_t(x)$ on $\Gam_r(t)$. The spatial gradient
formula in Step~5 then gives $d_t\in C^2(\Gam_r(t);\R)$ and
$|\nabla d_t|=1$ there. Thus $u=d_t$ satisfies all the stated conditions,
including when $r=r_{\mathrm{geom}}(t)$.
\end{proof}

In contrast to the approach in
\cite[Section~2.1]{BS}, we have justified the velocity extension equation
for signed distance initial data directly from the geometry, without first constructing a classical solution of the nonlinear equation.
For general initial data, however, the shifted point $x-\phi\nabla\phi/|\nabla\phi|^2$ in \eqref{eq:VE}
need not even lie on $\Gam(t)$. The inverse normal coordinate map in
Steps~1--4 still determines $d_t$, but the construction in Step~5 no
longer yields a solution with the prescribed initial data. The classical
construction in \cite[Theorem~2.6]{BS} and Section~\ref{sec:classical-construction}
instead relies on inversion of the characteristic position map.

\subsection{Characteristic positions and geometric normal coordinates}\label{sec:characteristic-width-proof}

The finite-time construction in Section~\ref{sec:classical-construction} uses nondegeneracy on the interface and allows the initial neighborhood to shrink with the time interval. To analyze the width itself, we use the geometric normal coordinate map of Section~\ref{sec:geometry-width-proof} as a reference. We use the characteristic ODEs \eqref{eq:ydot}--\eqref{eq:ndot} and \eqref{eq:wdot} with the initial values \eqref{eq:reduced-initial-data} for $\xi\in U^0$. The two position representations that will be used in the subsequent analysis are
\begin{equation}\label{eq:geometric-position-flow}
 x(t;\xi)=X(t,0,\widehat y_0(\xi))+w(t;\xi)n(t;\xi),\qquad z=\mathcal P_t z+d_t(z)\nabla d_t(z).
\end{equation}
The first follows from \eqref{eq:x-explicit}, while the second is the geometric normal coordinate representation of an arbitrary point $z$ in a geometric tubular neighborhood of $\Gam(t)$. For signed distance initial data, the analysis of $x(t;\xi)$ reduces to determining the evolution of the signed scalar offset $w(t;\xi)$ (Theorem~\ref{thm:characteristic-coverage}). In the proof of Theorem~\ref{thm:uniform-width}, we will compare the two representations in \eqref{eq:geometric-position-flow} with $w(t;\xi)=d_t(z)$ and estimate the differences $X(t,0,\widehat y_0(\xi))-\mathcal P_t z$ and $n(t;\xi)-\nabla d_t(z)$. To prepare for these arguments, we estimate the initial differences $\widehat y_0(\xi)-\mathcal P_0\xi$, $w_0(\xi)-d_0(\xi)$, and $n_0(\xi)-\nabla d_0(\xi)$, and establish the identity $n(t;y)=\nu_t(X(t,0,y))$ for $y\in\Gam(0)$.

\emph{Comparison with geometric normal coordinates at the initial time.}
For $\xi$ in a sufficiently small initial tubular neighborhood, the normal coordinate representation gives $\xi=\mathcal P_0\xi+d_0(\xi)\nabla d_0(\xi)$ with $\nabla d_0(\xi)=\nu_0(\mathcal P_0\xi)$ by \eqref{eq:signed-distance-gradient}. At the nearest point, $\phi^0(\mathcal P_0\xi)=0$ and $\nabla\phi^0(\mathcal P_0\xi)=q_0(\mathcal P_0\xi)\nabla d_0(\xi)$. Taylor's formula along the normal segment, the $C^2$ regularity of $\phi^0$, and compactness of the interface yield, uniformly,
\[
 \phi^0(\xi)=q_0(\mathcal P_0\xi)d_0(\xi)+O(|d_0(\xi)|^2),\qquad
 \nabla\phi^0(\xi)=q_0(\mathcal P_0\xi)\nabla d_0(\xi)+O(|d_0(\xi)|).
\]
Since $q_0$ is Lipschitz on these segments and has a positive lower bound, $w_0(\xi)=d_0(\xi)+O(|d_0(\xi)|^2)$ and $n_0(\xi)=\nabla d_0(\xi)+O(|d_0(\xi)|)$. Substituting these formulas into $\widehat y_0(\xi)=\xi-w_0(\xi)n_0(\xi)$ cancels the terms of first order in the distance. Hence
\begin{equation}\label{eq:initial-geometric-discrepancies}
 |\widehat y_0(\xi)-\mathcal P_0\xi|+|w_0(\xi)-d_0(\xi)|\le C|d_0(\xi)|^2,\qquad |n_0(\xi)-\nabla d_0(\xi)|\le C|d_0(\xi)|.
\end{equation}
No closeness of the initial function to the signed distance is assumed. By the finite-time Lipschitz bounds of the flow, in particular $\dist(X(s,0,\widehat y_0(\xi)),\Gam(s))\le C_T|d_0(\xi)|^2$ for $0\le s\le T$. This bound need not be uniform in $T$. For signed distance initial data the three differences in \eqref{eq:initial-geometric-discrepancies} vanish.

\emph{Coincidence of the unit momentum direction $n(t;y)$ and the interface normal $\nu_t(X(t,0,y))$.}
For any $y\in\Gam(0)$, $\widehat y_0(y)=y$ and $n_0(y)=\nu_0(y)$. By \eqref{eq:flow-normal-transport},
for every $\zeta\in\R^N$ with $\zeta\cdot\nu_0(y)=0$, we have
\[
\begin{aligned}
 n(t;y)\cdot[\partial_y X(t,0,y)\zeta]
 &=[[\partial_y X(t,0,y)]^\T n(t;y)]\cdot\zeta\\
 &=\exp\left(\int_0^t
 n(s;y)\cdot[A(s;y)^\T n(s;y)]\,\mathrm{d}s
 \right)\nu_0(y)\cdot\zeta=0.
\end{aligned}
\]
Since $X(t,0,\cdot)$ maps $\Gam(0)$ diffeomorphically
onto $\Gam(t)$, we have
 $ \partial_y X(t,0,y)T_y\Gam(0)
 =T_{X(t,0,y)}\Gam(t)$. 
Thus, since $|n(t;y)|=1$, we have
$n(t;y)=\pm\nu_t(X(t,0,y))$.
By continuity and $n(0;y)=\nu_0(y)$, we obtain
\[
 n(t;y)=\nu_t(X(t,0,y))\qquad\text{for }t\ge0,\ y\in\Gam(0).
\]
Recalling \eqref{eq:signed-distance-gradient}, we have
\begin{equation}\label{eq:normal-direction-reference}
 n(t;X(0,t,\mathcal P_t z))=\nu_t(X(t,0,X(0,t,\mathcal P_t z)))=\nu_t(\mathcal P_t z)=\nabla d_t(z)\quad\mbox{ for any $z\in(\Theta_{\mathrm{geom}})_t$}.
\end{equation}

\begin{proof}[Proof of Theorem~\ref{thm:characteristic-coverage}]
For signed distance initial data, we use the evolution of $w$ in
\eqref{eq:geometric-position-flow} to obtain the characteristic positions and
then determine the width of the characteristic tubular neighborhood.

\emph{Proof of \textup{(i)}: characteristic positions for signed distance initial data.}
For the family of characteristic curves defined on $[0,\infty)$ in Proposition~\ref{prop:globalchar}, signed distance initial data give, for $\xi\in\Gam_{g(0)}(0)$,
\[
 \widehat y_0(\xi)=\mathcal P_0\xi,\qquad w_0(\xi)=d_0(\xi),\qquad n_0(\xi)=\nabla d_0(\xi),\qquad q_0(\xi)=1.
\]
Since $f(1)=0$, $q(t;1)=1$. The shifted position is $X(t,0,\mathcal P_0\xi)$, and \eqref{eq:ndot} has the same coefficient and initial value for $\xi$ and $\mathcal P_0\xi$. By uniqueness, \eqref{eq:normal-direction-reference} with $z=X(t,0,\mathcal P_0\xi)$, and \eqref{eq:signed-distance-gradient}, we have
\[
 n(t;\xi)=n(t;\mathcal P_0\xi)=\nabla d_t(X(t,0,\mathcal P_0\xi))=\nu_t(X(t,0,\mathcal P_0\xi)).
\]
Multiplying \eqref{eq:flow-normal-transport} by $[\partial_z X(t,0,\mathcal P_0\xi)]^{-\T}$ from the left and using $|n(t;\xi)|=1$, we obtain
\[
 \exp\left(\int_0^t n(s;\xi)\cdot[A(s;\xi)^\T n(s;\xi)]\,\mathrm{d}s\right)=\frac{1}{|[\partial_z X(t,0,\mathcal P_0\xi)]^{-\T}\nabla d_0(\xi)|}.
\]
With $\kappa=-f'(1)$, substitution into \eqref{eq:characteristic-offset} gives
\[
\begin{aligned}
 w(t;\xi)&=d_0(\xi)e^{\kappa t}\exp\left(\int_0^t n(s;\xi)\cdot[A(s;\xi)^\T n(s;\xi)]\,\mathrm{d}s\right)\\
 &=\frac{d_0(\xi)e^{\kappa t}}{|[\partial_z X(t,0,\mathcal P_0\xi)]^{-\T}\nabla d_0(\xi)|}=d_0(\xi)M_\kappa(t,\mathcal P_0\xi).
\end{aligned}
\]
In the last equality we used \eqref{eq:signed-distance-gradient} and \eqref{eq:normal-stretch}. For the initial normal coordinates $(y,r)$ in \textup{(i)}, \eqref{eq:normal-coordinate-identities} gives $\mathcal P_0\xi=y$ and $d_0(\xi)=r$. Consequently, by \eqref{eq:geometric-position-flow},
\begin{equation}\label{eq:distance-characteristics}
 x(t;\xi)=X(t,0,\mathcal P_0\xi)+d_0(\xi)M_\kappa(t,\mathcal P_0\xi)\nu_t(X(t,0,\mathcal P_0\xi)).
\end{equation}

\emph{Proof of \textup{(ii)}: width of the characteristic tubular neighborhood.}
The position representation \eqref{eq:distance-characteristics} holds for all $t\ge0$ and $\xi\in\Gam_{g(0)}(0)$, even if $(s,x(s;\xi))\notin\Theta_{\mathrm{geom}}$ for some $s\in[0,t]$. To determine the characteristic tubular neighborhood for the signed distance solution, we restrict to curves satisfying $(s,x(s;\xi))\in\Theta_{\mathrm{geom}}$ for all $s\in[0,t]$.
Fix $t\ge0$ and $y\in\Gam(0)$, and write $\xi=y+r\nu_0(y)$ with $|r|<g(0)$.
Along a characteristic curve of the signed distance solution from $\xi$ that
stays in $\Theta_{\mathrm{geom}}$ throughout $[0,t]$, \textup{(i)} gives
$|r|M_\kappa(s,y)=|w(s;\xi)|=|d_s(x(s;\xi))|<g(s)$ for all $s\in[0,t]$.
Conversely, if this inequality holds for every $s\in[0,t]$, then by
\eqref{eq:distance-characteristics} and \eqref{eq:normal-coordinate-identities}
$(s,x(s;\xi))\in\Theta_{\mathrm{geom}}$ for all $s\in[0,t]$. Using the formulas for $w$, $n$,
and $q$ in \textup{(i)} and \eqref{eq:signed-distance-gradient}, we have
\[
 \Phi(s;\xi)=w(s;\xi)=d_s(x(s;\xi)),\qquad p(s;\xi)=n(s;\xi)=\nabla d_s(x(s;\xi)).
\]
Thus it is a characteristic curve of the signed distance solution.
Hence the admissible initial positions for reaching the spatial slice at time $t$
within $\Theta_{\mathrm{geom}}$ are characterized by
\[
 |r|M_\kappa(s,y)<g(s)\quad\text{for all }s\in[0,t]
 \quad\Longleftrightarrow\quad |r|<\min_{0\le s\le t}\frac{g(s)}{M_\kappa(s,y)}.
\]
Here the minimum is attained and $M_\kappa(0,y)=1$. At time $t$, the signed
distance in \eqref{eq:distance-characteristics} is $\rho=rM_\kappa(t,y)$ by
\eqref{eq:normal-coordinate-identities}. Multiplying the last inequality by
$M_\kappa(t,y)>0$ gives precisely $|\rho|<c_\kappa(t,y)$ in
\eqref{eq:coverage-width}, proving the spatial slice formula and the normal width assertion.

\Needspace{6\baselineskip}
By \eqref{eq:normal-stretch},
\[
 \frac{M_\kappa(t,y)}{M_\kappa(s,y)}
 =e^{\kappa(t-s)}\frac{M_0(t,y)}{M_0(s,y)}.
\]
For each $0\le s\le t$, the expression minimized in
\eqref{eq:coverage-width} is nondecreasing in $\kappa\ge0$, so
$c_\kappa(t,y)$ is nondecreasing in $\kappa$. Taking $s=t$ gives
$c_\kappa(t,y)\le g(t)$. The spatial slice formula gives the asserted
inclusions of the tubular neighborhoods.

By \eqref{eq:coverage-width} and the positivity and continuity of $g$ and
$M_\kappa$, the function $c_\kappa$ is positive and continuous.
The spatial slice formula and continuity of the inverse normal coordinate map
give openness of $\Theta_{\rm char}^{\kappa}$, and
\[
 \eps(t):=\min_{0\le s\le t,\ y\in\Gam(0)}c_\kappa(s,y)
\]
is an admissible width in the sense of the convention preceding Definition~\ref{def:tubular-neighborhoods}.

By \eqref{eq:normal-coordinate-map} and $M_\kappa(t,y)>0$, each point of
$\Theta_{\rm char}^{\kappa}$ is reached from a unique admissible initial position
$\xi$. The method of characteristics thus yields the signed distance solution $\phi(t,x)=\Phi(t;\xi)=d_t(x)$, which is of class $C^2$ by Theorem~\ref{thm:geometry-width}\,\textup{(i)}.

By the definition of $\Theta_{\rm char}^{\kappa}$ in Section~\ref{sec:characteristic-width}, if $(s,x(s;\xi))\in\Theta_{\mathrm{geom}}$ for all $s\in[0,t]$ along a characteristic curve of $d$, then $(s,x(s;\xi))\in\Theta_{\rm char}^{\kappa}$ for all $s\in[0,t]$. Thus $\Theta_{\rm char}^{\kappa}$ is a characteristic tubular neighborhood for $d$ in the sense of Definition~\ref{def:tubular-neighborhoods}\,\textup{(ii)}. To prove uniqueness, let $\psi$ be a jointly $C^2$ solution of the respective equation on $\Theta_{\rm char}^{\kappa}$ or $\Theta_{\mathrm{geom}}$, with nonvanishing spatial gradient and initial level set function $d_0$ on $\Gam_{g(0)}(0)$. The characteristic curves associated with $\psi$ satisfy \eqref{eq:char-general}, with the same initial conditions as those of the signed distance solution. By uniqueness for the characteristic ODE system and continuation along the space-time trajectory within the common domain of the two solutions, we have
\[
 \psi(s,x(s;\xi))=\Phi(s;\xi)=d_s(x(s;\xi))\qquad (0\le s\le t).
\]
Since $(t,x)$ was arbitrary in $\Theta_{\rm char}^{\kappa}$, this proves the asserted uniqueness and agreement, independently of the method used to construct $\psi$.

\emph{Proof of \textup{(iii)}: recovery of the entire geometric tubular neighborhood.}
Since $g$ is nonincreasing, to show that $c_\kappa(t,y)=g(t)$ in
\eqref{eq:coverage-width}, it suffices to show that $M_\kappa(t,y)\ge M_\kappa(s,y)$
for $0\le s\le t$.
By \eqref{eq:normal-stretch} and the exponential identity obtained in \textup{(i)}
with $\xi=y\in\Gam(0)$, we have
\[
 \frac{M_\kappa(t,y)}{M_\kappa(s,y)}
 =\exp\left(\int_s^t [\kappa+n(\tau;y)\cdot[A(\tau;y)^\T n(\tau;y)]]\,\mathrm{d}\tau\right)\ge1.
\]
The inequality follows from \eqref{eq:normal-strain-bound}, since
$n(\tau;y)=\nabla d_\tau(X(\tau,0,y))$ and
$A(\tau;y)=\nabla v(\tau,X(\tau,0,y))$. Consequently,
\[
 g(s)\frac{M_\kappa(t,y)}{M_\kappa(s,y)}\ge g(t)\qquad\text{for }0\le s\le t,
\]
with equality at $s=t$. Hence \eqref{eq:coverage-width} gives $c_\kappa(t,y)=g(t)$,
and the spatial slice formula in \textup{(ii)} gives
$\Theta_{\rm char}^{\kappa}=\Theta_{\mathrm{geom}}$.
The assertion about uniqueness from the initial level set function follows from \textup{(ii)}.
\end{proof}

\begin{figure}[!ht]
\centering
\begin{tikzpicture}[every node/.append style={text=black},x=2.0cm,y=1.15cm,>=Latex,font=\small]
\begin{scope}
\fill[gray!8] (-1,0) rectangle (1,3);
\fill[blue!5] (-1,0)-- plot[domain=0:3,samples=60,variable=\s] ({-exp(-.4*\s)},\s)--plot[domain=3:0,samples=60,variable=\s] ({exp(-.4*\s)},\s)--cycle;
\draw[black!55,dashed] (-1,0)--(-1,3) (1,0)--(1,3);
\draw[thick] (0,0)--(0,3);
\foreach \r in {-.9,-.6,-.3,.3,.6,.9}{\draw[blue!42] plot[domain=0:3,samples=40,variable=\s] ({\r*exp(-.4*\s)},\s);}
\draw[blue!65!black,thick] plot[domain=0:3,samples=60,variable=\s] ({exp(-.4*\s)},\s);
\draw[blue!65!black,thick] plot[domain=0:3,samples=60,variable=\s] ({-exp(-.4*\s)},\s);
\pgfmathsetmacro{\entry}{3+ln(.72)/.4}
\draw[orange!65!black,very thick,->] plot[domain=3:\entry,samples=35,variable=\s] ({.72*exp(.4*(3-\s))},\s);
\fill[orange!65!black] (.72,3) circle(1.6pt);\draw[orange!65!black,fill=white] (1,\entry) circle(1.8pt);
\node[above] at (.72,3) {$x$};
\draw[<->,blue!65!black] (0,3.34)--({exp(-1.2)},3.34) node[midway,above] {$c_0$};
\node at (0,3.92) {$(a)\ \kappa=0$};
\draw[->] (-1.25,0)--(-1.25,3.24) node[above] {$s$};
\draw[->] (-1.25,0)--(1.16,0) node[right] {$d_s$};
\node[below] at (-1,0) {$-g$};\node[below] at (0,0) {$0$};\node[below] at (1,0) {$g$};
\node[left] at (-1.25,3) {$t$};
\end{scope}
\begin{scope}[shift={(3.4,0)}]
\fill[blue!5] (-1,0) rectangle (1,3);
\draw[black!55,dashed] (-1,0)--(-1,3) (1,0)--(1,3);
\begin{scope}\clip (-1,0) rectangle (1,3);
\foreach \r in {-.9,-.6,-.3,-.15,.15,.3,.6,.9}{\draw[blue!42] plot[domain=0:3,samples=40,variable=\s] ({\r*exp(.4*\s)},\s);}
\end{scope}
\draw[thick] (0,0)--(0,3);
\draw[blue!65!black,very thick,->] plot[domain=3:0,samples=40,variable=\s] ({.72*exp(.4*(\s-3))},\s);
\fill[blue!65!black] (.72,3) circle(1.6pt);\fill[blue!65!black] ({.72*exp(-1.2)},0) circle(1.6pt);
\node[above] at (.72,3) {$x$};\node[below right] at ({.72*exp(-1.2)},0) {$\xi$};
\draw[<->,blue!65!black] (0,3.34)--(1,3.34) node[midway,above] {$c_\kappa=g$};
\node at (0,3.92) {$(b)\ \kappa>a$};
\draw[->] (-1.25,0)--(-1.25,3.24) node[above] {$s$};
\draw[->] (-1.25,0)--(1.16,0) node[right] {$d_s$};
\node[below] at (-1,0) {$-g$};\node[below] at (1,0) {$g$};\node[left] at (-1.25,3) {$t$};
\end{scope}
\end{tikzpicture}
\caption{Illustration of \eqref{eq:coverage-width}
along the normal through $X(s,0,y)$ for fixed
$y\in\Gam(0)$, with constant $g$ and
$M_0(s,y)=e^{-as}$, $a>0$.
Panel (a) shows the smaller characteristic tubular
neighborhood (blue shading) and a backward characteristic
curve reaching the lateral boundary before the initial
slice (orange).
Panel (b) illustrates the recovery of the full geometric
tubular neighborhood when $\kappa>a$.}
\label{fig:bms-coverage-mechanism}\end{figure}
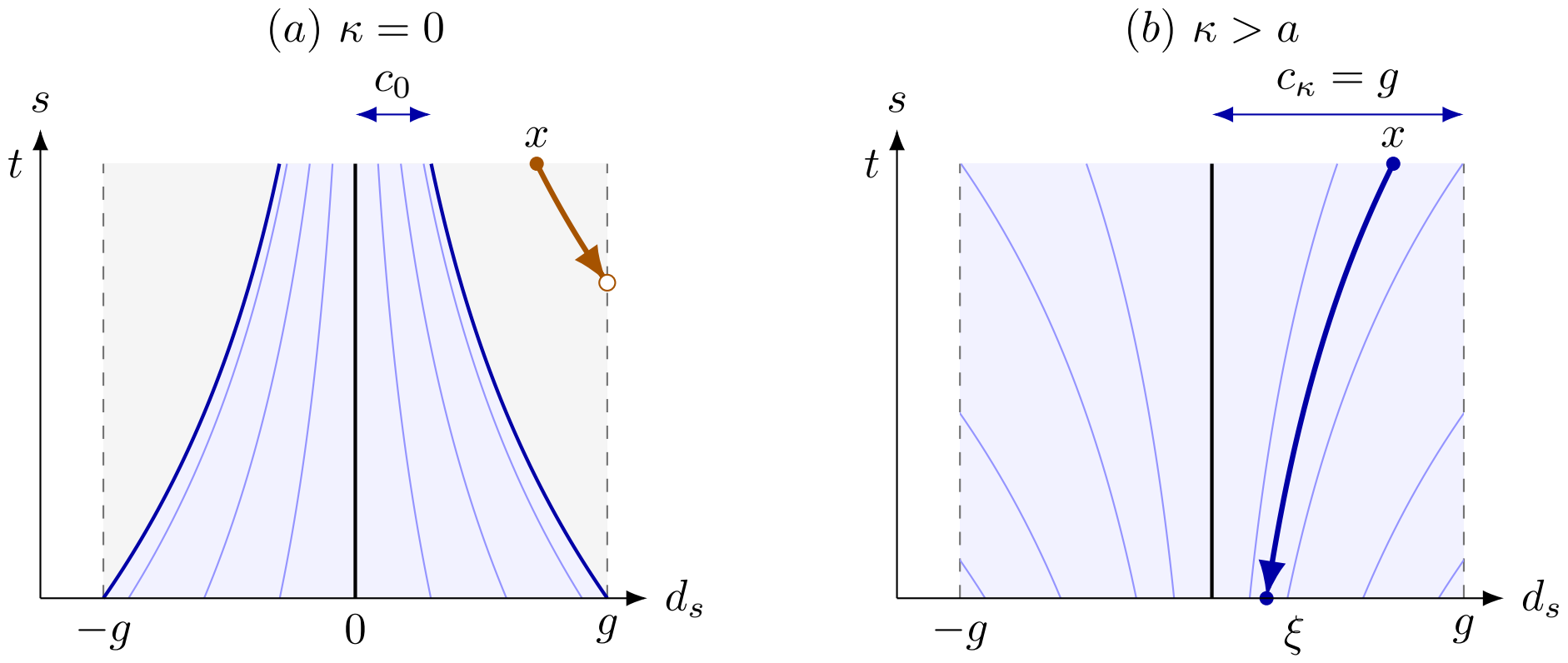

Figure~\ref{fig:bms-coverage-mechanism} illustrates the effect of feedback
on the characteristic tubular neighborhood in terms of the signed distance to the
interface along the normal through $X(s,0,y)$ for fixed $y\in\Gam(0)$.

\FloatBarrier

\Needspace{12\baselineskip}
\subsection{Loss of a uniform width under perturbations}\label{sec:perturbation-width-proof}

\begin{proof}[Proof of Theorem~\ref{thm:no-uniform-tube}]
\emph{Step 1. Strategy of the construction.}
We start from the characteristic position representation \eqref{eq:x-explicit}.
To exclude any loss of width due to the geometry of the interface, we seek
 a velocity field for which $\Gam(s)=\Gam(0)=\partial B_1(0)$ for all $s\ge0$.
If this is achieved, the inward unit normal is $\nu_s(y)=-y$ on the sphere.
We also require zero normal strain $\nu_s(y)\cdot[\nabla v(y)\nu_s(y)]=0$ on the sphere. By the normal stretch formula of Theorem~\ref{thm:characteristic-coverage}, this ensures that for exact signed distance initial data a geometric tubular neighborhood of constant width is a characteristic tubular neighborhood for the signed distance solution, even in the absence of feedback. This excludes loss of uniform width unrelated to the perturbation of the initial level set function.
For signed distance initial data, the results of
Section~\ref{sec:characteristic-width-proof} then give
$\widehat y_0(\xi)=\mathcal P_0\xi$ and
$n(s;\xi)=-X(s,0,\widehat y_0(\xi))$.
This suggests rewriting \eqref{eq:x-explicit}, for general initial data, as
\begin{equation}\label{eq:tube-position-decomposition}
\begin{aligned}
 x(s;\xi)={}&[1-w(s;\xi)]X(s,0,\widehat y_0(\xi))
 +w(s;\xi)[n(s;\xi)+X(s,0,\widehat y_0(\xi))].
\end{aligned}
\end{equation}
The second term vanishes identically for signed distance initial data.
Let $\mathbf{e}_1,\mathbf{e}_2,\mathbf{e}_3$ be the coordinate unit vectors in $\R^3$.
We seek a stationary material point at $\mathbf{e}_3$.
For the initial positions on the positive $x_3$-axis used in the construction, set
\[
 \xi^\eta:=(1-\eta)\mathbf{e}_3\mbox{\quad for \,\,\,} 0<\eta<1/4.
\]
We use $\xi$ for a general initial position in $U^0$ and $\xi^\eta$ for
these particular evaluation points of the characteristic variables and
their initial-position derivatives.
We aim to perturb the signed distance initial data without changing the
characteristic curves from these positions, but with a nonzero derivative
$\partial_{\xi_1}[n_0(\cdot)+\widehat y_0(\cdot)](\xi^\eta)$.
In this proof, $\partial_\xi$ denotes differentiation with respect to the
initial-position argument (the third argument of $X$).
For a composite map, brackets indicate the map being differentiated.
For general $\xi\in U^0$, differentiating \eqref{eq:tube-position-decomposition}
with respect to $\xi_1$ gives
\begin{equation}\label{eq:tube-position-derivative}
\begin{aligned}
 \partial_{\xi_1}x(s;\xi)
 =[1-w(s;\xi)]\partial_{\xi_1}[X(s,0,\widehat y_0(\xi))]
 +w(s;\xi)\partial_{\xi_1}[n(s;\xi)+X(s,0,\widehat y_0(\xi))]
 +n(s;\xi)\partial_{\xi_1}w(s;\xi).
\end{aligned}
\end{equation}
We impose reflection symmetry on the velocity field and the initial data
to eliminate the third term and to ensure that, at $\xi^\eta$,
the first two terms remain parallel to $\mathbf{e}_1$ for all $s\ge0$. We choose the initial
perturbation so that the derivatives in the first two terms point in
opposite directions initially, and design a velocity field that compresses
the derivative in the first term while amplifying that in the second term.
By varying the initial position at a fixed large time $t$, we aim to make
the two terms cancel, yielding $\partial_{\xi_1}x(t;\xi^\eta)=0$.

To turn this cancellation into a contradiction to the existence of a $C^2$ solution with nonvanishing spatial gradient, we also need $\partial_{\xi_1}p(t;\xi^\eta)\ne0$. Indeed, if a jointly $C^2$ solution with nonvanishing
spatial gradient exists, then $p(s;\xi)=\nabla\phi(s,x(s;\xi))$ along its
characteristic curves. Whenever the space-time trajectories of the characteristic curves
from an open set of initial positions stay in the solution domain from the
initial slice, differentiation yields
\begin{equation}\label{eq:tube-momentum-derivative-identity}
 \partial_{\xi_1}p(s;\xi)
 =\nabla^2\phi(s,x(s;\xi))\,
 \partial_{\xi_1}x(s;\xi).
\end{equation}
Thus we seek, for $\alpha>0$ and each $t\in J$ as in part~\textup{(ii)}, a parameter $\eta_*(t)\in(0,1/4)$ such that
\[
 \partial_{\xi_1}x(t;\xi^{\eta_*(t)})=0,\qquad
 \partial_{\xi_1}p(t;\xi^{\eta_*(t)})\ne0,
\]
while the distance $h_*(t):=\dist(x(t;\xi^{\eta_*(t)}),\Gam(t))$
satisfies \eqref{eq:perturbed-degeneration-scale} and the asymptotic relation in part~\textup{(ii)}.
To obtain the upper bound on admissible widths in part~\textup{(ii)}, we also need the corresponding space-time trajectories to remain in $[0,t]\times\Gam_\delta(0)$ whenever $h_*(t)<\delta<1/4$. The chain rule then gives a contradiction for any candidate solution whose domain has a nonincreasing admissible width exceeding $h_*(t)$.
\Needspace{4\baselineskip}
\emph{Step 2. Design of the velocity field.}
To realize tangential compression at $\mathbf e_3$, we seek $v(\mathbf e_3)=0$ and $\nabla v(\mathbf e_3)\mathbf e_1=-a\mathbf e_1$, where $a>0$ is arbitrary. Compression in just this tangential direction suffices for the desired cancellation. To preserve zero normal strain everywhere on the sphere, we require the velocity to be tangent to every concentric sphere. At the north pole, a compensating stretch in the $\mathbf e_2$ direction permits a divergence-free field with decoupled variations and no normal strain. Our target is therefore $\nabla v(\mathbf e_3)=a\operatorname{diag}(-1,1,0)$.

To realize this, choose $\chi\in C_c^\infty((0,3);\R)$ with $\chi=1$ on $[1/2,3/2]$ and set
\begin{equation}\label{eq:tube-velocity}
 v_*(x):=\chi(|x|)\begin{pmatrix}-x_1x_3\\x_2x_3\\x_1^2-x_2^2\end{pmatrix},\qquad v(x):=av_*(x).
\end{equation}
Since $\chi$ vanishes near $0$ and $3$, we have $v_*\in C_c^\infty(\Om;\R^3)$. The polynomial vector field in \eqref{eq:tube-velocity} has divergence $-x_3+x_3=0$ and is orthogonal to $x$. The derivative of the radial cutoff is parallel to $x$, so the product rule gives $\nabla\cdot v=0$ and $x\cdot v(x)=0$ throughout $\Om$. Thus $v$ satisfies \emph{(H1)--(H2)}. Along the flow,
\[
 \frac{\mathrm d}{\mathrm ds}|X(s,0,y)|^2=2X(s,0,y)\cdot v(X(s,0,y))=0.
\]
The same identity holds for the backward flow. Hence all concentric spheres, in particular $\Gam(s)=\Gam(0)$, are preserved for all $s\ge0$. Differentiating $x\cdot v(x)=0$ in the direction $x$ gives $x\cdot[\nabla v(x)x]=0$. In particular,
\[
 \nu_s(y)\cdot[\nabla v(y)\nu_s(y)]=0\qquad(y\in\Gam(s)).
\]
This is the zero normal strain required in Step~1.

On $1/2<|x|<3/2$, direct differentiation gives
\[
 \nabla v(x)=a\begin{pmatrix}-x_3&0&-x_1\\0&x_3&x_2\\2x_1&-2x_2&0\end{pmatrix}.
\]
Evaluating at $\mathbf e_3$ gives $v(\mathbf e_3)=0$ and the desired matrix $\nabla v(\mathbf e_3)=a\operatorname{diag}(-1,1,0)$. In particular, $X(s,0,\mathbf e_3)=\mathbf e_3$. Solving the matrix variational equation with initial matrix $I$ gives
\begin{equation}\label{eq:tube-pole-flow}
 \partial_\xi X(s,0,\mathbf e_3)=\operatorname{diag}(e^{-as},e^{as},1).
\end{equation}
Thus a tangential variation in the $\mathbf e_1$ direction is compressed by the factor $e^{-as}$ while the normal variation is unchanged.
\Needspace{4\baselineskip}
\emph{Step 3. Design of the initial perturbation.}
For the initial positions $\xi^\eta$,
we want to keep the characteristic curves unchanged when
perturbing the signed distance initial data.
To this end, we require
\[
 \phi_\alpha^0(\xi^\eta)=d_0(\xi^\eta),\qquad
 \nabla\phi_\alpha^0(\xi^\eta)=\nabla d_0(\xi^\eta).
\]
To make $\partial_{\xi_1}[n_0(\cdot)+\widehat y_0(\cdot)](\xi^\eta)$
point in the $-\mathbf{e}_1$ direction under the reflection symmetry
specified in Step~1, we seek
\[
 \partial_{\xi_1}^2\phi_\alpha^0(\xi^\eta)
 <\partial_{\xi_1}^2d_0(\xi^\eta)
 =-\frac{1}{1-\eta}.
\]
To realize these requirements while preserving the initial zero level set, we use the multiplicative perturbation \eqref{eq:tube-initial}. 
Indeed, we have 
\[
\begin{aligned}
 \phi_\alpha^0(\xi^\eta)&=d_0(\xi^\eta)=\eta,\quad
 \nabla\phi_\alpha^0(\xi^\eta)&=\nabla d_0(\xi^\eta)=-\mathbf{e}_3,\quad
 \partial_{\xi_1}^2\phi_\alpha^0(\xi^\eta)
 &=\partial_{\xi_1}^2d_0(\xi^\eta)-\frac{\alpha\eta}{(1-\eta)^2}.
\end{aligned}
\]
Thus the desired strict inequality holds for $\alpha>0$.

We verify that $\phi_\alpha^0$ satisfies the hypotheses
on the initial data in Theorem~\ref{thm:main} and the asserted gradient bounds. The factor multiplying
$d_0$ lies in $[1-2\alpha,1]$, so the zero set and signs satisfy
\eqref{eq:init}--\eqref{eq:local-sign}, with $\Om^+(0)=B_1(0)$.
For arbitrary $\xi\in U^0$, 
\begin{equation}\label{eq:tube-initial-gradient}
 \nabla\phi_\alpha^0(\xi)
 =-\left[1-\alpha\left(1-\frac{\xi_3}{|\xi|}\right)\right]
 \frac{\xi}{|\xi|}
 +\frac{\alpha d_0(\xi)}{|\xi|}
 \left(\mathbf{e}_3-\frac{\xi_3\xi}{|\xi|^2}\right).
\end{equation}
The two terms are orthogonal. In particular,
$|\nabla\phi_\alpha^0(\xi)|
\ge1-\alpha(1-\xi_3/|\xi|)\ge1-2\alpha$.
For the upper bound, use $|d_0(\xi)|/|\xi|\le1/3$ on $U^0$ and
$1-\xi_3^2/|\xi|^2\le2(1-\xi_3/|\xi|)$.
With $b=\alpha(1-\xi_3/|\xi|)\in[0,1/2]$,
we obtain
\[
 |\nabla\phi_\alpha^0(\xi)|^2
 \le(1-b)^2+2\alpha b/9\le1.
\]
Moreover, the initial shifted position lies in $\Om=B_3(0)$, since
\[
\begin{aligned}
|\widehat y_0(\xi)|
=|\xi-w_0(\xi)n_0(\xi)|
\le|\xi|+|w_0(\xi)|
=|\xi|+\frac{|\phi_\alpha^0(\xi)|}
{|\nabla\phi_\alpha^0(\xi)|}
\le|\xi|+|d_0(\xi)|
<\frac54+\frac14=\frac32.
\end{aligned}
\]

For $f\equiv0$ or $f$ satisfying \eqref{eq:stabilizing} with target $1$,
the interval $[1-2\alpha,1]$ satisfies \eqref{eq:trap-signs}, so
Theorem~\ref{thm:main} applies. The convergence of $\phi_\alpha^0$ to
$d_0$ in $C^j(\overline{U^0};\R)$ for every integer $j\ge0$ follows directly from \eqref{eq:tube-initial}. For $\alpha=0$, Theorem~\ref{thm:geometry-width}\,\textup{(i)} gives the classical solution $d_0$ on $[0,\infty)\times U^0$, since the sphere is stationary. To see that this domain is a characteristic tubular neighborhood for $d_0$, use the vanishing normal strain from Step~2 and the normal stretch formula of Theorem~\ref{thm:characteristic-coverage}: $M_\kappa(s,y)=e^{\kappa s}$ for every $y\in\Gam(0)$. With $g=1/4$ the width formula \eqref{eq:coverage-width} gives $c_\kappa(t,y)=1/4$ for every $t\ge0$. In particular, the conclusion holds when $\kappa=0$. This proves part~\textup{(i)}.

Fix $\alpha>0$ and let $\kappa=-f'(1)$, with $0\le\kappa<2a$.
For the initial positions $\xi^\eta$, we have
$\phi_\alpha^0(\xi^\eta)=d_0(\xi^\eta)=\eta$ and
$\nabla\phi_\alpha^0(\xi^\eta)=\nabla d_0(\xi^\eta)=-\mathbf{e}_3$. Thus the initial values
in \eqref{eq:reduced-initial-data} are
\[
 \widehat y_0(\xi^\eta)=\mathbf{e}_3,\qquad w_0(\xi^\eta)=\eta,\qquad n_0(\xi^\eta)=-\mathbf{e}_3,\qquad q_0(\xi^\eta)=1.
\]
The characteristic curves from these positions are consequently unchanged by the perturbation. 

Let $S=\operatorname{diag}(-1,1,1)$, where $S^{\mathsf T}=S$ and $S^2=I$. By the definition of $v_*$ and
radiality of $\chi$, $v(S\xi)=Sv(\xi)$. By \eqref{eq:tube-initial},
$\phi_\alpha^0(S\xi)=\phi_\alpha^0(\xi)$.
Differentiation gives $\nabla v(S\xi)=S\nabla v(\xi)S$ and 
$\nabla\phi_\alpha^0(S\xi)=S\nabla\phi_\alpha^0(\xi)$. 
These symmetry relations, together with
\eqref{eq:ydot}--\eqref{eq:ndot} and \eqref{eq:wdot}, yield
\begin{align*}
 &x(s;S\xi)=Sx(s;\xi),\quad p(s;S\xi)=Sp(s;\xi),\quad
 n(s;S\xi)=Sn(s;\xi),\quad
 X(s,0,\widehat y_0(S\xi))=SX(s,0,\widehat y_0(\xi)),\\
& q(s;q_0(S\xi))=q(s;q_0(\xi)),\quad
 \Phi(s;S\xi)=\Phi(s;\xi),\quad
 w(s;S\xi)=w(s;\xi).
\end{align*}
Differentiating these identities with respect to $\xi_1$
and evaluating at $\xi^\eta$, we find that the derivatives $\partial_{\xi_1}x(s;\xi^\eta),$
$\partial_{\xi_1}p(s;\xi^\eta),\ \partial_{\xi_1}n(s;\xi^\eta),\ \partial_{\xi_1}[X(s,0,\widehat y_0(\cdot))](\xi^\eta)$ are parallel to $\mathbf{e}_1$ and
\begin{equation}\label{eq:tube-scalar-derivatives}
 \partial_{\xi_1}[q(s;q_0(\cdot))](\xi^\eta)
 =\partial_{\xi_1}\Phi(s;\xi^\eta)
 =\partial_{\xi_1}w(s;\xi^\eta)=0.
\end{equation}
Since $q_0(\xi^\eta)=1$ and $\partial_{\xi_1}q_0(\xi^\eta)=0$,
we also have $\partial_{\xi_1}n_0(\xi^\eta)=\partial_{\xi_1}p(0;\xi^\eta)$.

We now compute
$\partial_{\xi_1}\widehat y_0(\xi^\eta)$ and
$\partial_{\xi_1}[n_0(\cdot)+\widehat y_0(\cdot)](\xi^\eta)$.
Differentiating \eqref{eq:tube-initial-gradient}, using
$\partial_{\xi_1}[\xi/|\xi|](\xi^\eta)=\mathbf{e}_1/(1-\eta)$ and
$\partial_{\xi_1}[\xi_3/|\xi|](\xi^\eta)=\partial_{\xi_1}d_0(\xi^\eta)=0$, gives
\[
 \partial_{\xi_1}n_0(\xi^\eta)=-\frac{1}{1-\eta}\left(1+\frac{\alpha\eta}{1-\eta}\right)\mathbf{e}_1.
\]
Using $\widehat y_0(\xi)=\xi-w_0(\xi)n_0(\xi)$, we obtain
\begin{equation}\label{eq:tube-initial-variations}
\begin{aligned}
 \partial_{\xi_1}\widehat y_0(\xi^\eta)
 =\frac{1}{1-\eta}\left(1+\frac{\alpha\eta^2}{1-\eta}\right)\mathbf{e}_1,\quad
 \partial_{\xi_1}[n_0(\cdot)+\widehat y_0(\cdot)](\xi^\eta)=-\frac{\alpha\eta}{1-\eta}\mathbf{e}_1.
\end{aligned}
\end{equation}
For $\alpha>0$, although $n_0(\xi^\eta)+\widehat y_0(\xi^\eta)=0$, we have
$\partial_{\xi_1}[n_0(\cdot)+\widehat y_0(\cdot)](\xi^\eta)\ne0$.
Moreover, the two derivatives in
\eqref{eq:tube-initial-variations} point in the directions
$\mathbf{e}_1$ and $-\mathbf{e}_1$, respectively, as desired.

\Needspace{4\baselineskip}
\emph{Step 4. Evolution of the initial-position derivatives.} 
For the initial positions $\xi^\eta$,
the ODEs \eqref{eq:ydot}--\eqref{eq:ndot} give 
$ \widehat y(s;\xi^\eta)=\mathbf{e}_3$, $ q(s;q_0(\xi^\eta))=1$, $n(s;\xi^\eta)=-\mathbf{e}_3$. 
Hence \eqref{eq:wdot} becomes 
 $\frac{\mathrm{d}}{\mathrm{d}s}w(s;\xi^\eta)
 =\kappa w(s;\xi^\eta)$.  
Consequently, we obtain
\begin{equation}\label{eq:tube-axis}
\begin{gathered}
 X(s,0,\widehat y_0(\xi^\eta))=\mathbf{e}_3,\qquad p(s;\xi^\eta)=n(s;\xi^\eta)=-\mathbf{e}_3,\qquad q(s;q_0(\xi^\eta))=1,\\
 \Phi(s;\xi^\eta)=w(s;\xi^\eta)=\eta e^{\kappa s},\qquad x(s;\xi^\eta)=(1-w(s;\xi^\eta))\mathbf{e}_3.
\end{gathered}
\end{equation}
Figure~\ref{fig:bms-degeneration-mechanism} illustrates this configuration.

\begin{figure}[!ht]
\centering
\begin{tikzpicture}[every node/.append style={text=black},>=Latex,font=\small,x=1.10cm,y=1.10cm]
\coordinate (Eone) at (-1.8,-0.720967);
\coordinate (Etwo) at (2.4,0);
\coordinate (Ethree) at (0,2.4);
\coordinate (South) at (0,-2.4);
\coordinate (EoneEdge) at (-2.227931,-0.892370);
\coordinate (EoneOut) at ($(0,0)!1.34!(EoneEdge)$);
\coordinate (EtwoOut) at (3.25,0);
\coordinate (EthreeOut) at (0,3.15);
\fill[blue!3] (0,0) circle (2.4);
\draw[black,very thick] (0,0) circle (2.4);
\draw[black!30,dashed] (-2.4,0) arc[start angle=180,end angle=0,x radius=2.4,y radius=1.09];
\draw[black!36] (-2.4,0) arc[start angle=180,end angle=360,x radius=2.4,y radius=1.09];
\draw[black!22] (0,2.4) arc[start angle=90,end angle=270,x radius=1.887164,y radius=2.4];
\draw[black!22,dashed] (0,2.4) arc[start angle=90,end angle=-90,x radius=1.887164,y radius=2.4];
\draw[black!65,thin] ($(0,0)-(EoneOut)$)--($(0,0)-(EoneEdge)$);
\draw[black!65,thin,dashed] ($(0,0)-(EoneEdge)$)--(EoneEdge);
\draw[black!80,thin,->] (EoneEdge)--(EoneOut);
\draw[black!65,thin] ($(0,0)-(EtwoOut)$)--($(0,0)-(Etwo)$);
\draw[black!65,thin,dashed] ($(0,0)-(Etwo)$)--(Etwo);
\draw[black!80,thin,->] (Etwo)--(EtwoOut);
\draw[black!65,thin] (0,-2.95)--(South);
\draw[black!65,thin,dashed] (South)--(Ethree);
\draw[black!80,thin,->] (Ethree)--(EthreeOut);
\fill[black] (Eone) circle (1.6pt) node[above left,inner sep=2pt] {$\mathbf e_1$};
\fill[black] (Etwo) circle (1.6pt) node[above right,inner sep=2pt] {$\mathbf e_2$};
\fill[black] (Ethree) circle (2pt) node[above left,inner sep=2pt] {$\mathbf e_3$};
\fill[black] (South) circle (1.5pt) node[below right,inner sep=2pt] {$-\mathbf e_3$};
\fill[black] (0,0) circle (1.2pt) node[above right] {$0$};
\node[align=center,fill=blue!3,inner sep=2pt] at (.35,-1.42) {$\Gam(s)=\partial B_1(0)$};
\draw[blue!65!black,very thick,-{Latex[length=2mm]}] (0,2.36)--(0,1.88) node[midway,right] {$wn$};
\fill[blue!65!black] (0,1.88) circle (2pt) node[below right] {$x(s;\xi^\eta)$};
\end{tikzpicture}
\caption{The stationary spherical interface and the characteristic
position $x(s;\xi^\eta)=(1-w(s;\xi^\eta))\mathbf e_3$
for $0<w(s;\xi^\eta)<1/4$.
At the north pole, the tangential $\mathbf e_1$ direction
is compressed and the $\mathbf e_2$ direction is stretched.
The normal strain vanishes on the entire sphere.}
\label{fig:bms-degeneration-mechanism}
\end{figure}
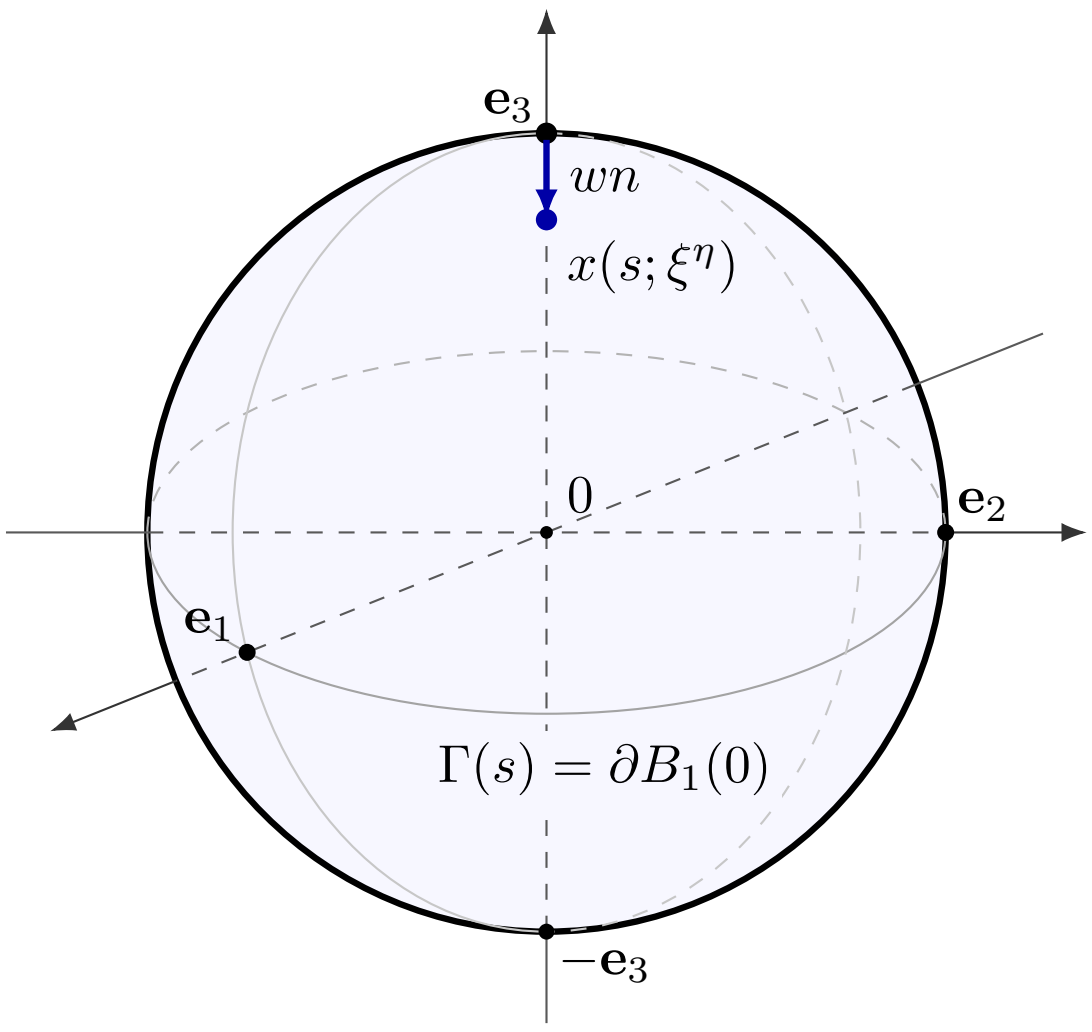

By \eqref{eq:tube-scalar-derivatives},
$\partial_{\xi_1}w(s;\xi^\eta)=0$.
Thus the last term in \eqref{eq:tube-position-derivative} vanishes at $\xi^\eta$. We compute the first two terms on the right-hand side of \eqref{eq:tube-position-derivative} at $\xi^\eta$ separately.
For the derivative in the first term, the chain rule,
\eqref{eq:tube-pole-flow} and
\eqref{eq:tube-initial-variations} give
\begin{equation}\label{eq:tube-shifted-variation}
\begin{aligned}
 \partial_{\xi_1}[X(s,0,\widehat y_0(\cdot))](\xi^\eta)
 &=\partial_\xi X(s,0,\mathbf{e}_3)\partial_{\xi_1}\widehat y_0(\xi^\eta)
 =\frac{e^{-as}}{1-\eta}\left(1+\frac{\alpha\eta^2}{1-\eta}\right)\mathbf{e}_1.
\end{aligned}
\end{equation}
For the derivative in the second term of
\eqref{eq:tube-position-derivative}, we use
\eqref{eq:normal-direction-reference}, which in our setting gives
\[
 n(s;y)=\nu_s(X(s,0,y))=-X(s,0,y)\mbox{\quad for all \,\,\, } y\in\Gam(0).
\]
Set $\zeta:=\partial_{\xi_1}\widehat y_0(\xi^\eta)$.
By \eqref{eq:tube-initial-variations},
$\zeta\in T_{\mathbf{e}_3}\Gam(0)$.
Differentiating the above identity along the sphere at
$\mathbf{e}_3$ in the direction $\zeta$, we obtain 
 $\partial_\xi n(s;\mathbf{e}_3)\zeta
 =-\partial_\xi X(s,0,\mathbf{e}_3)\zeta$. 
Consequently, since $\widehat y_0(\xi^\eta)=\mathbf{e}_3$,
\[
\begin{aligned}
 \partial_{\xi_1}
 [n(s;\cdot)+X(s,0,\widehat y_0(\cdot))](\xi^\eta)
 =\partial_{\xi_1}n(s;\xi^\eta)
 +\partial_\xi X(s,0,\mathbf{e}_3)\zeta
 =\partial_{\xi_1}n(s;\xi^\eta)
 -\partial_\xi n(s;\mathbf{e}_3)\zeta.
\end{aligned}
\]
We derive an ODE for this derivative using \eqref{eq:ndot}. 
At the two initial positions $\xi^\eta$ and $\mathbf{e}_3$,
we have $n(s;\xi^\eta)=n(s;\mathbf{e}_3)=-\mathbf{e}_3$ and 
 $\widehat y(s;\xi^\eta)=\widehat y(s;\mathbf{e}_3)
 =\mathbf{e}_3$, while differentiating $|n(s;\xi)|^2=1$ on $U^0$ gives  $n(s;\xi)^\T\partial_\xi n(s;\xi)=0$.  
Hence
\begin{align}\label{quitte}
 \mathbf{e}_3\cdot\partial_{\xi_1}n(s;\xi^\eta)=0,
 \qquad
 \mathbf{e}_3\cdot[\partial_\xi n(s;\mathbf{e}_3)\zeta]=0.
\end{align}
Differentiating \eqref{eq:ndot} at the two initial positions and subtracting the resulting equalities, we obtain
\[
\begin{aligned}
 &\frac{\mathrm{d}}{\mathrm{d}s}\partial_{\xi_1}[n(s;\cdot)+X(s,0,\widehat y_0(\cdot))](\xi^\eta)
 =-[\nabla v(\mathbf e_3)]^\T
 [\partial_{\xi_1}n(s;\xi^\eta)-\partial_\xi n(s;\mathbf e_3)\zeta]\\
 &\quad +(I-\mathbf e_3\otimes\mathbf e_3)\nabla^2 v_3(\mathbf e_3)
 [\partial_{\xi_1}\widehat y(s;\xi^\eta)-\partial_\xi\widehat y(s;\mathbf e_3)\zeta].
\end{aligned}
\]
Here the terms from differentiating the projector $I-n\otimes n$ vanish because $[\nabla v(\mathbf e_3)]^\T n=0$ at both base points. Also, $[\nabla v(\mathbf e_3)]^\T$ maps the tangent space into itself, by Step~2 and \eqref{quitte}. Both $\partial_{\xi_1}n(s;\xi^\eta)$ and $\partial_\xi n(s;\mathbf e_3)\zeta$ are parallel to $\mathbf e_1$, the former by reflection symmetry and the latter by the interface identity and \eqref{eq:tube-pole-flow}. Thus the first term equals $a\partial_{\xi_1}[n(s;\cdot)+X(s,0,\widehat y_0(\cdot))](\xi^\eta)$.

Differentiating $\widehat y_0(y)=y$ on $\Gam(0)$ along the sphere at $\mathbf e_3$ in the direction $\zeta$ gives $\partial_\xi\widehat y_0(\mathbf e_3)\zeta=\zeta$. Hence
\[
 \partial_{\xi_1}\widehat y(s;\xi^\eta)
 =\partial_\xi X(s,0,\widehat y_0(\xi^\eta))\partial_{\xi_1}\widehat y_0(\xi^\eta)
 =\partial_\xi X(s,0,\mathbf e_3)\zeta
 =\partial_\xi X(s,0,\widehat y_0(\mathbf e_3))\partial_\xi\widehat y_0(\mathbf e_3)\zeta
 =\partial_\xi\widehat y(s;\mathbf e_3)\zeta.
\]
Consequently, the second term vanishes, and we obtain the ODE
\[
 \frac{\mathrm{d}}{\mathrm{d}s}\partial_{\xi_1}[n(s;\cdot)+X(s,0,\widehat y_0(\cdot))](\xi^\eta)
 =a\partial_{\xi_1}[n(s;\cdot)+X(s,0,\widehat y_0(\cdot))](\xi^\eta).
\]
Solving this ODE with the second initial value in
\eqref{eq:tube-initial-variations}, we obtain
\begin{equation}\label{eq:tube-direction-variation}
 \partial_{\xi_1}
 [n(s;\cdot)+X(s,0,\widehat y_0(\cdot))](\xi^\eta)
 =-\frac{\alpha\eta}{1-\eta}e^{as}\mathbf{e}_1.
\end{equation}

\emph{Step 5. Degeneration of the characteristic position map.}
Substituting \eqref{eq:tube-shifted-variation} and
\eqref{eq:tube-direction-variation} into
\eqref{eq:tube-position-derivative} at $\xi^\eta$,
and using \eqref{eq:tube-scalar-derivatives} and
$\eta=w(s;\xi^\eta)e^{-\kappa s}$ from
\eqref{eq:tube-axis}, we obtain
\begin{equation}\label{eq:tube-tangential}
\begin{aligned}
 &(1-\eta)e^{as}\partial_{\xi_1}x(s;\xi^\eta)
 =\left[\left(1+\frac{\alpha\eta^2}{1-\eta}\right)
 (1-w(s;\xi^\eta))
 -\alpha w(s;\xi^\eta)^2e^{(2a-\kappa)s}\right]
 \mathbf{e}_1.
\end{aligned}
\end{equation}
We seek degeneration at a position $x(t;\xi^\eta)=(1-h)\mathbf{e}_3$.
By \eqref{eq:tube-axis}, this means $w(t;\xi^\eta)=h$.
To apply the intermediate value theorem, we will vary $h$
in an interval $[0,\bar h(t)]$. We choose $\bar h(t)$ so that
the contribution
$-\alpha w(t;\xi^\eta)^2e^{(2a-\kappa)t}
=-\alpha h^2e^{(2a-\kappa)t}$ in
\eqref{eq:tube-tangential} at $s=t$ equals $-1$
at $h=\bar h(t)$, namely,
\[
 \bar h(t):=\alpha^{-1/2}e^{-(a-\kappa/2)t}.
\]
Under our assumption $\kappa<2a$ on the feedback strength,
$\bar h(t)\to0$ as $t\to\infty$.
We now fix $t\in J$, so that $\bar h(t)<1/4$, and let
\[
 h\in[0,\bar h(t)],\qquad
 \eta(h):=he^{-\kappa t}.
\]
By \eqref{eq:tube-axis}, for $h\in(0,\bar h(t)]$,
this choice gives
$x(t;\xi^{\eta(h)})=(1-h)\mathbf{e}_3$ and
$w(t;\xi^{\eta(h)})=h$.
Then \eqref{eq:tube-tangential} yields
\[
\begin{aligned}
 &(1-\eta(h))e^{at}
 \partial_{\xi_1}x(t;\xi^{\eta(h)})
 =\left[
 \left(1+\frac{\alpha\eta(h)^2}{1-\eta(h)}\right)(1-h)
 -\alpha h^2e^{(2a-\kappa)t}
 \right]\mathbf{e}_1
 =:F_t(h)\mathbf{e}_1.
\end{aligned}
\]
The function $F_t$ is continuous on $[0,\bar h(t)]$.
Since $\eta(0)=0$, we have $F_t(0)=1>0$. 
On the other hand, since $0<\eta(h)\le h<1/4$ for
$h\in(0,\bar h(t)]$, we have
\[
 \left(1+\frac{\alpha\eta(h)^2}{1-\eta(h)}\right)(1-h)
 \le1-\eta(h)+\alpha\eta(h)^2<1.
\]
Combining this with $\alpha\bar h(t)^2e^{(2a-\kappa)t}=1$, 
we obtain $F_t(\bar h(t))<0$.
Hence, by the intermediate value theorem, there exists
$ h_*(t)\in (0,\bar h(t))$  
such that $F_t(h_*(t))=0$.
Setting $\eta_*(t):=\eta(h_*(t))
=h_*(t)e^{-\kappa t}$, we obtain
\[
 \partial_{\xi_1}x(t;\xi^{\eta_*(t)})=0,\qquad
 \dist(x(t;\xi^{\eta_*(t)}),\Gam(t))
 =w(t;\xi^{\eta_*(t)})=h_*(t),
\]
where the distance identity follows from \eqref{eq:tube-axis}.
Since $0<\eta_*(t)\le h_*(t)<\bar h(t)\to0$ as $t\to\infty$,
$F_t(h_*(t))=0$ and the definition of $\bar h(t)$ yield
$$
 \left(\frac{h_*(t)}{\bar h(t)}\right)^2
 =\left(1+\frac{\alpha\eta_*(t)^2}{1-\eta_*(t)}\right)
 (1-h_*(t))\to1\quad\mbox{ as $t\to\infty$}. 
$$
This proves the asymptotic relation in part~\textup{(ii)}:
\[
 \dist(x(t;\xi^{\eta_*(t)}),\Gam(t))
 =h_*(t)\sim\bar h(t)
 =\alpha^{-1/2}e^{-(a-\kappa/2)t}
 \qquad\text{as }t\to\infty.
\]

We now show that
$\partial_{\xi_1}p(t;\xi^{\eta_*(t)})\ne0$.
By the construction of $h_*(t)$,
\eqref{eq:tube-scalar-derivatives} and
\eqref{eq:tube-axis}, we have
\[
\begin{aligned}
 \partial_{\xi_1}x(t;\xi^{\eta_*(t)})=0,\quad 
 \partial_{\xi_1}w(t;\xi^{\eta_*(t)})=0,\quad 
 w(t;\xi^{\eta_*(t)})=h_*(t),\quad 
 \partial_{\xi_1}n(t;\xi^{\eta_*(t)})
 =\partial_{\xi_1}p(t;\xi^{\eta_*(t)}).
\end{aligned}
\]
Hence, differentiating \eqref{eq:x-explicit}, we obtain
\[
\begin{aligned} 
 0=\partial_{\xi_1}x(t;\xi^{\eta_*(t)})
 =\partial_{\xi_1}[X(t,0,\widehat y_0(\cdot))]
 (\xi^{\eta_*(t)})
 +h_*(t)\partial_{\xi_1}p(t;\xi^{\eta_*(t)}).
\end{aligned} 
\]
Consequently, by \eqref{eq:tube-shifted-variation},
\[
\begin{aligned}
 \partial_{\xi_1}p(t;\xi^{\eta_*(t)})
 =-\frac{1}{h_*(t)}
 \partial_{\xi_1}[X(t,0,\widehat y_0(\cdot))]
 (\xi^{\eta_*(t)})
 \ne0.
\end{aligned}
\]
Note that, by \eqref{eq:tube-axis}, the degeneration just established
occurs along a characteristic curve satisfying
$|p(s;\xi^{\eta_*(t)})|=1$ for all $s\in[0,t]$.

\Needspace{4\baselineskip}
\emph{Step 6. Nonexistence and upper bounds for admissible widths.}
Fix any $t\in J$ and let
$h_*(t)<\delta<1/4$.
By \eqref{eq:tube-axis},
\[
\begin{aligned}
 0<d_0(x(s;\xi^{\eta_*(t)}))
 &=w(s;\xi^{\eta_*(t)})=h_*(t)e^{-\kappa(t-s)}
 \le h_*(t)<\delta
 \qquad\text{for all }s\in[0,t].
\end{aligned}
\]
Continuous dependence on initial positions, uniformly on $[0,t]$,
ensures that the space-time trajectories from an open neighborhood of
$\xi^{\eta_*(t)}$ in $U^0$ also remain in $[0,t]\times\Gam_\delta(0)$.
Suppose that a jointly $C^2$ solution $\phi$ of \eqref{eq:GSVE} with
nonvanishing spatial gradient exists on $[0,t]\times\Gam_\delta(0)$
with the prescribed initial data.
The characteristic curves associated with any such solution satisfy
\eqref{eq:char-general} with Hamiltonian \eqref{eq:Hamiltonian}, as follows
by differentiating the PDE. By uniqueness for the characteristic ODE system
and continuation inside the solution domain,
\eqref{eq:tube-momentum-derivative-identity} holds
for all initial positions in this open neighborhood
and all $s\in[0,t]$.
Since $\partial_{\xi_1}x(t;\xi^{\eta_*(t)})=0$,
we obtain $\partial_{\xi_1}p(t;\xi^{\eta_*(t)})=0$, 
contrary to $\partial_{\xi_1}p(t;\xi^{\eta_*(t)})\ne0$ in Step~5.
This contradiction proves the finite-time obstruction on $[0,t]\times\Gam_\delta(0)$ whenever $h_*(t)<\delta<1/4$. We have not assumed that every point of this cylinder can be reached from its initial slice by a characteristic curve staying in the cylinder.

Now let $\eps$ be any admissible width of the domain $\Theta$ of a solution $(\Theta,\phi)$ for the perturbed initial data. If $\eps(t)>h_*(t)$ at some $t\in J$, we can choose
\[
 h_*(t)<\delta<\min\{\eps(t),1/4\}.
\]
Since $\eps$ is nonincreasing and the interface is stationary, $[0,t]\times\Gam_\delta(0)$ is contained in $\Theta$, contrary to the finite-time obstruction just proved. Hence $\eps(t)\le h_*(t)$ for every $t\in J$, which, together with \eqref{eq:perturbed-degeneration-scale}, gives \eqref{eq:perturbed-width-bound}. Since $h_*(t)\to0$ as $t\to\infty$, no positive constant can be an admissible width. This completes part~\textup{(ii)}.
\end{proof}

\FloatBarrier
\Needspace{9\baselineskip}
\subsection{Construction of a characteristic tubular neighborhood of uniform width}\label{sec:uniform-width-proof}

\begin{proof}[Proof of Theorem~\ref{thm:uniform-width}]
\textbf{Strategy.}
We use the method of characteristics to construct a solution $(\Theta,\phi)$ for which $\Gam_\delta(t)\subset\Theta_t$ for every $t\ge0$,
with a time-independent $\delta>0$.
To this end, we first show that, for some time-independent
$\rho>0$ and each $t\ge0$, there is an open set $U_t\subset U^0$
such that the characteristic position map
$x(t;\cdot):U_t\to\Gam_{\rho/2}(t)$ is a $C^1$ diffeomorphism.
We then construct $\Theta$ so that, for each $(t,x)\in\Theta$,
the corresponding initial position $\xi$ satisfies
\[
 x(t;\xi)=x,\qquad
 (s,x(s;\xi))\in\Theta\quad\text{for all }0\le s\le t.
\]

We start from the position representation in \eqref{eq:x-explicit},
\[
 x(t;\xi)=X(t,0,\widehat y_0(\xi))+w(t;\xi)n(t;\xi).
\]
We decompose $x(t;\xi)=P_t(\xi)+Q_t(\xi)$
into a principal part $P_t$ based on geometric normal
coordinates and an error term $Q_t$. 
For $\xi$ sufficiently close to $\Gam(0)$, define
\begin{equation}\label{eq:principal-part}
 P_t(\xi):=X(t,0,\mathcal P_0\xi)
 +w(t;\xi)n(t;\mathcal P_0\xi),
 \qquad Q_t(\xi):=x(t;\xi)-P_t(\xi).
\end{equation}
Thus
\begin{equation}\label{eq:Edecomp}
 Q_t(\xi)=X(t,0,\widehat y_0(\xi))
 -X(t,0,\mathcal P_0\xi)
 +w(t;\xi)[n(t;\xi)-n(t;\mathcal P_0\xi)].
\end{equation}
In general, the shifted position
$\widehat y(t;\xi)=X(t,0,\widehat y_0(\xi))$
need not lie on $\Gam(t)$. Moreover, the unit momentum direction
$n(t;\xi)$ need not coincide with the interface normal
$n(t;\mathcal P_0\xi)$. In $P_t(\xi)$, we replace the shifted position
by the interface point $X(t,0,\mathcal P_0\xi)$ and the unit momentum direction
by the normal at that point, while keeping the signed scalar offset
$w(t;\xi)$ unchanged.
Given $x$, we seek $\xi$ such that $x(t;\xi)=x$.
We first construct the inverse of $P_t$.
Then, writing $z=P_t(\xi)$, we solve the fixed-point equation
\begin{equation}\label{eq:principal-fixed-point}
 z=x-Q_t(P_t^{-1}(z)).
\end{equation}
The desired initial position is then given by
$\xi=P_t^{-1}(z)$.
The difference between $x(t;\xi)$ and $P_t(\xi)$
is illustrated in Figure~\ref{fig:bms-recovery-mechanism}(b).

The key idea is to exploit the amplification of $w$ by the feedback term in
\eqref{eq:wdot}. For initial positions sufficiently close to $\Gam(0)$, we will establish, with $c>0$ independent of $t$, $\kappa\ge8L$, and $\rho$,
\[
 |w(t;\xi)|\ge c|d_0(\xi)|e^{(\kappa-L)t}.
\]
This amplification enables us to realize a time-independent range of terminal
offsets $w(t;\xi)$ by selecting initial positions $\xi$ exponentially close to
the initial interface as $t$ increases
(see Figure~\ref{fig:bms-recovery-mechanism}(a)).

By \eqref{eq:uniform-geometry}, choose a time-independent $\rho>0$ such that
\[
 2\rho<\tfrac12\inf_{t\ge0}r_{\mathrm{geom}}(t),\qquad \rho<1/4.
\]
We use the geometric tubular neighborhood in \eqref{eq:geometric-tube}
with $g(t)=2\rho$. The constant admissible width $\delta$ of $\Theta$ will be chosen in Step~6. 
For each $t\ge0$, we aim to construct $P_t^{-1}$
on $\Gam_{2\rho}(t)$.
To solve $P_t(\xi)=z$ for given $z\in\Gam_{2\rho}(t)$,
we write the unknown initial position in normal coordinates
as $\xi=y+r\nu_0(y)$, where $y=\mathcal P_0\xi$
and $r=d_0(\xi)$.
Since $y\in\Gam(0)$, we have
$n(t;y)=\nu_t(X(t,0,y))$ by
\eqref{eq:normal-direction-reference}.
Hence the equation $P_t(\xi)=z$ reduces to
\[
 X(t,0,y)
 +w(t;y+r\nu_0(y))\nu_t(X(t,0,y))=z.
\]
By the uniqueness of geometric normal coordinates,
provided that $|w(t;y+r\nu_0(y))|<2\rho$,
this equation is equivalent to
\begin{equation}\label{eq:currentparam}
 y=X(0,t,\mathcal P_t z),\qquad
 w(t;y+r\nu_0(y))=d_t(z).
\end{equation}
The first equality determines $y$, and it remains to solve the second equality for the scalar unknown $r$. In Step~3 we show that this scalar equation has a unique solution in a suitable interval. Once $r$ is determined, the amplification estimate gives
\[
 |r|\le c^{-1}|d_t(z)|e^{-(\kappa-L)t}
 <2c^{-1}\rho e^{-(\kappa-L)t}.
\]
\indent For $\xi=P_t^{-1}(z)$, we will use the exponential
smallness of $|r|$, together with
\eqref{eq:initial-geometric-discrepancies}, to compensate
for the growth factors in the estimates of the two
differences in \eqref{eq:Edecomp}.
By also estimating the derivatives of
$y=X(0,t,\mathcal P_t z)$ and
$r=d_0(P_t^{-1}(z))$ with respect to $z$,
we will establish
\[
 |Q_t(P_t^{-1}(z))|\le C|d_t(z)|^2<4C\rho^2,\qquad
 \|\partial_z[Q_t(P_t^{-1}(z))]\|_{\mathrm{op}}\le C\rho
\]
for all $z\in\Gam_{2\rho}(t)$ and $t\ge0$. 
For sufficiently small $\rho$,
these estimates will allow us to solve \eqref{eq:principal-fixed-point}
by contraction for every $x\in\Gam_{\rho/2}(t)$ and to establish
nonsingularity of the characteristic position Jacobian. Steps~1--5 carry out the inversion of the space--time map as in Section~\ref{sec:injectivity-reconstruction} on the set
\[
 \{(t,x):t\ge0,\ x\in\Gam_{\rho/2}(t)\}.
\]
However, the invertibility of the space--time map does not ensure that the characteristic curves remain in this set when traced backward to the initial slice. We still need to construct a domain of dependence of uniform width within this set.

To this end, we will also establish the estimate
\[
 |w(s;\xi)|\le K e^{-(\kappa-L)(t-s)}|w(t;\xi)|\qquad(0\le s\le t),
\]
with $K\ge1$ independent of time. Thus a sufficiently small terminal offset guarantees small offsets throughout the past, even if $|w|$ is not monotone. Together with the bound on $Q_s\circ P_s^{-1}$ at earlier times $s$, this permits us to retain entire characteristic curves from the initial slice for all points in a smaller constant-width neighborhood. In Step~6, we form the set $\mathcal U_*$ of pairs $(t,\xi)$ such that $\xi\in U_s$ for every $0\le s\le t$. We construct $\Theta$ as the image of $\mathcal U_*$ under the space--time map $\Psi(t,\xi)=(t,x(t;\xi))$ and reconstruct the solution on $\Theta$.
\par

\begin{figure}[!ht]
\centering
\begin{tikzpicture}[every node/.append style={text=black},>=Latex,font=\small]
\begin{scope}[x=2.35cm,y=.96cm,shift={(0,0)}]
\fill[blue!3] (-1,0) rectangle (1,3);
\draw[black!55,dashed] (-1,0)--(-1,3) (1,0)--(1,3);
\fill[blue!6] ({-exp(-.7*3)},0)--plot[domain=0:3,samples=45,variable=\s] ({-exp(.7*(\s-3))},\s)--plot[domain=3:0,samples=45,variable=\s] ({exp(.7*(\s-3))},\s)--cycle;
\draw[blue!65!black,thick] plot[domain=0:3,samples=45,variable=\s] ({-exp(.7*(\s-3))},\s);
\draw[blue!65!black,thick] plot[domain=0:3,samples=45,variable=\s] ({exp(.7*(\s-3))},\s);
\draw[black!55,thick,dashed] plot[domain=0:1.45,samples=40,variable=\s] ({-exp(.7*(\s-1.45))},\s);
\draw[black!55,thick,dashed] plot[domain=0:1.45,samples=40,variable=\s] ({exp(.7*(\s-1.45))},\s);
\draw[black,thick] (-1,3)--(1,3) (-1,1.45)--(1,1.45);
\draw[black,thick] (0,0)--(0,3);
\draw[<->,blue!65!black] ({-exp(-2.1)},-.29)--({exp(-2.1)},-.29);
\draw[<->,black!55,dashed] ({-exp(-1.015)},-.59)--({exp(-1.015)},-.59);
\draw[->] (-1.23,0)--(-1.23,3.15) node[above] {$s$};
\draw[->] (-1.23,0)--(1.18,0) node[right] {$d_s$};
\node[left] at (-1.23,3) {$t_2$};\node[left] at (-1.23,1.45) {$t_1$};
\node[above] at (0,3) {$\Gam_{2\rho}(t_2)$};
\node[below] at (-1,0) {$-2\rho$};\node[below] at (1,0) {$2\rho$};
\node at (0,3.8) {(a)};
\end{scope}
\begin{scope}[shift={(6.25cm,-.2cm)},x=1cm,y=1cm]
\fill[blue!4] plot[domain=0:5.0,samples=80,variable=\u] ({\u},{.16*(\u-2.8)^2})--(5.0,-.5)--(0,-.5)--cycle;
\draw[black,line width=1.3pt] plot[domain=0:5.0,samples=80,variable=\u] ({\u},{.16*(\u-2.8)^2});
\coordinate (A) at (2.15,.0676);
\coordinate (B) at (3.12,.55);
\coordinate (Z) at ($(A)+(.42016,2.02)$);
\coordinate (G) at ($(B)+(.76,{sqrt(.42016^2+2.02^2-.76^2)})$);
\begin{scope}[every node/.append style={inner sep=1.5pt},leader/.style={black!60,line width=.3pt}]
\node[anchor=east] (LA) at (1.9,-.32) {$X(t,0,\mathcal P_0\xi)$};
\node[anchor=west] (LB) at (4.45,1.86) {$X(t,0,\widehat y_0(\xi))$};
\node[anchor=east] (LZ) at (2.05,2.72) {$P_t(\xi)$};
\node[anchor=west] (LG) at (4.28,2.95) {$x(t;\xi)$};
\node[anchor=east] (LN) at (1.9,1.77) {$w(t;\xi)\nu_t\bigl(X(t,0,\mathcal P_0\xi)\bigr)$};
\node[anchor=west] (LM) at (4.25,2.42) {$w(t;\xi)n(t;\xi)$};
\node[anchor=south] (LQ) at (3.3,2.79) {$Q_t(\xi)$};
\draw[leader] (LA.east)--(A);
\draw[leader] (LB.west)--(4.16,1.86)--(B);
\draw[leader] (LZ.east)--(Z);
\draw[leader] (LG.west)--(G);
\draw[leader] (LN.east)--($(A)!.76!(Z)$);
\draw[leader] (LM.west)--($(B)!.75!(G)$);
\draw[leader] (LQ.south)--($(Z)!.5!(G)$);
\end{scope}
\draw[->,thick,black] (A)--(Z);
\draw[->,thick,blue!65!black] (B)--(G);
\draw[->,orange!65!black,thick] (Z)--(G);
\foreach \p in {A,B,Z,G}{\fill[black] (\p) circle(1.6pt);}
\node[below left] at (.98,.51) {$\Gam(t)$};
\node at (3.2,3.848) {(b)};
\end{scope}
\end{tikzpicture}
\par\medskip
\begin{tikzpicture}[every node/.append style={text=black},x=3.7cm,y=1cm,>=Latex,font=\small]
\fill[gray!7] (-1,0) rectangle (1,3.2);
\fill[blue!9] (-1,0) .. controls (-.98,.8) and (-.64,.75) .. (-.71,1.55) .. controls (-.77,2.2) and (-.55,2.7) .. (-.72,3.2) -- (.74,3.2) .. controls (.72,2.65) and (.92,2.3) .. (.63,1.55) .. controls (.43,.84) and (.95,.7) .. (1,0)--cycle;
\draw[black!55,dashed] (-1,0)--(-1,3.2) (1,0)--(1,3.2);
\draw[blue!65!black,thick] (-1,0) .. controls (-.98,.8) and (-.64,.75) .. (-.71,1.55) .. controls (-.77,2.2) and (-.55,2.7) .. (-.72,3.2);
\draw[blue!65!black,thick] (1,0) .. controls (.95,.7) and (.43,.84) .. (.63,1.55) .. controls (.92,2.3) and (.72,2.65) .. (.74,3.2);
\fill[blue!10] (-.24,0) rectangle (.24,3.2);
\draw[blue!65!black,densely dashed] (-.24,0)--(-.24,3.2) (.24,0)--(.24,3.2);
\draw[black,very thick] (0,0)--(0,3.2) node[above] {$\Gam(s)$};
\draw[blue!65!black,very thick,->] (.18,2.95) .. controls (.32,2.45) and (.45,2.1) .. (.38,1.45) .. controls (.32,.65) and (.21,.4) .. (.16,0);
\fill[blue!65!black] (.18,2.95) circle(1.8pt) node[above right] {$x(t;\xi)$};
\fill[blue!65!black] (.16,0) circle(1.8pt) node[below left] {$\xi$};
\draw[orange!65!black,thick,->] (.9,2.95) .. controls (.94,2.6) and (.98,2.3) .. (1,2.08);
\draw[orange!65!black,fill=white] (1,2.08) circle(1.6pt);
\node[anchor=west] at (1.04,2.08) {$\pa\Theta_{\rm aux}$};
\draw[->] (-1.2,0)--(-1.2,3.25) node[above] {$s$};
\draw[->] (-1.2,0)--(1.16,0) node[right] {$d_s$};
\node[below] at (-1,0) {$-\rho/2$};\node[below] at (1,0) {$\rho/2$};
\node[below] at (-.24,0) {$-\delta$};\node[below] at (.24,0) {$\delta$};
\node[above] at (.75,3.2) {$\Theta$};\node[above] at (-.93,3.2) {$\Theta_{\rm aux}$};
\node at (0,3.85) {(c)};
\end{tikzpicture}
\caption{(a) The bound \eqref{eq:initial-distance-decay} allows a fixed terminal normal width $2\rho$ at two times $t_1<t_2$ by selecting initial positions exponentially closer to the initial interface. (b) Comparison of $P_t(\xi)$ and $x(t;\xi)$ with the common signed scalar offset $w(t;\xi)$. (c) The retained domain $\Theta=\Psi(\mathcal U_*)$ contains a geometric tubular neighborhood of constant width $\delta$ (inner shading), while remaining within the auxiliary geometric tubular neighborhood of width $\rho/2$. The blue backward characteristic curve stays in $\Theta$ until it reaches the initial slice, whereas the orange curve reaches the lateral boundary of $\Theta_{\rm aux}$ before reaching the initial slice.}
\label{fig:bms-recovery-mechanism}\end{figure}
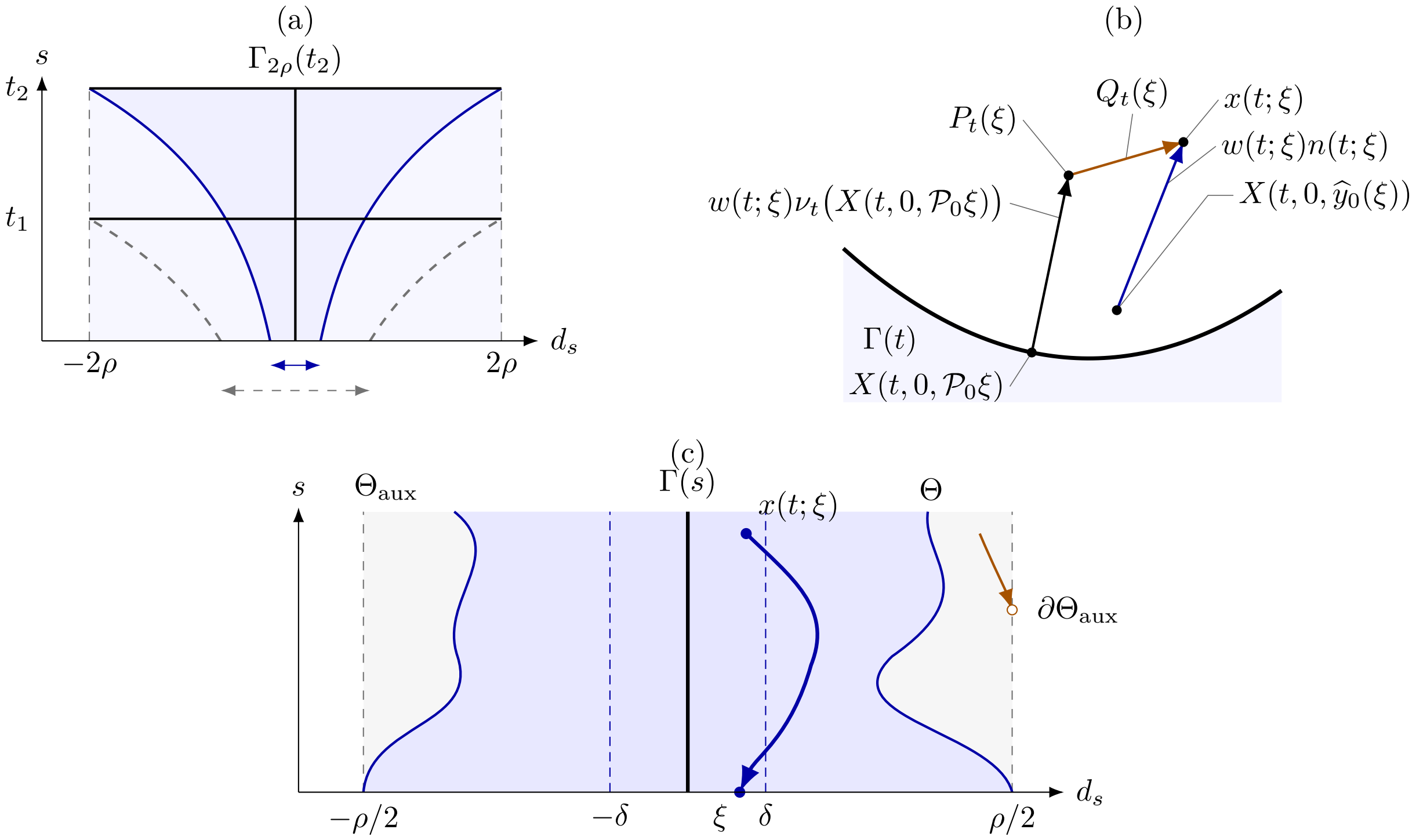
\FloatBarrier

Throughout the existence proof suppose $\kappa\ge8L$ and take the invariant interval with endpoints
\[
 \underline q=\min\{1,\inf_{\xi\in U^0}|\nabla\phi^0(\xi)|\},\qquad \overline q=\max\{1,\sup_{\xi\in U^0}|\nabla\phi^0(\xi)|\}.
\]
Here and below $C$ and $c>0$ denote constants independent of $t$, $\kappa\ge8L$, and the small width $\rho$. They may depend on the geometry, the initial data and neighborhood, $L$, and the dimension. All subsequent smallness requirements on $\rho$ are imposed simultaneously.

Choose $0<r_0<r_{\mathrm{geom}}(0)$ so that the closed distance neighborhood of radius $r_0$ is contained in $U^0$ and the initial quantities $q_0,n_0,w_0,\widehat y_0$ have bounded derivatives up to order two on a neighborhood of it. By \eqref{eq:normal-coordinate-identities}, for $\xi=y+r\nu_0(y)$ with $y\in\Gam(0)$ and $|r|\le r_0$, we have $\mathcal P_0\xi=y$ and $d_0(\xi)=r$. All initial-position derivatives are Cartesian derivatives taken on an open neighborhood before restriction to the interface. We use the extension of $v$ to $\R^N$ assumed in Theorem~\ref{thm:uniform-width}. Its global spatial Lipschitz continuity gives a global flow, which agrees with $X$ on $\Om$. We use $X$ also for the extended flow.

\emph{Step 1. Growth and backward bounds for the signed scalar offset $w$.}
We first derive the amplification needed to invert the principal part.
For the polynomial feedback \eqref{eq:strong-feedback-laws},
the scalar ODE \eqref{eq:headline} gives
\[
 \frac{\mathrm{d}}{\mathrm{d}t}(q(t;\ell)^{-2}-1)=-\kappa(q(t;\ell)^{-2}-1).
\]
Solving this scalar linear ODE with $q(0;\ell)=\ell>0$ yields
\begin{equation}\label{eq:polynomial-solution}
 q(t;\ell)=\frac{\ell}{\sqrt{\ell^2+(1-\ell^2)e^{-\kappa t}}}\qquad\text{for }t\ge0.
\end{equation}
Since $-qf'(q)=\kappa q^2$, the feedback-dependent factor in
\eqref{eq:characteristic-offset} can be computed using
\eqref{eq:polynomial-solution}:
\[
 \exp\left(\kappa\int_0^t q(s;\ell)^2\,\mathrm{d}s\right)=1+\ell^2(e^{\kappa t}-1).
\]
To express both the direction and the flow-dependent factor in the offset,
we use \eqref{eq:flow-normal-transport}. Define
\[
 m(t;\xi):=[\partial_z X(t,0,\widehat y_0(\xi))]^{-\T}n_0(\xi).
\]
By \eqref{eq:flow-normal-transport} and $|n(t;\xi)|=1$, we have
\[
 n(t;\xi)=\frac{m(t;\xi)}{|m(t;\xi)|},\qquad
 \frac{1}{|m(t;\xi)|}=\exp\left(\int_0^t n(s;\xi)\cdot[A(s;\xi)^\T n(s;\xi)]\,\mathrm{d}s\right).
\]
Consequently, \eqref{eq:characteristic-offset} takes the form
\begin{equation}\label{eq:offset-amplification}
 w(t;\xi)=w_0(\xi)b(t;\xi),\qquad
 b(t;\xi):=\frac{e^{\kappa t}[q_0(\xi)^2+(1-q_0(\xi)^2)e^{-\kappa t}]}{|m(t;\xi)|}.
\end{equation}
The factor $b$ is positive also at points where $w_0=0$. The square bracket is
a convex combination of $1$ and $q_0(\xi)^2$. It has positive lower and finite
upper bounds and bounded initial-position derivatives, uniformly in $t$ and
$\kappa$. Since $\|A\|_{\mathrm{op}}\le L$, the exponential in the preceding
identity lies between $e^{-Lt}$ and $e^{Lt}$. Thus
\[
 ce^{(\kappa-L)t}\le b(t;\xi)\le Ce^{(\kappa+L)t}.
\]
Since $\partial_\xi w_0(y)=\nu_0(y)^\T$ for $y\in\Gam(0)$,
we may decrease $r_0$ so that $\partial_r w_0(y+r\nu_0(y))\ge c>0$
on $|r|\le r_0$, where the derivative is taken with $y$ fixed.
In particular, $c|r|\le|w_0(\xi)|\le C|r|$ and $w_0(\xi)$ has the sign of $r$.
Hence
\begin{equation}\label{eq:offset-lower}
 |w(t;\xi)|\ge c|d_0(\xi)|e^{(\kappa-L)t},\qquad \sgn w(t;\xi)=\sgn d_0(\xi).
\end{equation}
This is the growth estimate announced in the strategy. It controls the initial position needed to realize a prescribed terminal offset. To control its whole past as well, we compare the positive factors $b(s;\xi)$ and $b(t;\xi)$. Write $B(t;\ell)=\ell^2+(1-\ell^2)e^{-\kappa t}$, so that $b(t;\xi)=e^{\kappa t}B(t;q_0(\xi))/|m(t;\xi)|$. Let $0<c_B\le B(t;\ell)\le C_B$ be uniform bounds on the invariant interval, and set $K:=\max\{1,C_B/c_B\}$. Since $m'=-A^\T m$ and $\|A\|_{\rm op}\le L$, the ratio $|m(t;\xi)|/|m(s;\xi)|$ is at most $e^{L(t-s)}$ for $0\le s\le t$. Consequently,
\begin{align}
 \frac{b(s;\xi)}{b(t;\xi)}&=e^{-\kappa(t-s)}\frac{B(s;q_0(\xi))}{B(t;q_0(\xi))}\frac{|m(t;\xi)|}{|m(s;\xi)|}
 \le K e^{-(\kappa-L)(t-s)},\notag\\
 |w(s;\xi)|&\le K e^{-(\kappa-L)(t-s)}|w(t;\xi)|.\label{eq:history-bound}
\end{align}
The last estimate is valid also when $w_0=0$, since only the positive factors $b$ are divided. The estimate \eqref{eq:offset-lower} will be used to invert $P_t$ in Step~3, while \eqref{eq:history-bound} will be used in Step~6 to control $w(s;\xi)$ for $0\le s\le t$. We next derive the variational estimates needed for the inversion of $P_t$ and the estimates of $Q_t\circ P_t^{-1}$.
\par

\Needspace{4\baselineskip}
\emph{Step 2. Variational estimates.}
We will need first derivatives in order to control the two differences in
\eqref{eq:Edecomp} and the dependence of $b$ on the initial position. To
control $\partial_z[Q_t(P_t^{-1}(z))]$, we must also estimate differences of first derivatives between $\xi$
and $y=\mathcal P_0\xi$. For example, with $\xi=P_t^{-1}(z)$ and
$y=\mathcal P_0\xi$, the chain rule gives
\[
 \partial_z[n(t;\xi)-n(t;y)]=[\partial_\xi n(t;\xi)-\partial_\xi n(t;y)]\partial_z y+\partial_\xi n(t;\xi)(\partial_z\xi-\partial_z y).
\]
This requires second initial-position derivatives of $n(t;\xi)$ and $X(t,0,\widehat y_0(\xi))$. We derive the estimates for $|d_0(\xi)|\le r_0$ before inverting $P_t$.

\emph{Flow estimates.}
The first variational equation and the corresponding estimate for its inverse give
\begin{equation}\label{eq:flowbounds}
 \|\partial_{z'}X(t,0,z')\|_{\mathrm{op}},\ \|[\partial_{z'}X(t,0,z')]^{-1}\|_{\mathrm{op}}\le e^{Lt},\qquad |\partial_{z'_j}\partial_{z'_k}X(t,0,z')|\le Ce^{2Lt}
\end{equation}
for all $z'\in\R^N$ and $j,k=1,\ldots,N$, where the last estimate follows as follows. Differentiating the flow equation twice in the initial position gives
\[
 \frac{\mathrm{d}}{\mathrm{d}t}\partial_{z'_j}\partial_{z'_k}X=\nabla v\,\partial_{z'_j}\partial_{z'_k}X+\sum_{i,l=1}^N (\partial_{x_i}\partial_{x_l}v)(\partial_{z'_j}X_i)(\partial_{z'_k}X_l).
\]
In this identity the derivatives of $X$ are evaluated at $(t,0,z')$ and those of $v$ at $(t,X(t,0,z'))$. The second derivative vanishes at $t=0$, and by \eqref{eq:uniform-flow-derivatives} and the first estimate in \eqref{eq:flowbounds} the inhomogeneous term is bounded by $NLe^{2Lt}$. Integration with the first variational equation gives the bound $NL\int_0^t e^{L(t-s)}e^{2Ls}\,\mathrm{d}s\le Ne^{2Lt}$. In particular no dimension-dependent change to the exponent $L$ is needed.
The chain rule and the uniform bounds on the derivatives of $\widehat y_0$ imply
\begin{equation}\label{eq:shift-flow-derivatives}
 |\partial_{\xi_j}[X(t,0,\widehat y_0(\xi))]|\le Ce^{Lt},\qquad |\partial_{\xi_j}\partial_{\xi_k}[X(t,0,\widehat y_0(\xi))]|\le Ce^{2Lt}.
\end{equation}
Indeed, the first derivative is $\sum_i (\partial_{z'_i}X)\partial_{\xi_j}\widehat y_{0,i}$. The second derivative is
\[
 \sum_{i=1}^N (\partial_{z'_i}X)\partial_{\xi_j}\partial_{\xi_k}\widehat y_{0,i}+\sum_{i,l=1}^N(\partial_{z'_i}\partial_{z'_l}X)(\partial_{\xi_j}\widehat y_{0,i})(\partial_{\xi_k}\widehat y_{0,l}),
\]
with the flow derivatives evaluated at $(t,0,\widehat y_0(\xi))$. These estimates hold for $|d_0(\xi)|\le r_0$.

\emph{Estimates of $n(t;\xi)$ and its initial-position derivatives.}
The first variational equation for the flow yields
\[
 \frac{\mathrm{d}}{\mathrm{d}t}m(t;\xi)=-A(t;\xi)^\T m(t;\xi),\qquad m(0;\xi)=n_0(\xi).
\]
In particular, $e^{-Lt}\le|m(t;\xi)|\le e^{Lt}$ by \eqref{eq:flowbounds}. The coefficients $A(t;\xi)$ and initial directions $n_0(\xi)$ are $C^2$ in the initial position, so differentiable dependence for this linear ODE justifies the following derivatives on every bounded time interval. In the next two identities all quantities are evaluated at $(t;\xi)$. Differentiating this linear equation gives
\[
 \frac{\mathrm{d}}{\mathrm{d}t}\partial_{\xi_j}m=-A^\T\partial_{\xi_j}m-(\partial_{\xi_j}A)^\T m,
\]
\[
 \frac{\mathrm{d}}{\mathrm{d}t}\partial_{\xi_j}\partial_{\xi_k}m=-A^\T\partial_{\xi_j}\partial_{\xi_k}m-(\partial_{\xi_j}A)^\T\partial_{\xi_k}m
 -(\partial_{\xi_k}A)^\T\partial_{\xi_j}m-(\partial_{\xi_j}\partial_{\xi_k}A)^\T m.
\]

Recall $A(t;\xi)=\nabla v(t,X(t,0,\widehat y_0(\xi)))$ as in Section~\ref{sec:globalchar}. To bound the inhomogeneous terms above, we differentiate the components of $A(t;\xi)$ by the chain rule:
\[
 \partial_{\xi_j}A_{il}(t;\xi)=\sum_{m=1}^N (\partial_{x_m}\partial_{x_l}v_i)\,\partial_{\xi_j}[X_m(t,0,\widehat y_0(\xi))],
\]
and
\[
\begin{aligned}
 \partial_{\xi_j}\partial_{\xi_k}A_{il}(t;\xi)={}&\sum_{m=1}^N(\partial_{x_m}\partial_{x_l}v_i)\partial_{\xi_j}\partial_{\xi_k}[X_m(t,0,\widehat y_0(\xi))]\\
 &+\sum_{m,b=1}^N(\partial_{x_b}\partial_{x_m}\partial_{x_l}v_i)\partial_{\xi_j}[X_m(t,0,\widehat y_0(\xi))]\partial_{\xi_k}[X_b(t,0,\widehat y_0(\xi))].
\end{aligned}
\]
Here the velocity derivatives are evaluated at $(t,X(t,0,\widehat y_0(\xi)))$. Thus \eqref{eq:uniform-flow-derivatives} and \eqref{eq:shift-flow-derivatives} give $\|\partial_{\xi_j}A(t;\xi)\|_{\mathrm{op}}\le Ce^{Lt}$ and $\|\partial_{\xi_j}\partial_{\xi_k}A(t;\xi)\|_{\mathrm{op}}\le Ce^{2Lt}$. The last bound uses the third spatial derivatives of $v$.

We estimate the derivatives of $m$ relative to $|m|$ to control the derivatives of the normalized vector $n$. The evolution operator of $m'=-A^\T m$ has norm at most $e^{L(t-s)}$ for $0\le s\le t$, and $|m(s;\xi)|/|m(t;\xi)|\le e^{L(t-s)}$. Since the initial derivatives are bounded and $|m(0;\xi)|=1$, variation of constants in the first derivative equation gives
\[
 \frac{|\partial_{\xi_j}m(t;\xi)|}{|m(t;\xi)|}
 \le Ce^{2Lt}+C\int_0^t e^{2L(t-s)}e^{Ls}\,\mathrm{d}s\le Ce^{2Lt}.
\]
Using this bound in the second derivative equation, we similarly obtain
\[
 \frac{|\partial_{\xi_j}\partial_{\xi_k}m(t;\xi)|}{|m(t;\xi)|}
 \le Ce^{2Lt}+C\int_0^t e^{2L(t-s)}(e^{3Ls}+e^{2Ls})\,\mathrm{d}s\le Ce^{3Lt}.
\]
Differentiation of $n=m/|m|$ gives
\[
 |\partial_{\xi_j}n|\le C\frac{|\partial_{\xi_j}m|}{|m|},\qquad
 |\partial_{\xi_j}\partial_{\xi_k}n|\le C\left[\frac{|\partial_{\xi_j}\partial_{\xi_k}m|}{|m|}+\frac{|\partial_{\xi_j}m||\partial_{\xi_k}m|}{|m|^2}\right].
\]
Consequently,
\begin{equation}\label{eq:direction-derivatives}
 |\partial_{\xi_j} n(t;\xi)|\le Ce^{2Lt},\qquad |\partial_{\xi_j}\partial_{\xi_k}n(t;\xi)|\le Ce^{4Lt}.
\end{equation}
The flow and direction do not depend on $\kappa$ for a fixed initial position. All bounds so far are uniform in the feedback strength.

The normalization $n=m/|m|$ also explains the amplification in Theorem~\ref{thm:no-uniform-tube}. By \eqref{eq:tube-pole-flow}, the inverse transpose of the flow derivative at the north pole is $\operatorname{diag}(e^{as},e^{-as},1)$. For the two variations in Step~4 of that proof, the variation of the flow matrix cancels in their difference, since both shifted positions and their variations coincide. Thus the initial derivative error in \eqref{eq:tube-initial-variations} is parallel to $\mathbf e_1$ and is multiplied by $e^{as}$. The derivative of normalization at $m=-\mathbf e_3$ acts identically on this tangential difference, giving the factor in \eqref{eq:tube-direction-variation}.

\emph{Estimates of the two differences in \eqref{eq:Edecomp}.}
Combining \eqref{eq:initial-geometric-discrepancies} with the flow Lipschitz estimate, and integrating the direction derivative along the initial normal segment, gives
\begin{equation}\label{eq:transported-discrepancies}
 |X(t,0,\widehat y_0(\xi))-X(t,0,\mathcal P_0\xi)|\le Ce^{Lt}|d_0(\xi)|^2,\qquad |n(t;\xi)-n(t;\mathcal P_0\xi)|\le Ce^{2Lt}|d_0(\xi)|.
\end{equation}
On the interface, the derivative identity in the proof of Proposition~\ref{prop:nonsingular} implies
\begin{equation}\label{eq:initialident}
 \left.\partial_\xi[X(t,0,\widehat y_0(\xi))]\right|_{\xi=y}\nu_0(y)=0\qquad\text{for }y\in\Gam(0).
\end{equation}
This vanishing of the normal derivative will be needed when differentiating $X(t,0,\widehat y_0(\xi))-\mathcal P_t z$ with respect to $z$ in Step~4, with $\xi=P_t^{-1}(z)$. The quadratic bound on the difference in \eqref{eq:transported-discrepancies} alone does not give the needed bound on its derivative.
\par

\Needspace{4\baselineskip}
\emph{Step 3. Inversion of the principal part $P_t$.}
We show that $P_t$ is a diffeomorphism onto $\Gam_{2\rho}(t)$ on a suitable
shrinking set of initial positions. By \eqref{eq:principal-part} and \eqref{eq:normal-direction-reference},
$P_t$ is expressed in initial and terminal normal coordinates by the map
\[
 (y,r)\longmapsto\bigl(X(t,0,y),w(t;y+r\nu_0(y))\bigr).
\]
The map $y\mapsto X(t,0,y)$ is a diffeomorphism from $\Gam(0)$ onto $\Gam(t)$. It remains to invert $r\mapsto w(t;y+r\nu_0(y))$ for each fixed $y\in\Gam(0)$.

For fixed $t\ge0$ and $y\in\Gam(0)$, put $\xi=y+r\nu_0(y)$ and let
$\partial_r$ denote differentiation along this initial normal segment.
By \eqref{eq:offset-amplification},
\[
 \partial_r w(t;\xi)=b(t;\xi)[\partial_r w_0(\xi)+w_0(\xi)\partial_r\log b(t;\xi)].
\]
To obtain a positive lower bound for this derivative, we estimate the
logarithmic derivative of $b$. By its formula in \eqref{eq:offset-amplification},
\[
 \partial_{\xi_j}\log b(t;\xi)=\partial_{\xi_j}\log[q_0(\xi)^2+(1-q_0(\xi)^2)e^{-\kappa t}]-\frac{m(t;\xi)\cdot\partial_{\xi_j}m(t;\xi)}{|m(t;\xi)|^2}.
\]
The first term is uniformly bounded. The second is bounded by
$|\partial_{\xi_j}m|/|m|\le Ce^{2Lt}$ by Step~2. Consequently,
\begin{equation}\label{eq:log-offset-derivative}
 |\partial_{\xi_j}\log b(t;\xi)|\le Ce^{2Lt}.
\end{equation}
The first term in the bracket of the formula for $\partial_r w$ has a positive
lower bound, whereas the second is bounded in absolute value by
$C|r|e^{2Lt}$. Decrease $r_0$ so that the bracket has a positive lower bound
when $|r|\le r_0e^{-3Lt}$. On this interval,
\begin{equation}\label{eq:offset-monotonicity}
 \partial_r w(t;y+r\nu_0(y))\ge cb(t;\xi)\ge c'e^{(\kappa-L)t}>0.
\end{equation}
Although the interval shrinks in time, \eqref{eq:offset-lower} gives endpoint
values of opposite signs, with absolute values at least
$cr_0e^{(\kappa-4L)t}\ge cr_0$. Thus the amplification compensates for the
shrinking interval and its image covers a fixed interval of offsets.

Decrease $\rho$, if necessary, so that $2\rho<cr_0$, and define the open set
of initial positions
\begin{equation}\label{eq:principal-domain}
 W_t:=\{\xi\in\Gam_{r_0}(0): |d_0(\xi)|<r_0e^{-3Lt},\ |w(t;\xi)|<2\rho\}.
\end{equation}
By the geometric normal coordinate identities, $P_t(W_t)\subset\Gam_{2\rho}(t)$.
For $z\in\Gam_{2\rho}(t)$, the first equality in \eqref{eq:currentparam} gives $y_z:=X(0,t,\mathcal P_t z)\in\Gam(0)$. Writing $\xi=y_z+r_z\nu_0(y_z)$, we solve the second equality for $r_z$:
\begin{equation}\label{eq:initial-distance-equation}
 w(t;y_z+r_z\nu_0(y_z))=d_t(z).
\end{equation}
The notation $y_z,r_z$ suppresses the dependence on the fixed time $t$.
The endpoint estimates and \eqref{eq:offset-monotonicity} give a unique
$r_z\in(-r_0e^{-3Lt},r_0e^{-3Lt})$ solving this equation. The corresponding
initial position belongs to $W_t$ and is the only element of $W_t$ with
image $z$, by uniqueness of the geometric normal coordinates and invertibility
of the interface flow. Thus $P_t:W_t\to\Gam_{2\rho}(t)$ is bijective, with
\[
 P_t^{-1}(z)=y_z+r_z\nu_0(y_z).
\]
By \eqref{eq:offset-lower},
\begin{equation}\label{eq:initial-distance-decay}
 |d_0(P_t^{-1}(z))|=|r_z|\le C|d_t(z)|e^{-(\kappa-L)t}.
\end{equation}
For fixed $t$, $y_z$ and $d_t(z)$ are $C^1$ in $z$. The root is interior to
the initial interval and the scalar derivative at the root is positive by
\eqref{eq:offset-monotonicity}. The implicit function theorem gives $C^1$
regularity of $r_z$ and hence of $P_t^{-1}$. Differentiating
$P_t(P_t^{-1}(z))=z$ with respect to $z$ gives
\[
 \partial_\xi P_t(P_t^{-1}(z))\partial_z[P_t^{-1}(z)]=I.
\]
Both matrices are therefore nonsingular, and $P_t$ is a $C^1$ diffeomorphism
of $W_t$ onto $\Gam_{2\rho}(t)$.
\par

\Needspace{4\baselineskip}
\emph{Step 4. Estimates of $Q_t\circ P_t^{-1}$ in reference coordinates.}
For fixed $t\ge0$ and $z\in\Gam_{2\rho}(t)$, abbreviate
$\xi=P_t^{-1}(z)$ and $R=d_t(z)$, with $y_z,r_z$ as in Step~3.
We first bound $Q_t(P_t^{-1}(z))$ and then its spatial derivative.

\emph{Estimate of $Q_t(P_t^{-1}(z))$.}
By \eqref{eq:currentparam}, $X(t,0,y_z)=\mathcal P_t z$. By \eqref{eq:normal-direction-reference}, $n(t;y_z)=\nabla d_t(z)$. It follows from \eqref{eq:transported-discrepancies} and \eqref{eq:initial-distance-decay} that
\begin{equation}\label{eq:E1est}
 |X(t,0,\widehat y_0(\xi))-\mathcal P_t z|\le Ce^{Lt}|r_z|^2\le C|R|^2e^{-(2\kappa-3L)t},
\end{equation}
\begin{equation}\label{eq:E2est}
 |n(t;\xi)-\nabla d_t(z)|\le Ce^{2Lt}|r_z|\le C|R|e^{-(\kappa-3L)t}.
\end{equation}
Since $w(t;\xi)=R$, the direction difference in \eqref{eq:Edecomp} is multiplied by $R$. Combining the two estimates gives
\[
 |Q_t(P_t^{-1}(z))|\le C|R|^2e^{-(\kappa-3L)t}.
\]
Here the decay of $|r_z|$ compensates for the growth factors $e^{Lt}$ and $e^{2Lt}$ in \eqref{eq:transported-discrepancies}. To invert the characteristic position map by contraction, we must also control $\partial_z[Q_t(P_t^{-1}(z))]$.

\emph{Derivative of the initial normal coordinates.}
In differentiating the two terms of \eqref{eq:Edecomp} we encounter the
first derivatives of the initial positions $\xi$ and $y_z$ and their difference.
We first estimate this difference using the scalar equation for $r_z$.
The projection estimate \eqref{eq:projection-derivative-bound} and the choice of $\rho$ give $\|\partial_z\mathcal P_t(z)\|_{\mathrm{op}}\le2$, while $|\nabla d_t(z)|=1$. By \eqref{eq:flowbounds} for the inverse flow and the bounded derivative of the initial normal along $\Gam(0)$,
\begin{equation}\label{eq:coordbounds}
 \|\partial_z y_z\|_{\mathrm{op}}\le Ce^{Lt},\qquad \|\partial_z[\nu_0(y_z)]\|_{\mathrm{op}}\le C\|\partial_z y_z\|_{\mathrm{op}}.
\end{equation}
Here the normal may be extended to $\nabla d_0$ on the initial distance neighborhood. In particular,
\[
 \partial_z\xi=\partial_z y_z+r_z\partial_z[\nu_0(y_z)]+\nu_0(y_z)\partial_z r_z.
\]
Since $w_0(y_z)=0$ on $\Gam(0)$, we have $\partial_\xi w_0(y_z)\partial_z y_z=0$, where the initial derivative is taken in the open neighborhood before evaluation on the interface. The bounded second derivatives of $w_0$ thus give
\[
 |\partial_\xi w_0(\xi)[\partial_z y_z+r_z\partial_z(\nu_0(y_z))]|\le C|r_z|\|\partial_z y_z\|_{\mathrm{op}}.
\]
Differentiating \eqref{eq:initial-distance-equation} with $\xi=P_t^{-1}(z)$ gives
\[
 \nabla d_t(z)^\T=\partial_\xi w(t;\xi)[\partial_z y_z+r_z\partial_z(\nu_0(y_z))]+[\partial_\xi w(t;\xi)\nu_0(y_z)]\partial_z r_z.
\]
The scalar coefficient of $\partial_z r_z$ is the derivative in \eqref{eq:offset-monotonicity}. To estimate the first term after division by that coefficient, use
\[
 \partial_\xi w(t;\xi)=b(t;\xi)\left[\partial_\xi w_0(\xi)+w_0(\xi)\partial_\xi\log b(t;\xi)\right].
\]
When solving for $\partial_z r_z$, the term containing $\nabla d_t(z)^\T$ measures the effect of changing the terminal signed distance. The term containing $\partial_z y_z$ measures the effect of moving the initial nearest point. In estimating the latter, the common positive factor $b(t;\xi)$ cancels by the first lower bound in \eqref{eq:offset-monotonicity}. Using \eqref{eq:log-offset-derivative} and the estimate of the initial derivative along the interface, we obtain
\begin{equation}\label{eq:selected-radius-derivative}
 |\partial_z r_z|\le Ce^{-(\kappa-L)t}+C|r_z|e^{2Lt}\|\partial_z y_z\|_{\mathrm{op}}\le Ce^{-(\kappa-4L)t},
\end{equation}
where we used \eqref{eq:initial-distance-decay}, \eqref{eq:coordbounds}, and $|R|<2\rho<1$. 

\emph{Estimate of $\partial_z[Q_t(P_t^{-1}(z))]$.}
We next estimate differences of first derivatives along the initial normal segment. These require the second derivative bounds of Step~2. We take Cartesian initial-position derivatives before evaluation at $\xi$ or $y_z$. By the chain rule and $\widehat y_0(y_z)=y_z$,
\[
\begin{aligned}
 \partial_z[X(t,0,\widehat y_0(\xi))-\mathcal P_t z]={}&[\partial_\xi[X(t,0,\widehat y_0(\cdot))](\xi)-\partial_\xi[X(t,0,\widehat y_0(\cdot))](y_z)]\partial_z y_z\\
 &+\partial_\xi[X(t,0,\widehat y_0(\cdot))](\xi)[r_z\partial_z(\nu_0(y_z))+\nu_0(y_z)\partial_z r_z].
\end{aligned}
\]
The difference of the two Jacobian matrices is bounded by $Ce^{2Lt}|r_z|$ by \eqref{eq:shift-flow-derivatives}, since the initial normal segment joins $y_z$ to $\xi$. The factor multiplying $\partial_z r_z$ in the second line is likewise bounded by $Ce^{2Lt}|r_z|$ by \eqref{eq:initialident}. The remaining term is bounded by $Ce^{Lt}|r_z|\|\partial_z y_z\|_{\mathrm{op}}$. Therefore \eqref{eq:coordbounds}, \eqref{eq:initial-distance-decay}, and \eqref{eq:selected-radius-derivative} give
\[
 \|\partial_z[X(t,0,\widehat y_0(\xi))-\mathcal P_t z]\|_{\mathrm{op}}\le Ce^{2Lt}|r_z|(\|\partial_z y_z\|_{\mathrm{op}}+|\partial_z r_z|)\le C|R|e^{-(\kappa-4L)t}.
\]
For the direction difference the chain rule gives
\[
 \partial_z[n(t;\xi)-\nabla d_t(z)]={}[\partial_\xi n(t;\xi)-\partial_\xi n(t;y_z)]\partial_z y_z +\partial_\xi n(t;\xi)[r_z\partial_z(\nu_0(y_z))+\nu_0(y_z)\partial_z r_z].
\]
Using \eqref{eq:direction-derivatives} on the same initial normal segment and then \eqref{eq:coordbounds} and \eqref{eq:selected-radius-derivative}, we obtain
\[
 \|\partial_z[n(t;\xi)-\nabla d_t(z)]\|_{\mathrm{op}}\le Ce^{4Lt}|r_z|\|\partial_z y_z\|_{\mathrm{op}}+Ce^{2Lt}(|r_z|\|\partial_z y_z\|_{\mathrm{op}}+|\partial_z r_z|) \le Ce^{-(\kappa-6L)t}.
\]
In the last estimate, the terms $e^{4Lt}|r_z|\|\partial_z y_z\|_{\mathrm{op}}$ and $e^{2Lt}|\partial_z r_z|$ are bounded by $C|R|e^{-(\kappa-6L)t}$ and $Ce^{-(\kappa-6L)t}$, respectively. Finally differentiate \eqref{eq:Edecomp} with $\xi=P_t^{-1}(z)$ and $w(t;\xi)=R$, using $|\nabla d_t(z)|=1$ and \eqref{eq:E2est}. The derivative is bounded by
$C|R|e^{-(\kappa-6L)t}$.
Together with the value estimate this proves
\begin{equation}\label{eq:Efinal}
 |Q_t(P_t^{-1}(z))|\le C|d_t(z)|^2e^{-(\kappa-3L)t},\qquad \|\partial_z[Q_t(P_t^{-1}(z))]\|_{\mathrm{op}}\le C|d_t(z)|e^{-(\kappa-6L)t}.
\end{equation}
Under $\kappa\ge8L$, both estimates in \eqref{eq:Efinal} are uniform in time, as required for the inversion.
\par

\Needspace{4\baselineskip}
\emph{Step 5. Inversion on the auxiliary geometric tubular neighborhood $\Theta_{\rm aux}$.}

\emph{Inversion of the characteristic position map.}
By \eqref{eq:Efinal} and $\kappa\ge8L$, we can decrease $\rho$ uniformly
so that, for every $t\ge0$,
\[
 \sup_{z\in\Gam_{2\rho}(t)}|Q_t(P_t^{-1}(z))|<\rho/4,\qquad
 \sup_{z\in\Gam_{2\rho}(t)}\|\partial_z[Q_t(P_t^{-1}(z))]\|_{\mathrm{op}}\le1/2.
\]
Fix $x\in\Gam_{\rho/2}(t)$. By the $1$-Lipschitz property of the unsigned
distance to the interface,
\[
 \overline B(x,\rho/4)\subset\Gam_{3\rho/4}(t)\subset\Gam_{2\rho}(t).
\]
The value bound ensures that the map $z\mapsto x-Q_t(P_t^{-1}(z))$ maps
this closed ball into itself. Since the ball is convex, the derivative bound
gives a Lipschitz constant at most $1/2$ on it. By the contraction mapping
theorem, there is a unique fixed point $z$ in the ball. For
$\xi=P_t^{-1}(z)\in W_t$, \eqref{eq:principal-fixed-point} gives $x(t;\xi)=x$.
If $z'\in\Gam_{2\rho}(t)$ also satisfies \eqref{eq:principal-fixed-point}, then
$|z'-x|=|Q_t(P_t^{-1}(z'))|<\rho/4$, so $z'$ belongs to the same ball and
$z'=z$. We have thus proved that, with
\begin{equation}\label{eq:solution-initial-domain}
 U_t:=\{\xi\in W_t:x(t;\xi)\in\Gam_{\rho/2}(t)\},
\end{equation}
the position map $x(t;\cdot):U_t\to\Gam_{\rho/2}(t)$ is bijective. In particular,
for each such $x$ and its unique initial position $\xi\in U_t$,
\begin{equation}\label{eq:coverfixed}
 z=P_t(\xi)\in\Gam_{3\rho/4}(t),\qquad |x-z|<\rho/4.
\end{equation}
The set $U_t$ is open. Nonsingularity follows from the same derivative bound:
for $\xi\in U_t$ the chain rule gives
\[
 \partial_\xi x(t;\xi)=[I+\partial_\xi Q_t(\xi)(\partial_\xi P_t(\xi))^{-1}]\partial_\xi P_t(\xi),
\]
where
\[
 \partial_\xi Q_t(\xi)(\partial_\xi P_t(\xi))^{-1}=\left.\partial_z[Q_t(P_t^{-1}(z))]\right|_{z=P_t(\xi)}.
\]
The matrix in square brackets maps each vector $a$ to a vector of length at
least $|a|/2$. Its singular values are at least $1/2$, so
\[
 |\det\partial_\xi x(t;\xi)|\ge2^{-N}|\det\partial_\xi P_t(\xi)|>0.
\]
This proves that $x(t;\cdot):U_t\to\Gam_{\rho/2}(t)$ is a $C^1$
diffeomorphism. The argument requires no convexity of the full tubular
neighborhood and does not assert injectivity on all of $U^0$.

\emph{Inversion of the space--time map.}
Set $\Theta_{\rm aux}:=\{(t,x):t\ge0,\ x\in\Gam_{\rho/2}(t)\}$, and $\mathcal U:=\{(t,\xi):t\ge0,\ \xi\in U_t\}$. By the definitions \eqref{eq:principal-domain} and \eqref{eq:solution-initial-domain}, membership in $\mathcal U$ is given by strict inequalities of continuous functions:
\[
 |d_0(\xi)|<r_0e^{-3Lt},\qquad |w(t;\xi)|<2\rho,\qquad \dist(x(t;\xi),\Gam(t))<\rho/2,
\]
with $\xi\in\Gam_{r_0}(0)$. Continuity of the distance to the moving interface
follows from the interface flow. Thus $\mathcal U$ is relatively open in
$[0,\infty)\times U^0$. The slice-wise bijectivity just established implies
that $\Psi(t,\xi):=(t,x(t;\xi))$ is bijective from $\mathcal U$ onto $\Theta_{\rm aux}$.
Moreover,
\[
 \partial_{(t,\xi)}\Psi(t,\xi)=\begin{pmatrix}1&0\\ \partial_t x(t;\xi)&\partial_\xi x(t;\xi)\end{pmatrix},\qquad \det\partial_{(t,\xi)}\Psi=\det\partial_\xi x(t;\xi)\ne0.
\]
The inverse function theorem gives a jointly $C^1$ inverse for $t>0$.
At $t=0$ we use the local extension of the family of characteristic curves to negative
times as in the proof of Lemma~\ref{lem:injectivity}. The initial positions
lie in the interior of $U^0$, and $\partial_\xi x(0;\xi)=I$.
The local inverses agree by bijectivity on $\mathcal U$. Hence
$\Psi^{-1}(t,x)=(t,\varphi(t,x))$ is jointly $C^1$ on $\Theta_{\rm aux}$, including
right derivatives at $t=0$.
At $t=0$, $x(0;\xi)=\xi$. Choosing $\rho$ small and using $w_0=d_0+O(|d_0|^2)$ from \eqref{eq:initial-geometric-discrepancies}, we have $U_0=\Gam_{\rho/2}(0)\subset U^0$. For $(t,x)\in\Theta_{\rm aux}$, the inverse gives $\xi=\varphi(t,x)\in U_t$. However, we have not yet shown that $\xi\in U_s$ for every $0\le s\le t$.

\Needspace{6\baselineskip}
\emph{Step 6. Construction of a characteristic tubular neighborhood of uniform width.}
We now select the domain $\Theta$ before reconstructing the function $\phi$. The characteristic curves of Proposition~\ref{prop:globalchar} are defined on $[0,\infty)$, but $(s,x(s;\xi))$ may leave $\Theta_{\rm aux}$. To construct a characteristic tubular neighborhood, we retain a point $(t,x)\in\Theta_{\rm aux}$ only if its initial position $\xi=\varphi(t,x)$ belongs to $U_s$ for every $0\le s\le t$. The estimate \eqref{eq:history-bound}, together with the bound on $Q_s\circ P_s^{-1}$ in \eqref{eq:Efinal}, will show that this selection retains a neighborhood of uniform width.

For $(t,x)\in\Theta_{\rm aux}$ write $\xi=\varphi(t,x)$, $z=P_t(\xi)$, and $R=d_t(z)=w(t;\xi)$. Since $x=z+Q_t(\xi)$, the $1$-Lipschitz property of the unsigned distance and \eqref{eq:Efinal} imply, after reducing $\rho$,
\begin{equation}\label{eq:offset-distance-comparability}
 |R|/2\le|d_t(x)|\le2|R|,
 \qquad |R|\le2|d_t(x)|.
\end{equation}
Indeed $|Q_t(\xi)|\le C|R|^2\le |R|/2$. If $R\ne0$, the segment joining $z$ and $x$ cannot meet the interface, since $|x-z|<|R|$. If $R=0$, $x=z\in\Gam(t)$. Thus $d_t(x)$ and $R$ have the same sign.

\emph{Selection of characteristic curves issuing from the initial slice.}
Define
\begin{equation}\label{eq:prefix-domain}
 \mathcal U_*:=\{(t,\xi)\in\mathcal U:(s,\xi)\in\mathcal U\text{ for all }0\le s\le t\},\qquad
 \Theta:=\Psi(\mathcal U_*).
\end{equation}
The set $\mathcal U_*$ is relatively open: for $(t,\xi)\in\mathcal U_*$ the compact segment $[0,t]\times\{\xi\}$ is contained in the relatively open set $\mathcal U$. Compactness gives a common neighborhood of $\xi$ for all these times. Relative openness at $(t,\xi)$ also allows a small increase of the terminal time after shrinking this neighborhood. This proves relative openness including at time zero. The diffeomorphism $\Psi$ of Step~5 restricts to a diffeomorphism onto the relatively open set $\Theta\subset\Theta_{\rm aux}$.

We show that $\Theta=\Psi(\mathcal U_*)$ contains a geometric tubular neighborhood of constant width. Set $\delta:=\rho/(16K)$ and take any $t\ge0$ and $x\in\Gam_\delta(t)$. With $\xi=\varphi(t,x)\in U_t$, the comparability \eqref{eq:offset-distance-comparability} yields $|w(t;\xi)|<2\delta$. Hence by \eqref{eq:history-bound}, for all $0\le s\le t$,
\[
 |w(s;\xi)|<2K\delta=\rho/8,
 \qquad |d_0(\xi)|<r_0e^{-3Lt}\le r_0e^{-3Ls}.
\]
These two estimates imply $\xi\in W_s$ for every $s\in[0,t]$ by \eqref{eq:principal-domain}, without yet knowing that its actual position belongs to $\Gam_{\rho/2}(s)$. We may therefore apply the bound on $Q_s\circ P_s^{-1}$ in \eqref{eq:Efinal} at $P_s(\xi)\in\Gam_{2\rho}(s)$, where $d_s(P_s(\xi))=w(s;\xi)$ by \eqref{eq:currentparam}. It gives
\[
 \dist(x(s;\xi),\Gam(s))\le |w(s;\xi)|+|Q_s(\xi)|
 \le |w(s;\xi)|+C|w(s;\xi)|^2 e^{-(\kappa-3L)s}
 \le2|w(s;\xi)|<\rho/4,
\]
where $\rho$ is sufficiently small. This last bound places the position inside $\Om$ by the uniform geometric radius and $\rho<\inf_{t\ge0}r_{\rm geom}(t)$. Now \eqref{eq:solution-initial-domain} gives $\xi\in U_s$ for every $s\in[0,t]$, hence $(t,\xi)\in\mathcal U_*$ and $(t,x)\in\Theta$. We have proved \eqref{eq:width-sandwich}. In particular, $\Theta$ is time-global and of uniform width. At $t=0$, the condition in \eqref{eq:prefix-domain} is automatic for $(0,\xi)\in\mathcal U$, so $\Theta_0=\Gam_{\rho/2}(0)$.

\emph{Reconstruction of $\phi$.}
As in Section~\ref{sec:injectivity-reconstruction}, use the inverse restricted to $\Theta$ to define
\begin{equation}\label{eq:solconstruct}
 \phi(t,x):=\Phi(t;\varphi(t,x))\qquad\text{for }(t,x)\in\Theta.
\end{equation}
Differentiating \eqref{eq:solconstruct} using \eqref{eq:characteristic-identity}
and $x(t;\varphi(t,x))=x$ gives
\[
 \nabla\phi(t,x)=p(t;\varphi(t,x)),\qquad \partial_t\phi(t,x)=-H(t,x,\nabla\phi(t,x),\phi(t,x)).
\]
Thus all first derivatives are jointly $C^1$ and $\phi\in C^2(\Theta;\R)$
is a classical solution. At $t=0$, $x(0;\xi)=\xi$, so $\varphi(0,x)=x$
and the prescribed initial condition holds on the entire initial slice.

\emph{Preservation of the interface and phase signs, and gradient bounds.}
The shifted point $X(t,0,\widehat y_0(\varphi(t,x)))$ lies in $\Om$ by (H2)
and the choice of the initial neighborhood. The gradient magnitude equals
$q(t;q_0(\varphi(t,x)))$, so the invariant interval and order preservation
give the bounds of Theorem~\ref{thm:main}\,\textup{(iii)}. The scalar solution
\eqref{eq:polynomial-solution} gives $|q(t;\ell)-1|\le C|\ell-1|e^{-\kappa t}$
for $\ell\in[\underline q,\overline q]$, proving the asserted exponential estimate.
For $(t,x)\in\Theta$, put $\xi=\varphi(t,x)$, $z=P_t(\xi)$, and $R=d_t(z)$.
Then $\xi=P_t^{-1}(z)$, $x=z+Q_t(\xi)$, and $w(t;\xi)=R$. If $R=0$, then
$r_z=0$ by \eqref{eq:initial-distance-decay}, $Q_t(\xi)=0$ by \eqref{eq:Edecomp},
and $\Phi(t;\xi)=0$, so $x=z\in\Gam(t)$. If $R\ne0$, then
$\Phi(t;\xi)=q(t;q_0(\xi))R$ has the same sign as $R$. By \eqref{eq:Efinal},
$|x-z|\le C|R|^2<|R|$ for sufficiently small $\rho$. Thus the segment joining
$z$ and $x$ cannot cross the interface, and $x$ and $z$ have the same phase sign.
This establishes the zero level set and phase signs, as well as the gradient
properties.
Finally, for $(t,x)\in\Theta$ and its initial position $\xi=\varphi(t,x)$, the definition \eqref{eq:prefix-domain} gives $(s,\xi)\in\mathcal U_*$ for every $0\le s\le t$. By the reconstruction and bijectivity of $\Psi$, $\phi(s,x(s;\xi))=\Phi(s;\xi)$ and $\nabla\phi(s,x(s;\xi))=p(s;\xi)$ along the whole curve. Thus this is the characteristic curve associated with $\phi$ and its space--time trajectory lies in $\Theta$ for all $0\le s\le t$. Hence $\Theta$ is a characteristic tubular neighborhood for $\phi$ in the sense of Definition~\ref{def:tubular-neighborhoods}\,\textup{(ii)}. Uniqueness of the function on $\Theta$ follows by the argument of Theorem~\ref{thm:main}\,\textup{(iv)}. This completes the proof of Theorem~\ref{thm:uniform-width}.
\end{proof}

\Needspace{8\baselineskip}
\begin{proof}[Proof of Corollary~\ref{cor:uniform-distance-convergence}]
A direct estimate of $\phi(t,x)=q(t;q_0(\varphi(t,x)))d_t(z)$ with $z=P_t(\varphi(t,x))$ using \eqref{eq:Efinal} would introduce the slower rate $\kappa-3L$ obtained by bounding $|d_t(x)-d_t(z)|$ by $|x-z|$. In a geometric tubular neighborhood of constant width one can retain the rate $\kappa$ using gradient curves as in Theorem~\ref{thm:stabilization}\,\textup{(ii)}, but such curves need not remain in the domain $\Theta$ constructed in the proof of Theorem~\ref{thm:uniform-width}. We instead estimate $|d_t(x)-d_t(z)|$ more precisely to obtain the decay rate $\kappa$ for $|\phi(t,x)-d_t(x)|$ on all of $\Theta$, and then use the symmetry of the spatial Hessian of $\phi$ to estimate $|\nabla\phi(t,x)-\nabla d_t(x)|$. Finally, we differentiate the reconstructed gradient in reference coordinates and estimate the spatial variation of $\nabla^2d_t$ to obtain convergence of the Hessian.

Fix $(t,x)\in\Theta$ and put $\xi=\varphi(t,x)$, $z=P_t(\xi)$ and $R=d_t(z)=w(t;\xi)$. The segment joining $z$ to $x$ is contained in $\Gam_{2\rho}(t)$ by \eqref{eq:coverfixed}. To control the Taylor remainder uniformly in time, note that the curvature estimate in Section~\ref{sec:geometry-width-proof}, Step~3, bounds the operator norm of the tangential derivative of $\nu_t$ by $1/\operatorname{reach}(\Gam(t))$: its quadratic form is bounded by the inverse reach and is symmetric because $\nu_t=\nabla d_t$ on the interface. By \eqref{eq:signed-distance-gradient}, \eqref{eq:projection-derivative-bound} and \eqref{eq:uniform-geometry}, we thus have
\[
 \|\nabla^2 d_t\|_{\rm op}\le\frac{2}{\inf_{s\ge0}r_{\mathrm{geom}}(s)}\quad\text{on }\Gam_{2\rho}(t),
\]
where $2\rho<\frac12\inf_{s\ge0}r_{\mathrm{geom}}(s)$. Taylor's formula gives
\[
 d_t(x)-R=\nabla d_t(z)\cdot Q_t(\xi)+E,\qquad |E|\le C|Q_t(\xi)|^2.
\]
The key point is that the component of $n(t;\xi)-\nabla d_t(z)$ in the direction $\nabla d_t(z)$ is quadratic in the norm of that difference. Indeed, both $n(t;\xi)$ and $\nabla d_t(z)$ are unit vectors, and
\[
 \nabla d_t(z)\cdot[n(t;\xi)-\nabla d_t(z)]=-\tfrac12|n(t;\xi)-\nabla d_t(z)|^2.
\]
Using \eqref{eq:Edecomp}, \eqref{eq:E1est}, \eqref{eq:E2est} and \eqref{eq:Efinal}, we obtain
\[
 |d_t(x)-R|\le C|R|^2e^{-(2\kappa-3L)t}+C|R|^3e^{-2(\kappa-3L)t}+C|R|^4e^{-2(\kappa-3L)t}
 \le C|R|^2e^{-\kappa t},
\]
where $|R|<2\rho<1$ and $\kappa\ge8L$ have been used. The scalar estimate $|q(t;q_0(\xi))-1|\le Ce^{-\kappa t}$ and the reconstruction give
\[
 |\phi(t,x)-d_t(x)|\le |q(t;q_0(\xi))-1|\,|R|+|R-d_t(x)|
 \le C|d_t(x)|e^{-\kappa t}
\]
by \eqref{eq:offset-distance-comparability}. This also holds on the interface where both functions vanish.

\emph{Gradient vector estimate.}
For the remaining estimates, extend the reconstruction \eqref{eq:solconstruct} to $\Theta_{\rm aux}$ using the inverse from Step~5. By \eqref{eq:characteristic-identity} and the same reconstruction argument as in Step~6, this extension is jointly $C^2$ with $\nabla\phi(t,x)=p(t;\varphi(t,x))$. We continue to denote the extended function by $\phi$. Set
\[
 q(t,x)=|\nabla\phi(t,x)|,\qquad n(t,x)=\frac{\nabla\phi(t,x)}{q(t,x)}\quad\text{on }\Theta_{\rm aux}.
\]
For fixed $t$ and $x\in\Gam_{\rho/2}(t)$, use $\xi=\varphi(t,x)$, $z=P_t(\xi)$ and $R=d_t(z)$ as above, and write $E_t(z)=Q_t(P_t^{-1}(z))$, $q_z=q(t;q_0(P_t^{-1}(z)))$. Thus $x=z+E_t(z)$, $q(t,x)=q_z$, and $n(t,x)=n(t;\xi)$. By \eqref{eq:coordbounds}, \eqref{eq:initial-distance-decay} and \eqref{eq:selected-radius-derivative},
\[
 \|\partial_z[P_t^{-1}(z)]\|_{\mathrm{op}}\le C(1+|r_z|)e^{Lt}+|\partial_z r_z|\le Ce^{Lt}.
\]
Differentiating the scalar solution \eqref{eq:polynomial-solution} gives
\[
 \partial_\ell q(t;\ell)=\frac{e^{-\kappa t}}{[\ell^2+(1-\ell^2)e^{-\kappa t}]^{3/2}}\le Ce^{-\kappa t}
 \qquad (\ell\in[\underline q,\overline q]).
\]
Hence $|\partial_z q_z|\le Ce^{-(\kappa-L)t}$. Since $\|\partial_x z\|_{\mathrm{op}}=\|(I+\partial_z E_t(z))^{-1}\|_{\mathrm{op}}\le2$ by Step~5, we have $|\nabla q(t,x)|\le Ce^{-(\kappa-L)t}$. The derivative estimate for $n(t;P_t^{-1}(z))-\nabla d_t(z)$ in Step~4 and the uniform Hessian bound for $d_t$ also give $\|\partial_x n(t,x)\|_{\mathrm{op}}\le C$ on $\Theta_{\rm aux}$.

By symmetry of the spatial Hessian of $\phi$, we have $\nabla q=\nabla^2\phi\,n$. Differentiating the normalized gradient yields
\[
 (\partial_x n)n=\frac{(I-n\otimes n)\nabla q}{q},\qquad |(\partial_x n)n|\le Ce^{-(\kappa-L)t}.
\]
For $x\notin\Gam(t)$ in $\Gam_{\rho/2}(t)$, put $y=\mathcal P_t x$, $\nu=\nu_t(y)$ and $\sigma=\sgn(d_t(x))$. Along the normal segment $\gamma(u)=y+\sigma u\nu$, $0\le u\le|d_t(x)|$, set $b(u)=n(t,\gamma(u))-\nu$. This segment lies in $\Gam_{\rho/2}(t)$ and $b(0)=0$ by \eqref{eq:normal-direction-reference}. Since $\nu=n(t,\gamma(u))-b(u)$, we obtain
\[
 |b'(u)|\le |(\partial_x n)n|+\|\partial_x n\|_{\mathrm{op}}|b(u)|\le Ce^{-(\kappa-L)t}+C|b(u)|,
\]
where the spatial quantities are evaluated at $(t,\gamma(u))$. Gronwall's inequality and $u\le\rho/2$ give
\[
 |n(t,x)-\nabla d_t(x)|\le C|d_t(x)|e^{-(\kappa-L)t}.
\]
This holds also on $\Gam(t)$. Since $|q(t,x)-1|\le Ce^{-\kappa t}$ and $\nabla\phi=qn$, we obtain \eqref{eq:uniform-gradient-vector-convergence} on $\Theta$. Taking suprema in \eqref{eq:uniform-relative-convergence} and \eqref{eq:uniform-gradient-vector-convergence}, and using $|d_t(x)|<\rho/2=8K\delta$ on $\Theta_t$, gives the stated bounds for the function and its gradient.

\emph{Hessian estimate in reference coordinates.}
With the same notation, differentiation of $\nabla\phi(t,x)=q_z n(t;\xi)$ with respect to $z$ gives
\[
 \nabla^2\phi(t,x)(I+\partial_z E_t(z))=n(t;\xi)\partial_z q_z+q_z\partial_z[n(t;P_t^{-1}(z))].
\]
Subtracting $\nabla^2d_t(z)(I+\partial_z E_t(z))$, we obtain
\[
\begin{aligned}
 &[\nabla^2\phi(t,x)-\nabla^2d_t(z)](I+\partial_z E_t(z))=(q_z-1)\nabla^2d_t(z)+n(t;\xi)\partial_z q_z\\
 &\qquad+q_z\partial_z[n(t;P_t^{-1}(z))-\nabla d_t(z)]-\nabla^2d_t(z)\partial_z E_t(z).
\end{aligned}
\]
The derivative estimate for the direction difference in Step~4, \eqref{eq:Efinal}, the uniform Hessian bound for $d_t$, and the estimates for $q_z-1$, $\partial_z q_z$ and $(I+\partial_z E_t(z))^{-1}$ give
\[
 \|\nabla^2\phi(t,x)-\nabla^2d_t(z)\|_{\mathrm{op}}\le Ce^{-(\kappa-6L)t}.
\]

\emph{Spatial variation of $\nabla^2d_t$.}
To compare $\nabla^2d_t(z)$ with $\nabla^2d_t(x)$, we establish
\[
 \|\nabla^3d_t\|_{\mathrm{op}}\le Ce^{4Lt}\quad\text{on }\Gam_{2\rho}(t),
\]
where the norm of a third derivative is its operator norm as a trilinear map. At each fixed time, the interface is $C^3$ by the spatial regularity of the flow. Its normal coordinate map and inverse are spatially $C^2$, and \eqref{eq:signed-distance-gradient} then gives spatial $C^3$ regularity of $d_t$ on the tube. To bound its third derivative, consider $Y(s,x)=X(t-s,t,x)$ for $0\le s\le t$. The reversed velocity $-v(t-s,\cdot)$ satisfies the same spatial derivative bounds \eqref{eq:uniform-flow-derivatives}. The first and second variational estimates in \eqref{eq:flowbounds} give $\|\partial_x Y\|_{\mathrm{op}}\le e^{Ls}$ and $\|\partial_x^2Y\|_{\mathrm{op}}\le Ce^{2Ls}$. The third variational equation has a linear homogeneous part with coefficient of norm at most $L$ and inhomogeneous terms of the forms $\partial_x^3v[\partial_xY,\partial_xY,\partial_xY]$ and $\partial_x^2v[\partial_x^2Y,\partial_xY]$ (with permutations of the arguments). Their norms are bounded by $Ce^{3Ls}$. Since the third derivative of $Y$ vanishes at $s=0$, variation of constants gives $\|\partial_x^3Y\|_{\mathrm{op}}\le C\int_0^s e^{L(s-\tau)}e^{3L\tau}\,\mathrm{d}\tau\le Ce^{3Ls}$.

For each fixed $t$, define $u(t,x)=d_0(X(0,t,x))$ in a neighborhood of $\Gam(t)$ where $d_0$ is evaluated in the initial $C^3$ distance neighborhood. On $\Gam(t)$, the bounds on the inverse flow and its derivatives yield
\[
 |\nabla u|\ge e^{-Lt},\qquad \|\nabla^2u\|_{\mathrm{op}}\le Ce^{2Lt},\qquad \|\nabla^3u\|_{\mathrm{op}}\le Ce^{3Lt}.
\]
Indeed, the lower bound follows from $|\nabla d_0|=1$ and the bound $e^{Lt}$ for the inverse Jacobian of $X(0,t,\cdot)$. The upper bounds follow by the chain rule. On the interface let $S_t=\nabla^2d_t|_{\Gam(t)}$ and $\Pi_t=I-\nu_t\otimes\nu_t$. Since $\nu_t=\nabla u/|\nabla u|$ there,
\[
 S_t=\frac{\Pi_t\nabla^2u\,\Pi_t}{|\nabla u|}.
\]
The norm of $S_t$ is uniformly bounded by the reach estimate used above. Thus for every unit tangent vector $\tau$ to $\Gam(t)$ the directional derivative $\partial_\tau\Pi_t$ is uniformly bounded. Differentiating the last identity tangentially and using $|\partial_\tau|\nabla u||\le\|\nabla^2u\|_{\mathrm{op}}$, we find
\[
 \|\partial_\tau S_t\|_{\mathrm{op}}
 \le \frac{C\|\nabla^2u\|_{\mathrm{op}}+\|\nabla^3u\|_{\mathrm{op}}}{|\nabla u|}
     +\frac{\|\nabla^2u\|_{\mathrm{op}}}{|\nabla u|}\|S_t\|_{\mathrm{op}}\le Ce^{4Lt}.
\]
For $x'=y+r\nu_t(y)\in\Gam_{2\rho}(t)$, with $y=\mathcal P_t x'$ and $r=d_t(x')$, differentiation of the normal coordinate representation gives
\[
 \partial_{x'}\mathcal P_t(x')=(I+rS_t(y))^{-1}\Pi_t(y),\qquad
 \nabla^2d_t(x')=S_t(y)(I+rS_t(y))^{-1}.
\]
Here $S_t(y)\nu_t(y)=0$, and $\|(I+rS_t(y))^{-1}\|_{\mathrm{op}}\le2$ by the choice of $\rho$ and the curvature bound. Differentiating the second identity, with $\|\partial_{x'}\mathcal P_t(x')\|_{\mathrm{op}}\le2$ and $|\nabla d_t|=1$, gives the asserted estimate $\|\nabla^3d_t\|_{\mathrm{op}}\le Ce^{4Lt}$.

To estimate the difference between the Hessians of $d_t$ at $x$ and $z$, we first improve the bound on $|x-z|$. By \eqref{eq:Edecomp}, \eqref{eq:E1est}, the gradient direction estimate just proved, and the uniform Hessian bound on the segment from $z$ to $x$,
\[
\begin{aligned}
 |x-z|&\le C|R|^2e^{-(2\kappa-3L)t}+|R|\,|n(t;\xi)-\nabla d_t(z)|\\
 &\le C|R|^2e^{-(2\kappa-3L)t}+C|R|\,|d_t(x)|e^{-(\kappa-L)t}
 +\frac{2|R|}{\inf_{s\ge0}r_{\mathrm{geom}}(s)}|x-z|.
\end{aligned}
\]
By \eqref{eq:coverfixed} and the choice of $\rho$, the last coefficient is less than $3/8$. Using \eqref{eq:offset-distance-comparability} and $2\kappa-3L\ge\kappa-L$, we obtain $|x-z|\le C|R|^2e^{-(\kappa-L)t}$. Hence the third derivative bound on the same segment gives
\[
 \|\nabla^2d_t(x)-\nabla^2d_t(z)\|_{\mathrm{op}}\le Ce^{4Lt}|x-z|\le C|R|^2e^{-(\kappa-5L)t}.
\]
Combining the two Hessian estimates and using $|R|<2\rho<1$ gives the stated uniform Hessian bound on $\Theta_t$. Since $\kappa\ge8L$ and $L\ge1$, the decay rate $\kappa-6L$ is positive, proving exponential convergence in the spatial $C^2$ norm.\par
\end{proof}

\Needspace{6\baselineskip}
\begin{proof}[Proof of Remark~\ref{rem:constant-width}]
Under the additional feedback condition, we show that $\Theta=\Theta_{\rm aux}$ in the construction of Theorem~\ref{thm:uniform-width}. Temporarily extend the reconstruction \eqref{eq:solconstruct} to $\Theta_{\rm aux}$, using the inverse from Step~5 of the proof of Theorem~\ref{thm:uniform-width}. The computations in Step~6 of that proof give a jointly $C^2$ function satisfying the equation, initial data, phase signs, gradient bounds and exponential convergence of the gradient magnitude there. To show that $\Theta_{\rm aux}$ is a characteristic tubular neighborhood for this function, we trace its characteristic curves backward to the initial slice. It suffices to show that $|d_s(x(s))|$ is nondecreasing along each forward characteristic curve, with a quantitative lower bound for its growth away from the interface. Unlike the signed distance case, $w(s;\xi)$ need not equal $d_s(x(s;\xi))$. We therefore use the estimates in the reference variable $z$ to bound the differences $w(t,x)-d_t(x)$, $x-w(t,x)n(t,x)-\mathcal P_t x$, and $n(t,x)-\nabla d_t(x)$ at the actual position $x$. We will show that the first two are of order $|d_t(x)|^2$ and the last of order $|d_t(x)|$. The last bound also controls the gradient curves used below to prove \eqref{eq:distance-defect}. On $\Theta_{\rm aux}$ write
\[
 q(t,x)=|\nabla\phi(t,x)|,\qquad n(t,x)=\frac{\nabla\phi(t,x)}{q(t,x)},\qquad w(t,x)=\frac{\phi(t,x)}{q(t,x)}.
\]
For fixed $(t,x)\in\Theta_{\rm aux}$, put $\xi=\varphi(t,x)$ and $z=P_t(\xi)$, so that $\xi=P_t^{-1}(z)$ and $x=z+Q_t(\xi)$. By the reconstruction, $q(t,x)=q(t;q_0(\xi))$, $n(t,x)=n(t;\xi)$, and $w(t,x)=w(t;\xi)$. Hence
\[
 w(t,x)=d_t(z),\qquad x-w(t,x)n(t,x)=X(t,0,\widehat y_0(\xi)).
\]
By \eqref{eq:E1est}, \eqref{eq:E2est}, and \eqref{eq:Efinal}, we have $|x-wn-\mathcal P_t z|\le C|d_t(z)|^2$, $|n-\nabla d_t(z)|\le C|d_t(z)|$, and $|x-z|\le C|d_t(z)|^2$, where $w,n$ are evaluated at $(t,x)$. By \eqref{eq:coverfixed}, the segment joining $z$ and $x$ is contained in $\overline B(x,\rho/4)\subset\Gam_{2\rho}(t)$. Since $|\nabla d_t|=1$ and the projection derivative is bounded by $2$ there,
\[
 |w-d_t(x)|=|d_t(z)-d_t(x)|\le|x-z|,\qquad |x-wn-\mathcal P_t x|\le |x-wn-\mathcal P_t z|+2|x-z|.
\]
After decreasing $\rho$ uniformly, $|d_t(z)|\le2|d_t(x)|$ and $|w|\ge|d_t(x)|/2$. Consequently
\begin{equation}\label{eq:constructed-offset-error}
 |w(t,x)-d_t(x)|+|x-w(t,x)n(t,x)-\mathcal P_t x|\le C|d_t(x)|^2.
\end{equation}
Using the geometric normal coordinate representation gives
\[
 w[n-\nabla d_t(x)]=\mathcal P_t x-(x-wn)+[d_t(x)-w]\nabla d_t(x).
\]
For $x\notin\Gam(t)$, dividing the bound on the right-hand side by $|w|\ge|d_t(x)|/2$ yields $|n(t,x)-\nabla d_t(x)|\le C|d_t(x)|$. Since both directions are unit vectors, we can choose $\rho$ uniformly so that
\begin{equation}\label{eq:constructed-direction-error}
 n(t,x)\cdot\nabla d_t(x)\ge3/4
\end{equation}
throughout $\Theta_{\rm aux}$. On the interface the directions agree exactly by \eqref{eq:normal-direction-reference}.

\Needspace{4\baselineskip}
\emph{Backward continuation.} In contrast to the signed distance case of Theorem~\ref{thm:characteristic-coverage}, monotonicity of $|w|$ alone does not give the required bound on $|d_s(x(s))|$. We use the additional condition $\kappa\underline q^{\,2}\ge2L$. The argument only requires the resulting bound $-qf'(q)\ge2L$ on the invariant interval.
Fix $(t,x)\in\Theta_{\rm aux}$ and trace the characteristic position of $\phi$
backward, starting at $x$ at time $t$. The characteristic velocity is
$\partial_p H(s,x,\nabla\phi(s,x),\phi(s,x))$, which is continuous and
locally Lipschitz in space on $\Theta_{\rm aux}$. Along the curve $x(s)$, write
$h(s)=d_s(x(s))$ and similarly $w(s)=w(s,x(s))$, $q(s)=q(s,x(s))$,

$n(s)=n(s,x(s))$ for the quantities in the preceding geometric estimates. In this backward continuation argument we use the shifted position $x(s)-w(s)n(s)$ directly, and set $A(s)=\nabla v(s,x(s)-w(s)n(s))$.
 The time derivative formula
for the signed distance from Section~\ref{sec:geometry-width-proof} gives
\[
 \frac{\mathrm{d}}{\mathrm{d} s}h(s)=\nabla d_s(x(s))\cdot[\frac{\mathrm{d}}{\mathrm{d} s} x(s)-v(s,\mathcal P_s x(s))].
\]
On the interface the characteristic velocity is $v$. By uniqueness for the spatial characteristic ODE, a characteristic curve with $x(t)\notin\Gam(t)$ satisfies $x(s)\notin\Gam(s)$ throughout its interval of existence. To estimate the distance
along such a curve, write \eqref{eq:xdot} in terms of the scalar offset:
\[
 \frac{\mathrm{d}}{\mathrm{d} s} x(s)=v(s,x(s)-w(s)n(s))-w(s)[I-2n(s)\otimes n(s)]A(s)^\T n(s)
 +[-q(s)f'(q(s))]w(s)n(s).
\]
The first term differs from the velocity at the nearest interface point
by at most $L|x(s)-w(s)n(s)-\mathcal P_s x(s)|$. The second term has magnitude at most
$L|w|$, since $I-2n\otimes n$ is orthogonal. The last term supplies the
feedback contribution to the normal motion. As $w$ and $h$ have the same
sign, the formula for $h'(s)$ gives
\[
 \frac{\mathrm{d}}{\mathrm{d} s}|h(s)|\ge-L|x(s)-w(s)n(s)-\mathcal P_s x(s)|-L|w(s)|
 +[-q(s)f'(q(s))]|w(s)|\,\nabla d_s(x(s))\cdot n(s).
\]
Here $-qf'(q)=\kappa q^2\ge2L$ by the additional feedback bound and the gradient bounds of the reconstruction. Consequently,
\[
 \frac{\mathrm{d}}{\mathrm{d} s}|h(s)|\ge\tfrac{L}{2}|w(s)|-CL|h(s)|^2\ge c|h(s)|
\]
for some $c>0$, after a further uniform decrease of $\rho$.
All previous estimates are uniform for sufficiently small $\rho$. With the final choice of $\rho$ set $\delta_0:=\rho/2$. Integration backward gives, on the backward interval of existence,
\begin{equation}\label{eq:backward-continuation}
 \dist(x(s),\Gam(s))\le e^{-c(t-s)}\dist(x,\Gam(t)).
\end{equation}
This holds also for a characteristic curve on the interface, which follows the
flow of $v$. Since the right-hand side is bounded by the terminal distance
$\dist(x,\Gam(t))<\delta_0$, the backward space-time trajectory stays in a compact subset of $\Theta_{\rm aux}$ on the finite time interval $[0,t]$. It can therefore be continued to time zero, with initial position in $\Gam_{\delta_0}(0)$.

At the terminal time $t$, with $\xi=\varphi(t,x)$, the reconstruction gives
\[
 (x(t),\nabla\phi(t,x(t)),\phi(t,x(t)))=(x(t;\xi),p(t;\xi),\Phi(t;\xi)).
\]
 Uniqueness for the characteristic ODE system backward in time identifies the two throughout $[0,t]$. At each earlier time, the initial position selected by the inverse is therefore the same initial position, again by uniqueness of the full ODE system back to zero. Thus $(s,\xi)\in\mathcal U$ for every $s\le t$, so $\mathcal U_*=\mathcal U$ and $\Theta=\Theta_{\rm aux}$. We thus obtain a solution $(\Theta,\phi)$ as in Theorem~\ref{thm:uniform-width} with $\delta=\delta_0=\rho/2$. The uniqueness assertion follows as in the proof of that theorem. The estimates in the proof of Corollary~\ref{cor:uniform-distance-convergence} apply on this entire domain, with $|d_t(x)|<\delta$ in taking the suprema.

Moreover, for every $0<\delta'<\delta_0$ the estimate \eqref{eq:backward-continuation} implies that the characteristic curve through any point of $\{(t,x):t\ge0,\ x\in\Gam_{\delta'}(t)\}$ stays in this smaller neighborhood back to zero. Hence restriction of the solution to it gives another solution.

\emph{Bounds on $\phi(t,x)/d_t(x)$.} With $\Theta_t=\Gam_\delta(t)$, we can use the gradient-curve argument of Theorem~\ref{thm:stabilization}\,\textup{(ii)} to obtain the bounds in \eqref{eq:distance-defect}. The direction estimate \eqref{eq:constructed-direction-error} ensures that the gradient curves stay in the fixed-width neighborhood. Fix $t\ge0$ and $x\in\Gam_\delta(t)\setminus\Gam(t)$. For the upper bound, integrate along the normal segment from $\mathcal P_t x$ to $x$ to obtain
\[
 |\phi(t,x)|\le |d_t(x)|\sup_{y\in\Gam_\delta(t)}|\nabla\phi(t,y)|.
\]
For the lower bound, follow the unit-speed gradient curve
\[
 \gamma'(\ell)=-\operatorname{sign}(\phi(t,x))
 \frac{\nabla\phi(t,\gamma(\ell))}{|\nabla\phi(t,\gamma(\ell))|},\qquad\gamma(0)=x.
\]
The phase signs and \eqref{eq:constructed-direction-error} give $\frac{\mathrm d}{\mathrm d\ell}|d_t(\gamma(\ell))|\le-3/4$ until the curve reaches the interface. It stays in the compact subset defined by $|d_t|\le|d_t(x)|$ and reaches $\Gam(t)$ within length $4|d_t(x)|/3$. Its length is at least $|d_t(x)|$ by the definition of distance. Integrating along it gives
\[
 |\phi(t,x)|\ge |d_t(x)|\inf_{y\in\Gam_\delta(t)}|\nabla\phi(t,y)|.
\]
The phase signs yield \eqref{eq:distance-defect} on the entire $\Gam_\delta(t)\setminus\Gam(t)$, with $\Theta_t=\Gam_\delta(t)$. The same argument applies with $\delta$ replaced by $\delta'$ for every smaller constant-width domain in Remark~\ref{rem:constant-width}.
\end{proof}

\paragraph{Generalization to other feedback laws}
The conclusions of Theorem~\ref{thm:uniform-width} and Corollary~\ref{cor:uniform-distance-convergence} extend to $f(q)=\kappa f_*(q)$ with $\kappa\ge8L$, where $f_*\in C^3((0,\infty);\R)$ is fixed and satisfies \eqref{eq:stabilizing} with $\beta=1$ and $f_*'(1)=-1$. Under the additional condition \eqref{eq:additional-feedback}, the conclusions of Remark~\ref{rem:constant-width} also hold.
The inversion of $P_t$ uses the positive factor $b(t;\xi)$ in \eqref{eq:offset-amplification}: after factoring out $e^{\kappa t}/|m(t;\xi)|$, the remaining scalar factor must have positive uniform lower and finite upper bounds and a uniformly bounded first initial-value derivative. These properties give both the amplification and the logarithmic derivative estimate used in Step~3. For the general feedback law the remaining scalar factor is
\begin{equation}\label{eq:general-offset-factor}
 \exp\left(-\kappa\int_0^t[q(s;\ell)f_*'(q(s;\ell))+1]\,\mathrm{d}s\right),\qquad \ell=q_0(\xi).
\end{equation}
We prove these properties, and also record a bound for the second initial-value derivative, uniformly for $\ell\in[\underline q,\overline q]$ and $\kappa\ge8L$. Applying the scalar estimate of Section~\ref{sec:scalar-feedback} on the time scale $\kappa t$ gives $|q(t;\ell)-1|\le C|\ell-1|e^{-\kappa t}$. The scalar variational equations give
\[
 \partial_\ell q(t;\ell)=\exp\left(\kappa\int_0^t[f_*(q(s;\ell))+q(s;\ell)f_*'(q(s;\ell))]\,\mathrm{d}s\right).
\]
The integrand inside the square bracket is $-1+O(e^{-\kappa s})$ since $f_*'(1)=-1$. Thus $0<\partial_\ell q(t;\ell)\le Ce^{-\kappa t}$ uniformly in $\kappa$. Differentiating again gives
\[
 \partial_\ell\partial_\ell q(t;\ell)=\partial_\ell q(t;\ell)\kappa\int_0^t[2f_*'(q(s;\ell))+q(s;\ell)f_*''(q(s;\ell))]\partial_\ell q(s;\ell)\,\mathrm{d}s.
\]
The integral with its factor $\kappa$ is uniformly bounded, so $|\partial_\ell\partial_\ell q(t;\ell)|\le Ce^{-\kappa t}$. The integrand in \eqref{eq:general-offset-factor} is $O(e^{-\kappa s})$, as are its first two derivatives with respect to $\ell$. Indeed, at $q=q(s;\ell)$ these derivatives are
\[
\begin{aligned}
 \partial_\ell[qf_*'(q)+1]&=[f_*'(q)+qf_*''(q)]\partial_\ell q,\\
 \partial_\ell\partial_\ell[qf_*'(q)+1]&=[2f_*''(q)+qf_*'''(q)](\partial_\ell q)^2+[f_*'(q)+qf_*''(q)]\partial_\ell\partial_\ell q.
\end{aligned}
\]
This uses the assumed $C^3$ regularity of $f_*$. Since $\kappa\int_0^t e^{-\kappa s}\,\mathrm{d}s\le1$, the claimed bounds for \eqref{eq:general-offset-factor} follow. Writing $c_B,C_B$ for the positive lower and upper bounds of this scalar factor, the same ratio argument yields \eqref{eq:history-bound} with $K=\max\{1,C_B/c_B\}$. The first derivative bound suffices for the selection in Step~3. We record also the second derivative bound to describe the regularity of the scalar factor. Replacing the square bracket in the formula for $b$ in \eqref{eq:offset-amplification} by \eqref{eq:general-offset-factor}, we obtain \eqref{eq:offset-lower}, \eqref{eq:log-offset-derivative}, and \eqref{eq:offset-monotonicity} with constants that may depend on $f_*$. The flow and direction estimates do not change, so Steps~1--6 yield a characteristic tubular neighborhood of uniform width and the gradient convergence for the general feedback. The estimates \eqref{eq:E1est}, \eqref{eq:E2est}, and \eqref{eq:Efinal}, together with $|q(t;\ell)-1|+|\partial_\ell q(t;\ell)|\le Ce^{-\kappa t}$, give all the conclusions of Corollary~\ref{cor:uniform-distance-convergence} by the same proof, including the Hessian estimate. Condition \eqref{eq:additional-feedback} gives $-qf'(q)\ge2L$ throughout the invariant interval. The proof of Remark~\ref{rem:constant-width} then applies, including the bounds \eqref{eq:distance-defect}.

The bound $\kappa\ge8L$ suffices for the conclusions of Theorem~\ref{thm:uniform-width} and Corollary~\ref{cor:uniform-distance-convergence}. The additional feedback condition in Remark~\ref{rem:constant-width} ensures that $\Theta_t=\Gam_\delta(t)$ for all $t\ge0$. Neither condition is claimed to be sharp, and the constructed tubular width need not be maximal. For the fixed velocity field of Theorem~\ref{thm:no-uniform-tube}, all initial bounds in the proof can be chosen uniformly for $0\le\alpha\le1/4$ in the family \eqref{eq:tube-initial}, with $\underline q\ge1/2$. Thus a single polynomial feedback with $\kappa\ge8L$ and a single positive width work for the whole family. In particular, for each $0<\alpha\le1/4$ we obtain a solution with a domain of uniform width for the same velocity field and initial data for which Theorem~\ref{thm:no-uniform-tube} rules out a solution with a domain of uniform width for $f\equiv0$ or for feedback satisfying \eqref{eq:stabilizing} with $\beta=1$ and $\kappa<2a$. The threshold $2a$ for the particular tangential obstruction need not be the exact recovery threshold.

\section{Construction of viscosity solutions and local comparison}\label{sec:viscosity-construction}

\subsection{Viscosity solutions}\label{sec:viscosity}

For the continuous initial data $\phi^0$ specified in
Section~\ref{sec:global-reg}, the transported profile
$\phi^0(X(0,t,x))$ retains the prescribed phase signs.

The uniform spatial Lipschitz continuity of $v$, \eqref{eq:Rreg-key},
and the boundedness of $\mathcal F$ give, with
$M_F:=\|\mathcal F\|_{L^\infty(\R^N)}$ and $C_0:=L_v+M_F$,
\begin{equation}\label{eq:H-bound}
 |H_{\rm reg}(t,x,p,\Phi)-v(t,x)\cdot p|
 \le C_0|\Phi|,
\end{equation}
for all $t\ge0$, $x,p\in\R^N$, and $\Phi\in\R$.
Indeed, the difference of the velocity terms is bounded by
$L_v|\Phi|\,|\mathcal R(p)|\,|p|\le L_v|\Phi|$, and the feedback
term by $M_F|\Phi|$. Using the transported profile, we define
lower and upper barriers $\underline\rho$ and $\overline\rho$ as candidates for a
subsolution and a supersolution of \eqref{eq:visc-reg}, respectively:
\begin{equation*}
\begin{aligned}
 \underline\rho(t,x)&:=
 \begin{cases}
 e^{-C_0t}\phi^0(X(0,t,x)),&\phi^0(X(0,t,x))\ge0,\\
 e^{ C_0t}\phi^0(X(0,t,x)),&\phi^0(X(0,t,x))<0,
 \end{cases}\\[3pt]
 \overline\rho(t,x)&:=
 \begin{cases}
 e^{ C_0t}\phi^0(X(0,t,x)),&\phi^0(X(0,t,x))\ge0,\\
 e^{-C_0t}\phi^0(X(0,t,x)),&\phi^0(X(0,t,x))<0.
 \end{cases}
\end{aligned}
\end{equation*}

Since $X(0,s,X(s,t,x))=X(0,t,x)$, the definitions of the barriers give
\[
 \underline\rho(s,X(s,t,x))
 =e^{-C_0(s-t)\sgn(\underline\rho(t,x))}\underline\rho(t,x),\qquad \overline\rho(s,X(s,t,x))
 =e^{C_0(s-t)\sgn(\overline\rho(t,x))}\overline\rho(t,x),
\]
for all $s,t\ge0$ and $x\in\overline\Omega$.

\begin{proof}[Proof of Proposition~\ref{thm:global-visc}]
Fix $T>0$. Differentiating the above identities with respect to $s$, we obtain
\[
 \frac{\mathrm{d}}{\mathrm{d} s}\underline\rho(s,X(s,t,x))
 =-C_0|\underline\rho(s,X(s,t,x))|,\qquad \frac{\mathrm{d}}{\mathrm{d} s}\overline\rho(s,X(s,t,x))
 =C_0|\overline\rho(s,X(s,t,x))|.
\]
Let $\psi$ be a test function touching $\underline\rho$ from above
at $(t,x)\in(0,T)\times\Omega$. Then
$s\mapsto(\underline\rho-\psi)(s,X(s,t,x))$ has a local maximum at $s=t$.
By the first identity above,
\[
 0
 =\left.\frac{\mathrm{d}}{\mathrm{d} s}(\underline\rho-\psi)(s,X(s,t,x))\right|_{s=t}
 =-C_0|\underline\rho(t,x)|-\partial_t\psi(t,x)-v(t,x)\cdot\nabla\psi(t,x).
\]
Hence, by \eqref{eq:H-bound},
\[
 \begin{aligned}
 &\partial_t\psi(t,x)+H_{\rm reg}(t,x,\nabla\psi(t,x),\underline\rho(t,x))\\
 &\quad=H_{\rm reg}(t,x,\nabla\psi(t,x),\underline\rho(t,x))
 -v(t,x)\cdot\nabla\psi(t,x)-C_0|\underline\rho(t,x)|\le0.
 \end{aligned}
\]
Thus $\underline\rho$ is a viscosity subsolution of the PDE in \eqref{eq:visc-reg}.
Similarly, if $\psi$ touches $\overline\rho$ from below at $(t,x)$,
then the local minimum gives, by the second identity above,
\[
 0
 =\left.\frac{\mathrm{d}}{\mathrm{d} s}(\overline\rho-\psi)(s,X(s,t,x))\right|_{s=t}
 =C_0|\overline\rho(t,x)|-\partial_t\psi(t,x)-v(t,x)\cdot\nabla\psi(t,x).
\]
By \eqref{eq:H-bound},
\[
 \begin{aligned}
 &\partial_t\psi(t,x)+H_{\rm reg}(t,x,\nabla\psi(t,x),\overline\rho(t,x))\\
 &\quad=H_{\rm reg}(t,x,\nabla\psi(t,x),\overline\rho(t,x))
 -v(t,x)\cdot\nabla\psi(t,x)+C_0|\overline\rho(t,x)|\ge0.
 \end{aligned}
\]
Thus $\overline\rho$ is a viscosity supersolution of the PDE in \eqref{eq:visc-reg}.
The barriers are continuous
and ordered. By the boundary condition on $\phi^0$ and invariance of
$\partial\Omega$,
they have the same initial data and boundary values on $\partial\Omega$.
They also vanish on $\Gamma(t)$ for every $t\ge0$.

By Perron's method (see \cite{BCD} and \cite[Theorem~3.1]{Ishii}),
there exists a viscosity solution
$\phi^{\rm v}:(0,T)\times\Omega\to\R$ of the PDE in \eqref{eq:visc-reg}
such that
\begin{align}\label{Perron}
 \underline\rho\le\phi^{\rm v}\le\overline\rho
 \qquad\text{in }(0,T)\times\Omega.
\end{align}
At this stage, continuity of $\phi^{\rm v}$ throughout $(0,T)\times\Omega$
has not yet been established. Since the continuous barriers coincide on
the initial and lateral boundaries, $\phi^{\rm v}$ extends continuously
to these boundaries, with
\[
 \phi^{\rm v}(0,x)=\phi^0(x)\quad\text{for }x\in\overline\Omega,
 \qquad
 \phi^{\rm v}(t,x)=0\quad\text{for }0\le t<T,\ x\in\partial\Omega.
\]
The bounds in \eqref{Perron} also imply that $\phi^{\rm v}$ is continuous at every point
of the material interface, where it vanishes, and has the prescribed
strict signs in both phases. In particular, for each $0\le t<T$,
\[
 \{x\in\Omega:\phi^{\rm v}(t,x)=0\}=\Gamma(t).
\]

To establish the continuity of $\phi^{\rm v}$ and uniqueness of the
viscosity solution, we apply the comparison principle. To this end, choose
\begin{equation}\label{eq:Lambda-proper}
 \Lambda>L_v+M_F
\end{equation}
and set $w(t,x){:=}e^{-\Lambda t}\phi^{\rm v}(t,x)$.
The function $w$ is a viscosity solution, again in the possibly
discontinuous sense, of
\[
 \partial_t w(t,x)
 +\mathcal H_\Lambda(t,x,\nabla w(t,x),w(t,x))=0,
\]
where
\[
 \mathcal H_\Lambda(t,x,p,z)
 :=\Lambda z+e^{-\Lambda t}H_{\rm reg}(t,x,e^{\Lambda t}p,e^{\Lambda t}z)
 =v\bigl(t,x-z e^{\Lambda t}\mathcal R(e^{\Lambda t}p)\bigr)\cdot p
 +\bigl[\Lambda-\mathcal F(e^{\Lambda t}p)\bigr]z.
\]
We denote the upper and lower semicontinuous envelopes of a function
by a superscript $*$ and a subscript $*$, respectively.
Since
\[
 w^*=e^{-\Lambda t}(\phi^{\rm v})^*,\qquad
 w_*=e^{-\Lambda t}(\phi^{\rm v})_*,
\]
a test function $\psi$ touching $w^*$ from above (resp. $w_*$ from below)
at $(t_0,x_0)$ with equality gives a test function $e^{\Lambda t}\psi(t,x)$ touching
$(\phi^{\rm v})^*$ from above (resp. $(\phi^{\rm v})_*$ from below)
at the same point. Applying the corresponding viscosity inequality and
dividing by $e^{\Lambda t_0}$ gives the subsolution property of $w^*$
(resp. the supersolution property of $w_*$) for the transformed equation
(see \cite[Section~3.2, the argument following (3.16)]{BFS}).
The same test-function argument, with the inverse transformation for
the converse, applies to arbitrary viscosity subsolutions and
supersolutions.

To apply the comparison principle
\cite[Theorem~8.2]{CIL}, we verify the monotonicity and spatial structure
conditions for the continuous Hamiltonian $\mathcal H_\Lambda$.
By \eqref{eq:Rreg-key},
$e^{\Lambda t}|\mathcal R(e^{\Lambda t}p)|\,|p|\le1$.
Consequently, for $\delta\ge0$,
\[
 \mathcal H_\Lambda(t,x,p,z+\delta)-\mathcal H_\Lambda(t,x,p,z) \ge
 -L_v\delta e^{\Lambda t}|\mathcal R(e^{\Lambda t}p)|\,|p|
 +(\Lambda-M_F)\delta
 \ge(\Lambda-L_v-M_F)\delta.
\]
Thus $z\mapsto\mathcal H_\Lambda(t,x,p,z)$ is strictly
increasing for each fixed $(t,x,p)$.
Furthermore, for all $t\ge0$, $x,y,p\in\R^N$, and $z\in\R$,
\begin{equation*}
 |\mathcal H_\Lambda(t,x,p,z)-\mathcal H_\Lambda(t,y,p,z)|
 \le L_v|x-y|\,|p|.
\end{equation*}
Hence the structure condition (3.14) of \cite{CIL} holds uniformly in $t$
with modulus $\omega(r){:=}L_v r$.
The comparison principle therefore holds for the transformed equation
for bounded upper semicontinuous subsolutions and bounded lower
semicontinuous supersolutions on $[0,T)\times\overline\Omega$, provided that
the subsolution does not exceed the supersolution on the initial and
lateral boundaries.

Applying the comparison principle to $w^*$ and $w_*$, which have the
same initial data and boundary values on $\partial\Omega$, we obtain $w^*\le w_*$.
Since $w_*\le w\le w^*$ by definition, we have
\[
 w^*=w=w_*.
\]
Thus $w$ and hence $\phi^{\rm v}=e^{\Lambda t}w$ are continuous.
Any two continuous viscosity solutions of \eqref{eq:visc-reg} can be compared after
the same exponential transformation. Applying comparison in both
orders gives uniqueness.
Comparison gives agreement on overlapping finite time intervals,
and hence a solution for all $t\ge0$.
\end{proof}

\subsection{Local agreement and partial regularity}\label{sec:partial-reg}

We prove Theorem~\ref{thm:partial-reg} by adapting the
localized comparison arguments of \cite[Section~3.2]{BFS} and
\cite[Section~3.3]{BS}.
The $C^2$ solution $\phi^{\rm c}$ constructed by the method of characteristics and the whole-domain viscosity solution $\phi^{\rm v}$ satisfy the same PDE, namely the PDE in \eqref{eq:visc-reg}, on $\Theta$ by \eqref{eq:cutoffs-inactive} and the fact that the shifted evaluation point for $\phi^{\rm c}$ lies in $\Om$. 
For the local comparison, the key estimate separates the linear transport term $v(t,x)\cdot r$ from the momentum increment $\mathcal H_\Lambda(t,x,p+r,z)-\mathcal H_\Lambda(t,x,p,z)$, bounding the remaining contribution by a quantity proportional to $|z|$ (cf. \cite[Section~3.3, (3.30)--(3.31)]{BS}).
 Set $L_F:=\Lip(\mathcal F)$.

\begin{lemma}[Hamiltonian estimate for local comparison]\label{lem:momentum}
Let $\Lambda$ satisfy \eqref{eq:Lambda-proper} and fix $T>0$. Set
\[
 K_{\mathcal R}:=\sup_{p\in\R^N}|p|\,\|\partial_p \mathcal R(p)\|_{\mathrm{op}},
 \qquad
 C_T:=e^{\Lambda T}\bigl[L_v(\|\mathcal R\|_{L^\infty(\R^N)}
                         +K_{\mathcal R})+L_F\bigr].
\]
Then $K_{\mathcal R}<\infty$, and for $0\le t\le T$,
$x,p,r\in\R^N$ and $z\in\R$,
\begin{equation*}
 \left|\mathcal H_\Lambda(t,x,p+r,z)
       -\mathcal H_\Lambda(t,x,p,z)-v(t,x)\cdot r\right|
 \le C_T|z|\,|r|.
\end{equation*}
\end{lemma}

\begin{proof}
The derivative of $\mathcal R$ is bounded on compact sets. For $|p|^2\ge r_*$, we have $\mathcal R(p)=p/|p|^2$, so its derivative is $O(|p|^{-2})$. Hence
$K_{\mathcal R}<\infty$. To estimate $\mathcal H_\Lambda(t,x,p+r,z)-\mathcal H_\Lambda(t,x,p,z)$, set
$p_\theta:=p+\theta r$. The function
\[
\bigl[v(t,x-ze^{\Lambda t}
\mathcal R(e^{\Lambda t}p_\theta))-v(t,x)\bigr]
\cdot p_\theta
\]
is absolutely continuous in $\theta$. Its derivative is bounded
almost everywhere by
$L_v|z|e^{\Lambda t}(\|\mathcal R\|_{L^\infty(\R^N)}+K_{\mathcal R})|r|$,
using $|p_\theta|e^{\Lambda t}
\|\partial_p\mathcal R(e^{\Lambda t}p_\theta)\|_{\mathrm{op}}
\le K_{\mathcal R}$. The feedback term contributes at most
$L_F|z|e^{\Lambda t}|r|$. Integrating over $0\le\theta\le1$
gives the estimate.
\end{proof}

\begin{proof}[Proof of Theorem \ref{thm:partial-reg}]
Fix $\Lambda$ as in \eqref{eq:Lambda-proper} and set
$w(t,x){:=}e^{-\Lambda t}\phi^{\rm c}(t,x)$.
\par\noindent Similarly, set $\widetilde w(t,x){:=}e^{-\Lambda t}\phi^{\rm v}(t,x)$.
By the transformation in the proof of
Proposition~\ref{thm:global-visc}, $w$ is a classical solution on $\Theta$
of the equation with Hamiltonian $\mathcal H_\Lambda$, and
$\widetilde w$ is a continuous viscosity solution of the same equation
on the whole domain. Both functions have the same initial data on $\Theta_0$, namely $\phi^0|_{\Theta_0}$.
By shrinking the time-global tubular neighborhood $\Theta$
if necessary, we may assume that its closure in $[0,\infty)\times\R^N$
is contained in the original domain of $\phi^{\rm c}$.
This is possible by compactness of the spacetime interface on bounded time
intervals. We retain the notation $\Theta$ for the smaller neighborhood used only in the comparison. It need not be a characteristic tubular neighborhood for the restriction of $\phi^{\rm c}$.

\Needspace{4\baselineskip}
\emph{Step 1.} In place of the cones of dependence used in
standard local comparison (see \cite[Theorem~3.12]{BCD}), we construct a
comparison region using level sets of a suitably rescaled classical
solution. Fix $T>0$ and set $\Theta|_{[0,T]}:=\Theta\cap([0,T]\times\Omega)$.
By \eqref{eq:q-main-general},
\[
 |\nabla w(t,x)|=e^{-\Lambda t}|\nabla\phi^{\rm c}(t,x)|
 \le\overline q \qquad\text{on }\Theta|_{[0,T]}.
\]
Choose $\alpha>0$ such that
\begin{equation}\label{eq:alpha-general}
 \alpha>\Lambda+M_F+L_v+C_T\overline q.
\end{equation}
Set $\overline u(t,x):=e^{\alpha t}w(t,x)$.
The rescaling is chosen so that the derivative of the penalty in Step~2
along the flow of $v$ dominates the error term in Lemma~\ref{lem:momentum}.
To this end, we estimate the derivative of $\overline u^2$ along the same flow.
Since $\overline u(t,x)=e^{(\alpha-\Lambda)t}\phi^{\rm c}(t,x)$
 and $\phi^{\rm c}$ solves the PDE in \eqref{eq:visc-reg}, we have
 \[
 \partial_t\overline u(t,x)+v(t,x)\cdot\nabla\overline u(t,x) =(\alpha-\Lambda)\overline u(t,x)
 +e^{(\alpha-\Lambda)t}\bigl[\partial_t\phi^{\rm c}(t,x)
 +v(t,x)\cdot\nabla\phi^{\rm c}(t,x)\bigr].
 \]
 By \eqref{eq:H-bound} and the equation for $\phi^{\rm c}$,
 \[
 \bigl|\partial_t\overline u(t,x)+v(t,x)\cdot\nabla\overline u(t,x)
 -(\alpha-\Lambda)\overline u(t,x)\bigr|
 \le C_0|\overline u(t,x)|.
 \]
 Hence, for all $(t,x)\in\Theta$,
 \begin{equation}\label{eq:u-bar-coercive}
 \overline u(t,x)\bigl(\partial_t\overline u(t,x)
 +v(t,x)\cdot\nabla\overline u(t,x)\bigr)
 \ge(\alpha-\Lambda-M_F-L_v)|\overline u(t,x)|^2.
 \end{equation}

Since $\overline u$ is nonzero on the lateral boundary of $\Theta|_{[0,T]}$,
we may choose $m_T>0$ sufficiently small so that the set
\[
 \mathcal S_{m_T}:=\bigl\{(t,x)\in\Theta|_{[0,T]}:\
                      |\overline u(t,x)|\le m_T\bigr\}
\]
is compact, contains a neighborhood of the spacetime interface over $[0,T]$
within $\Theta|_{[0,T]}$, and has lateral boundary contained in
$\{|\overline u|=m_T\}$.

\Needspace{4\baselineskip}
\emph{Step 2. Two-sided comparison.}  Choose
$M>\sup_{(t,x)\in\mathcal S_{m_T}}|\widetilde w(t,x)-w(t,x)|$
and a smooth nondecreasing function
$h:[0,\infty)\to[0,3M]$ with $h(a)=0$ for $a\le m_T^2/4$ and
$h(a)=3M$ for $a\ge m_T^2$. The cutoff $h(\overline u^2)$
vanishes near the interface and dominates the unknown difference
on $|\overline u|=m_T$. The time penalty $\delta/(T-t)$ will
exclude a positive maximum at the terminal time. To compare both
orders of the two solutions, let $\sigma\in\{-1,1\}$ and suppose
that $\sigma(\widetilde w(t,x)-w(t,x))$
is positive at a point $(t,x)\in\mathcal S_{m_T}$ with
$t<T$ and $|\overline u(t,x)|\le m_T/2$.
For small enough $\delta>0$,
$P(t,x):=\delta/(T-t)+h\bigl(\overline u(t,x)^2\bigr)$
is smaller than that difference at the chosen point. The function
$\sigma(\widetilde w(t,x)-w(t,x))-P(t,x)$ is negative
at $t=0$ and on the lateral boundary of
$\mathcal S_{m_T}$ for $t<T$, and tends uniformly
to $-\infty$ as $t\uparrow T$.
Hence it attains a positive maximum $c$ at an interior point $(t_0,x_0)$.

The test function $w+\sigma(P+c)$ touches $\widetilde w$ from above for
$\sigma=1$ and from below for $\sigma=-1$. At $(t_0,x_0)$ set
\[
 p:=\nabla w(t_0,x_0),\qquad
 r:=\nabla P(t_0,x_0)
 =2h'(\overline u(t_0,x_0)^2)\overline u(t_0,x_0)\,\nabla\overline u(t_0,x_0).
\]
The corresponding viscosity inequality for $\widetilde w$ reads
\[
 \sigma\bigl[\partial_t w(t_0,x_0)+\sigma\partial_t P(t_0,x_0)
 +\mathcal H_\Lambda(t_0,x_0,p+\sigma r,\widetilde w(t_0,x_0))\bigr]\le0.
\]
At contact $\sigma(\widetilde w(t_0,x_0)-w(t_0,x_0))>0$,
so the monotonicity of $z\mapsto\mathcal H_\Lambda(t_0,x_0,p+\sigma r,z)$ gives
\[
 \sigma\bigl[\mathcal H_\Lambda(t_0,x_0,p+\sigma r,\widetilde w(t_0,x_0))
 -\mathcal H_\Lambda(t_0,x_0,p+\sigma r,w(t_0,x_0))\bigr]\ge0.
\]
Using this monotonicity inequality in the viscosity inequality
and subtracting the classical equation for $w$, we obtain
\[
 \partial_t P(t_0,x_0)\le\sigma\bigl[
 \mathcal H_\Lambda(t_0,x_0,p,w(t_0,x_0))
 -\mathcal H_\Lambda(t_0,x_0,p+\sigma r,w(t_0,x_0))\bigr].
\]
Lemma~\ref{lem:momentum}, applied with increment $\sigma r$,
therefore gives the following necessary inequality at $(t_0,x_0)$:
\begin{equation}\label{eq:comparison-test}
 \partial_t P(t_0,x_0)+v(t_0,x_0)\cdot\nabla P(t_0,x_0)
 \le C_T|w(t_0,x_0)|\,|\nabla P(t_0,x_0)|.
\end{equation}
We now show that the chosen penalty satisfies the opposite strict
inequality. Since $\overline u=e^{\alpha t}w$, we have
$|w|\,|\nabla P|=2h'(\overline u^2)|\overline u|^2|\nabla w|$.
Using \eqref{eq:u-bar-coercive}, $h'\ge0$, and the definition of $P$,
we obtain for all $(t,x)\in\Theta|_{[0,T]}$ with $t<T$,
\[
 \begin{aligned}
 &\partial_t P(t,x)+v(t,x)\cdot\nabla P(t,x)
             -C_T|w(t,x)|\,|\nabla P(t,x)|\\
 &\quad=\frac{\delta}{(T-t)^2}
   +2h'(\overline u(t,x)^2)\overline u(t,x)
      [\partial_t\overline u(t,x)+v(t,x)\cdot\nabla\overline u(t,x)]
   -2C_T h'(\overline u(t,x)^2)|\overline u(t,x)|^2|\nabla w(t,x)|\\
 &\quad\ge\frac{\delta}{(T-t)^2}
   +2h'(\overline u(t,x)^2)|\overline u(t,x)|^2
    [\alpha-\Lambda-M_F-L_v-C_T|\nabla w(t,x)|]>0,
 \end{aligned}
\]
where the strict inequality follows from \eqref{eq:alpha-general}
and $|\nabla w(t,x)|\le\overline q$. This contradicts \eqref{eq:comparison-test}.
The contradiction applies for both $\sigma=1$ and $\sigma=-1$.
Thus $\widetilde w(t,x)=w(t,x)$, and hence $\phi^{\rm v}(t,x)=\phi^{\rm c}(t,x)$, at all $(t,x)\in\mathcal S_{m_T}$ with $t<T$ and $|\overline u(t,x)|\le m_T/2$.

\Needspace{4\baselineskip}
\emph{Step 3. A common tubular neighborhood.}
As in the classical construction, set
\[
 \widetilde\Theta:=\bigcup_{T=2,3,\ldots}
 \bigl\{(t,x)\in \Theta|_{[0,T]}:t<T,\
                       |\overline u(t,x)|<m_T/2\bigr\},
\]
where $m_T$ and $\overline u$ are chosen for each $T$
as in Step~1.
The set $\widetilde\Theta$ is open in $[0,\infty)\times\Om$, lies in the neighborhood used in the comparison, and contains the spacetime interface, with \eqref{eq:visc-classical-equal} holding there. To obtain a characteristic tubular neighborhood in the sense of Definition~\ref{def:tubular-neighborhoods}, we restrict $\widetilde\Theta$ to points $(t,x)$ for which the characteristic curve of $\phi^{\rm c}$ with $x(t)=x$ is defined on $[0,t]$ and satisfies $(s,x(s))\in\widetilde\Theta$ for all $s\in[0,t]$. This restriction is relatively open by compactness of the space-time trajectory of each characteristic curve on its finite time interval, relative openness of $\widetilde\Theta$, and local continuous dependence of the spatial characteristic ODE on terminal positions and times. Every characteristic curve through a point of the spacetime interface follows the flow of $v$ and is contained in $\widetilde\Theta$ back to time zero. Thus the restriction contains the spacetime interface for all $t\ge0$. If $(t,x)$ satisfies the defining condition, then so does every $(s,x(s))$ for $s\in[0,t]$. Keeping the notation $\widetilde\Theta$ for this restriction, we have a characteristic tubular neighborhood for $\phi^{\rm c}|_{\widetilde\Theta}$. As in the proof of Theorem~\ref{thm:main}, compactness of the spacetime interface on bounded time intervals gives a positive nonincreasing admissible width.
The equality with the classical solution gives the stated $C^2$ regularity
and the gradient bounds of Theorem~\ref{thm:main}\,\textup{(iii)}.
The conclusions of Theorem~\ref{thm:stabilization}\,\textup{(i)} follow on
$\widetilde\Theta$ under the respective assumptions, and those of
Theorem~\ref{thm:stabilization}\,\textup{(ii)} on a possibly smaller
time-global tubular neighborhood.
\end{proof}

\section*{Concluding remarks}
\addcontentsline{toc}{section}{Concluding remarks}
The physical fluid velocity can be used directly in our level set equations whenever it transports the interface and satisfies the relevant hypotheses. Since the motion of the interface as a hypersurface is determined by the normal component of the velocity on the interface, different velocity fields can transport the same interface.

Our analysis shows that the tangential component of the velocity can nevertheless have a decisive influence on the level set evolution near the interface. Even for a stationary spherical interface, varying the strength of the tangential velocity field can determine whether a classical solution exists on a domain of dependence of uniform width. This can occur with the initial level set function and the feedback law held fixed, although the evolution of the gradient magnitude along characteristic curves issuing from the same initial position remains unchanged.

\addvspace{0.8\baselineskip}
\noindent\textbf{Funding declarations.}
Kohei Soga is supported by JSPS KAKENHI 22K03391 and partially by JSPS KAKENHI  26H02003.
\par\smallskip

\noindent\textbf{Data availability.}
No data were generated or analyzed in this work.
\par\smallskip

\noindent\textbf{AI use declarations}
ChatGPT (OpenAI) was used to support manuscript revision, proof exploration and checking. 
The author takes full responsibility for the content.

\end{document}